\documentclass[letterpaper]{article}
\usepackage{manuscript}
\usepackage[hyphens]{url}
\usepackage{graphicx}
\usepackage{natbib}
\usepackage{caption}
\usepackage{algorithm}
\usepackage{algorithmic}
\usepackage{tikz}
\usepackage{booktabs}
\usepackage{amsmath,amssymb,amsfonts,amsthm,mathtools}
\usepackage{bm}
\usepackage{mathrsfs}
\usepackage[inline]{enumitem}
\usepackage{tabularx}
\usepackage{xcolor}
\allowdisplaybreaks
\theoremstyle{plain}
\newtheorem{thm}{Theorem}[section]
\newtheorem{lem}{Lemma}[section]
\newtheorem{cor}{Corollary}[section]
\newtheorem{prop}{Proposition}[section]

\theoremstyle{definition}
\newtheorem{assump}{Assumption}[section]

\newtheorem{defn}{Definition}[section]

\newtheorem{rema}{Remark}[section]

\def\1{\bm{1}}

\DeclareMathAlphabet{\mathsfit}{\encodingdefault}{\sfdefault}{m}{sl}
\SetMathAlphabet{\mathsfit}{bold}{\encodingdefault}{\sfdefault}{bx}{n}

\def\V{{\bf V}}

\def\y{{\bf y}}

\def\0{{\bf 0}}
\def\1{{\bf 1}}

\definecolor{linkblue}{RGB}{0,65,120}
\usepackage[colorlinks=true,linkcolor=linkblue,citecolor=linkblue,urlcolor=linkblue,
    bookmarksnumbered=true]{hyperref}
\usepackage[nameinlink,noabbrev]{cleveref}
\hypersetup{
    pdftitle={Last-Iterate Central Limit Theorems for Stochastic Extragradient with Variable Stepsize Scaling in Bilinear Saddle-Point Optimization},
    pdfauthor={Xiangjun Zhuang, Yuze Han, Jianxin Yin},
    pdfsubject={Full manuscript with appendices}
}
\title{Last-Iterate Central Limit Theorems for Stochastic Extragradient with Variable Stepsize Scaling in Bilinear Saddle-Point Optimization}

\author{
    Xiangjun Zhuang,
    Yuze Han\corresponding,
    Jianxin Yin\corresponding
}
\affiliations{
    Center for Applied Statistics and School of Statistics, Renmin University of China\\
    zxj\_stat@ruc.edu.cn, hanyuze97@ruc.edu.cn, jyin@ruc.edu.cn
}

\begin{document}
\maketitle
\begin{abstract}
Minimax optimization provides a general framework for problems involving two groups of variables with opposing objectives. Even bilinear interaction between these variables can generate rotational dynamics. This can prevent standard stochastic algorithms from converging in the last-iterate sense. Stochastic extragradient with different stepsize scales for the exploration and update steps can address this issue and achieve last-iterate convergence. Existing results, however, mainly provide mean-squared error bounds and do not characterize the distribution of the last iterate.

As a first step toward a distributional understanding of the last iterate, we focus on the most basic setting of unconstrained bilinear interaction. In the absence of constraints, this problem is more naturally formulated as a saddle-point problem than as a nested minimax problem. We establish last-iterate central limit theorems for stochastic extragradient with variable stepsize scaling and reveal the block-diagonal structure of the asymptotic covariance. To address the rotational dynamics, we introduce a complex-valued representation of the iterates and analyze the resulting covariance and pseudo-covariance. This representation distinguishes the scale and rotational effects and helps identify the form of the asymptotic covariance.
\end{abstract}

\section{Introduction}
\label{sec:intro}

Minimax optimization provides a general framework for problems involving two groups of variables with opposing objectives. A standard stochastic formulation is
\begin{equation*}
    \min_{\boldsymbol{x}\in\mathcal X}\max_{\boldsymbol{y}\in\mathcal Y}
    g(\boldsymbol{x},\boldsymbol{y}),
    \quad
    g(\boldsymbol{x},\boldsymbol{y})=\mathbb E_{\zeta}[G(\boldsymbol{x},\boldsymbol{y};\zeta)],
\end{equation*}
where \(\zeta\) captures randomness arising, for example, from data sampling or noisy feedback \citep{juditsky2011solving,hsieh2020explore}. Problems of this form are widespread in machine learning and artificial intelligence, including generative adversarial networks \citep{goodfellow2014generative,gulrajani2017improved}, adversarially robust learning \citep{madry2018towards,sinha2018certifying}, and recent game-theoretic approaches to aligning large language models with human preferences \citep{munos2024nash,zhang2025iterative}. The interaction between the minimizing variable \(\boldsymbol{x}\) and the maximizing variable \(\boldsymbol{y}\) can generate rotational dynamics even in the bilinear case \citep{gidel2019variational,mertikopoulos2019optimistic}. Such bilinear interactions appear in zero-sum matrix games \citep{carmon2019variance,wei2021linear} and primal--dual formulations of constrained and regularized optimization \citep{chambolle2011first,zhang2017stochastic}, among other problems.

As a first step toward understanding the role of bilinear interaction in these problems, we study the basic unconstrained \textit{pure bilinear} setting:
\begin{equation*}
    g(\boldsymbol{x},\boldsymbol{y})=\boldsymbol{x}^{\top}\boldsymbol{B}\boldsymbol{y},\quad \mathcal X=\mathbb R^{{D_x}},\quad \mathcal Y=\mathbb R^{{D_y}}.
\end{equation*}
Because the corresponding nested minimax problem is generally unbounded without constraints, a saddle-point formulation is more natural. Specifically, a pair \((\boldsymbol{x}^\star,\boldsymbol{y}^\star)\) is a \textit{saddle point} if
\[
    g(\boldsymbol{x}^\star,\boldsymbol{y})
    \leq
    g(\boldsymbol{x}^\star,\boldsymbol{y}^\star)
    \leq
    g(\boldsymbol{x},\boldsymbol{y}^\star)
\]
for all \(\boldsymbol{x}\in\mathbb R^{{D_x}}\) and \(\boldsymbol{y}\in\mathbb R^{{D_y}}\). For the pure bilinear objective \(g(\boldsymbol{x},\boldsymbol{y})=\boldsymbol{x}^{\top}\boldsymbol{B}\boldsymbol{y}\), this condition is equivalent to \(\boldsymbol{B}^{\top}\boldsymbol{x}^\star=\boldsymbol{0}\) and \(\boldsymbol{B}\boldsymbol{y}^\star=\boldsymbol{0}\). Hence, \((\boldsymbol{0},\boldsymbol{0})\) is always a saddle point and is unique when \(\boldsymbol{B}\) is square and nonsingular. By isolating the interaction between the two variables, this formulation provides a canonical setting for studying the stability and behavior of saddle-point algorithms \citep{mokhtari2020unified,hsieh2020explore,li2022convergence}. Although zero-sum matrix games typically impose simplex constraints, their payoffs remain bilinear, so the unconstrained setting can still provide insight into their local rotational behavior. Further discussion is deferred to Section~\ref{sec:prelim}.

In this basic setting, stochastic gradient descent--ascent (SGDA) may fail to converge in the last-iterate sense \citep{hsieh2021limits}, although suitably weighted averages of projected iterates can converge under appropriate conditions \citep{nemirovski2009robust}. Extragradient methods stabilize the deterministic dynamics through an extrapolation step \citep{korpelevich1976extragradient}, but stochastic extragradient (SEG) may still fail to achieve last-iterate convergence under stochastic perturbations, so existing guarantees often rely on averaging \citep{hsieh2020explore,li2022convergence}.

This gap between last-iterate and average-iterate convergence is important because the last iterate is the algorithm's direct output and, in game-theoretic settings, corresponds to the strategy actually being played \citep{daskalakis2019last,cai2025average}. Averaging may conceal instability by canceling oscillations even when the iterates themselves do not approach the saddle point \citep{mertikopoulos2018cycles,mertikopoulos2019optimistic}. Last-iterate convergence therefore provides a more direct measure of the stability of the underlying dynamics. Motivated by this objective, \citet{hsieh2020explore} introduced double-stepsize extragradient (DSEG), which uses different stepsize scales in the extrapolation and update steps to achieve last-iterate convergence under suitable conditions.

However, \citet{hsieh2020explore} characterize DSEG primarily through bounds on the expected mean-squared error. Such bounds do not describe the distribution of the error in a single run. A distributional analysis is therefore needed for a more precise characterization of the stochastic error. A last-iterate central limit theorem (CLT) provides such a characterization by establishing, for a suitable normalization \(r_n\),
\begin{equation*}
    r_n(\boldsymbol{u}_n-\boldsymbol{u}^{\star})
    \Rightarrow
    \mathcal N(\boldsymbol{0},\boldsymbol{\Sigma}),
\end{equation*}
where \(\boldsymbol{\Sigma}\) captures the asymptotic directional variances and correlations of the stochastic error, and \(\boldsymbol{u}^{\star}\) denotes the target solution. If \(\boldsymbol{\Sigma}\) can be estimated consistently, the limit also supports statistical inference, including the construction of asymptotically valid confidence regions \citep{chen2020statistical,lee2022statistical}.

Last-iterate CLTs are classical results in stochastic approximation (SA) \citep{robbins1951stochastic,fabian1968asymptotic,kushner2003stochastic}. Related asymptotic results have also been developed for iterative algorithms in stochastic optimization and reinforcement learning \citep{polyak1992acceleration,mou2020linear,borkar2025ode}.
In its basic form, SA seeks a zero \(\boldsymbol{u}^{\star}\) of an operator \(F\) through the recursion
\begin{equation*}
    \boldsymbol{u}_{n+1}
    =\boldsymbol{u}_n-\alpha_n\bigl(F(\boldsymbol{u}_n)+\boldsymbol{\xi}_{n+1}\bigr),
\end{equation*}
where \(\boldsymbol{\xi}_{n+1}\) denotes the observation noise. Standard last-iterate CLTs rely on a local stability condition: all eigenvalues of the Jacobian \(\boldsymbol{H}=\nabla F(\boldsymbol{u}^{\star})\) have strictly positive real parts \citep{fabian1968asymptotic,kushner2003stochastic}. In stochastic minimization, where \(F=\nabla f\), this condition is closely related to the positive definiteness of the Hessian \(\nabla^2 f(\boldsymbol{u}^{\star})\).

Pure bilinear saddle-point problems fall outside this classical framework. Their Jacobian is skew-symmetric and has nonzero purely imaginary eigenvalues, so the standard stability condition fails. These eigenvalues generate rotational dynamics around the saddle point, as observed in \citet{gidel2019variational} and \citet{mertikopoulos2019optimistic}. Despite this lack of classical stability, DSEG can achieve last-iterate convergence under suitable conditions \citep{hsieh2020explore}. This raises the following question:
\begin{center}
    Can we establish a last-iterate CLT for DSEG in pure bilinear saddle-point optimization?
\end{center}

\textbf{Contributions.}
To address this question, we make the following contributions.

\begin{itemize}
    \item \textbf{Last-iterate CLTs.}
    We establish last-iterate central limit theorems for DSEG in pure bilinear saddle-point optimization. In the singular-vector bases of the interaction matrix \(\boldsymbol{B}\), the asymptotic covariance is block diagonal, with one block for each distinct singular value and block size determined by its multiplicity. This structure reflects the joint effects of stochastic noise and rotation, and differs from the covariance characterization for standard SA under the usual stability condition.

    \item \textbf{Analysis of rotational dynamics.}
    The skew-symmetric Jacobian matrix has purely imaginary eigenvalues, which generate persistent rotations and prevent a direct application of standard SA arguments. Using a complex-valued representation, we analyze the covariance and pseudo-covariance of the transformed iterates. This analysis isolates the rotational effects and determines which covariance terms vanish through oscillation and which persist in the limit. We expect that this approach may also shed light on the analysis of other stochastic algorithms exhibiting similar rotational dynamics.
\end{itemize}

\textbf{Related works.}
Last-iterate convergence has been established for deterministic minimax
methods and monotone variational inequalities under various assumptions
\citep{daskalakis2019last,mertikopoulos2019optimistic,wei2021linear,cai2022tight,gorbunov2022extragradient}.
These results concern convergence, rather than the asymptotic distribution
of stochastic last iterates.

Beyond classical SA, \citet{li2022root} establish a last-iterate CLT for
ROOT-SGD in smooth strongly convex minimization.
\citet{roy2023central} establish a CLT for averaged SEG iterates for
locally strongly-convex-strongly-concave objectives{, and}
\citet{monziocompagnoni2024sdes} derive constant-stepsize SDE approximations
for several algorithms.
{\citet{vlatakis2024stochastic} establish convergence to an invariant
distribution for constant-stepsize SEG and SGDA and a CLT for time averages
centered at stationary expectations. Their weak quasi-strong monotonicity
assumption does not cover our pure bilinear saddle-point setting.
For two-time-scale SA, CLTs and functional CLTs have been established under the Hurwitz
condition in various settings
\citep{konda2004convergence,mokkadem2006convergence,hu2024central,han2026decoupled}.
Our setting does not satisfy this condition.}

\textbf{Notation.}
For positive integers \(d,{D_x},{D_y}\), \(\mathbb R^d\) and \(\mathbb C^d\) denote the \(d\)-dimensional real and complex vector spaces, and \(\mathbb R^{{D_x}\times {D_y}}\) denotes the space of \({D_x}\times {D_y}\) real matrices. Vectors and matrices are denoted by bold symbols, and all vectors are understood as column vectors. For \(\boldsymbol{z}\in\mathbb C^d\), \(\overline{\boldsymbol{z}}\) denotes its componentwise complex conjugate, and \(\boldsymbol{z}^{\mathsf H}:=\overline{\boldsymbol{z}}^{\top}\) its Hermitian transpose.
For \(z\in\mathbb C\), \(|z|\) denotes its modulus, \(\mathrm{i}:=\sqrt{-1}\) is the imaginary unit, and multiplication by \(e^{\mathrm{i}\theta}\) represents rotation through angle \(\theta\).
The notation \(\boldsymbol{I}_d\) denotes the \(d\times d\) identity matrix, and \(\boldsymbol{0}\) denotes a zero vector or matrix, with dimensions clear from context. The Euclidean norm is denoted by \(\|\cdot\|\).

We use \(\mathcal N(\boldsymbol{\mu},\boldsymbol{\Sigma})\) for a real Gaussian distribution with mean \(\boldsymbol{\mu}\) and covariance \(\boldsymbol{\Sigma}\). Convergence in distribution and in probability are denoted by \(\Rightarrow\) and \(\xrightarrow{p}\), respectively. 
For positive sequences \(\{a_n\}\) and \(\{b_n\}\), we write \(a_n\asymp b_n\) if \(cb_n\leq a_n\leq Cb_n\) for some constants \(0<c\leq C<\infty\) and all sufficiently large \(n\), \(a_n=\mathcal O(b_n)\) if \(a_n\leq Cb_n\) for some \(C<\infty\) and all sufficiently large \(n\), and \(a_n=o(b_n)\) if \(a_n/b_n\to0\). For random vectors \(\mathbf{X}_n\), \(\mathbf{X}_n=o_p(b_n)\) means \(\|\mathbf{X}_n\|/b_n\xrightarrow{p}0\).

\textbf{Organization.}
Section~\ref{sec:prelim} introduces the problem setup and preliminaries, and Section~\ref{sec:assump} states the assumptions. Sections~\ref{sec:scalar} and~\ref{sec:bilinear} study the scalar and general cases, respectively. Section~\ref{sec:numerical} presents numerical experiments, and Section~\ref{sec:conclusion} concludes the paper. {The appendices provide complete proofs and extend the analysis by relaxing one assumption.}

\section{Problem Setup and Preliminaries}
\label{sec:prelim}

This section introduces the problem setting, algorithm, and theoretical preliminaries.

\subsection{Pure Bilinear Saddle-Point Optimization}

As introduced in Section~\ref{sec:intro}, we focus on unconstrained pure bilinear saddle-point optimization. In the minimax form \(\min_{\boldsymbol{x}\in\mathbb R^{{D_x}}}\max_{\boldsymbol{y}\in\mathbb R^{{D_y}}} g(\boldsymbol{x},\boldsymbol{y})\), where \(g(\boldsymbol{x},\boldsymbol{y})=\boldsymbol{x}^{\top}\boldsymbol{B}\boldsymbol{y}\), the nested formulation is degenerate: \(\sup_{\boldsymbol{y}\in\mathbb R^{{D_y}}}g(\boldsymbol{x},\boldsymbol{y})=+\infty\) if \(\boldsymbol{B}^{\top}\boldsymbol{x}\neq\boldsymbol{0}\), and it equals zero if \(\boldsymbol{B}^{\top}\boldsymbol{x}=\boldsymbol{0}\). Thus, the outer problem reduces to the feasibility condition \(\boldsymbol{B}^{\top}\boldsymbol{x}=\boldsymbol{0}\) and does not capture the joint dynamics of \(\boldsymbol{x}\) and \(\boldsymbol{y}\). We therefore formulate the problem in terms of saddle points.

\begin{defn}[Saddle point]\label{def:saddle}
    Let \(g:\mathbb R^{{D_x}}\times\mathbb R^{{D_y}}\to\mathbb R\). A point
    \((\boldsymbol{x}^\star,\boldsymbol{y}^\star)\in\mathbb R^{{D_x}}\times\mathbb R^{{D_y}}\)
    is called a \textit{saddle point} of \(g\) if, for all
    \( (\boldsymbol{x}, \boldsymbol{y})\in\mathbb R^{{D_x}} \times \mathbb R^{{D_y}}\), 
    \(
        g(\boldsymbol{x}^\star,\boldsymbol{y})
        \leq
        g(\boldsymbol{x}^\star,\boldsymbol{y}^\star)
        \leq
        g(\boldsymbol{x},\boldsymbol{y}^\star).
    \)
\end{defn}

\begin{prop}[Equivalent conditions for saddle points]\label{prop:saddle}
    For \(g(\boldsymbol{x},\boldsymbol{y})=\boldsymbol{x}^{\top}\boldsymbol{B}\boldsymbol{y}\), \((\boldsymbol{x}^\star,\boldsymbol{y}^\star)\) is a saddle point if and only if
    \(
    \boldsymbol{B}^{\top}\boldsymbol{x}^\star=\boldsymbol{0}
    \)
    and
    \(
    \boldsymbol{B}\boldsymbol{y}^\star=\boldsymbol{0}.
\)
\end{prop}

Proposition~\ref{prop:saddle} shows that the saddle-point set is \(\operatorname{null}(\boldsymbol{B}^{\top})\times\operatorname{null}(\boldsymbol{B})\), where \(\operatorname{null}(\boldsymbol{M}):=\{\boldsymbol{v}:\boldsymbol{M}\boldsymbol{v}=\boldsymbol{0}\}\). 
This set always contains \((\boldsymbol{0},\boldsymbol{0})\). The saddle point is unique if and only if \(\boldsymbol{B}\) is square and nonsingular; otherwise, the null-space directions generate multiple saddle points.

This characterization can also be expressed through an associated operator. Let \(\boldsymbol{u}=(\boldsymbol{x}^{\top},\boldsymbol{y}^{\top})^{\top}\in\mathbb R^{{D_x}+{D_y}}\), and define \(F:\mathbb R^{{D_x}+{D_y}}\to\mathbb R^{{D_x}+{D_y}}\) by
\begin{equation}
    F(\boldsymbol{u})
    {=}
    \begin{pmatrix}
        \nabla_{\boldsymbol{x}} g(\boldsymbol{x},\boldsymbol{y})\\
        -\nabla_{\boldsymbol{y}} g(\boldsymbol{x},\boldsymbol{y})
    \end{pmatrix}
    {=}
    \boldsymbol{A}\boldsymbol{u},
    \ 
    \boldsymbol{A}{=}
    \begin{pmatrix}
        \boldsymbol{0} & \boldsymbol{B}\\
        -\boldsymbol{B}^{\top} & \boldsymbol{0}
    \end{pmatrix}.
    \label{eq:saddle-operator}
\end{equation}
The matrix \(\boldsymbol{A}\) is skew-symmetric. Proposition~\ref{prop:saddle} implies the saddle-point set coincides with the zero set of \(F\). Thus, finding a saddle point is equivalent to solving \(F(\boldsymbol{u})=\boldsymbol{0}\).

Although \((\boldsymbol{0},\boldsymbol{0})\) is always a saddle point, the pure bilinear problem remains useful for two reasons.

First, it arises by centering an affine bilinear problem. Consider \(\tilde g(\boldsymbol{x},\boldsymbol{y})=\boldsymbol{x}^{\top}\boldsymbol{B}\boldsymbol{y}+\boldsymbol{a}^{\top}\boldsymbol{x}-\boldsymbol{b}^{\top}\boldsymbol{y}\). Let \(\operatorname{range}(\boldsymbol{B}):=\{\boldsymbol{B}\boldsymbol{y}:\boldsymbol{y}\in\mathbb R^{{D_y}}\}\) and \(\operatorname{range}(\boldsymbol{B}^{\top}):=\{\boldsymbol{B}^{\top}\boldsymbol{x}:\boldsymbol{x}\in\mathbb R^{{D_x}}\}\). A saddle point exists if and only if \(\boldsymbol{a}\in\operatorname{range}(\boldsymbol{B})\) and \(\boldsymbol{b}\in\operatorname{range}(\boldsymbol{B}^{\top})\), in which case \(\boldsymbol{B}\boldsymbol{y}^\star+\boldsymbol{a}=\boldsymbol{0}\) and \(\boldsymbol{B}^{\top}\boldsymbol{x}^\star-\boldsymbol{b}=\boldsymbol{0}\). For \(\boldsymbol{u}=\boldsymbol{x}-\boldsymbol{x}^\star\) and \(\boldsymbol{v}=\boldsymbol{y}-\boldsymbol{y}^\star\), we have \(\tilde g(\boldsymbol{x}^\star+\boldsymbol{u},\boldsymbol{y}^\star+\boldsymbol{v})=\tilde g(\boldsymbol{x}^\star,\boldsymbol{y}^\star)+\boldsymbol{u}^{\top}\boldsymbol{B}\boldsymbol{v}\). Thus, the error iterates around any saddle point follow the same pure bilinear structure.

Second, the pure bilinear problem isolates the skew-symmetric interaction represented by \(\boldsymbol{A}\), which generates the rotational dynamics central to our analysis.

\subsection{Double-Stepsize Extragradient}

\label{subsec:double-stepsize-extragradient}

\citet{hsieh2020explore} introduced double-stepsize extragradient (DSEG), a variant of stochastic extragradient (SEG) that uses a more aggressive exploration step and achieves last-iterate convergence for bilinear problems. Let \(\boldsymbol{u}_n=(\boldsymbol{x}_n^{\top},\boldsymbol{y}_n^{\top})^{\top}\). Using the operator \(F\) defined in \eqref{eq:saddle-operator}, the DSEG recursion is
\begin{subequations}
\label{eq:dseg-main}
\begin{align}
    \boldsymbol{u}_{n+\frac12}
    &=
    \boldsymbol{u}_n-\gamma_n\bigl(F(\boldsymbol{u}_n)+\boldsymbol{\xi}_n\bigr),\;\; \text{(exploration step)}\label{eq:dseg-main-extra}\\
    \boldsymbol{u}_{n+1}
    &=
    \boldsymbol{u}_n-\eta_n\bigl(F(\boldsymbol{u}_{n+\frac12})+\boldsymbol{\xi}_{n+\frac12}\bigr),  \text{(update step)}\label{eq:dseg-main-update}
\end{align}
\end{subequations}
where \(\boldsymbol{\xi}_n\) and \(\boldsymbol{\xi}_{n+\frac12}\) collect the noise in the two steps. \eqref{eq:dseg-main-extra} computes an auxiliary exploration point \(\boldsymbol{u}_{n+\frac12}\) that predicts the movement of the current iterate. \eqref{eq:dseg-main-update} then evaluates the operator at this point and uses the resulting direction to update \(\boldsymbol{u}_n\). In this sense, DSEG approximates an implicit update that evaluates the operator at the unknown next iterate \citep{mokhtari2020unified}. When \(\eta_n=\gamma_n\), DSEG reduces to standard SEG.

DSEG requires \(\eta_n/\gamma_n\to0\) or $\eta_n \ll \gamma_n$, so the exploration step is much larger than the update step.
For \(F(\boldsymbol{u})=\boldsymbol{A}\boldsymbol{u}\) with \(\boldsymbol{A}\) skew-symmetric, substituting \eqref{eq:dseg-main-extra} into \eqref{eq:dseg-main-update} yields \(\boldsymbol{u}_{n+1}=(\boldsymbol{I}-\eta_n\boldsymbol{A}+\eta_n\gamma_n\boldsymbol{A}^2)\boldsymbol{u}_n+\text{noise term}\). 
Intuitively, \(-\eta_n\boldsymbol{A}\) induces rotation, whereas \(\eta_n\gamma_n\boldsymbol{A}^2\) induces contraction because \(\boldsymbol{A}^2\) is negative semidefinite. 
Under this stepsize separation,  contraction dominates in the mean-squared analysis, yielding last-iterate convergence; see Section~\ref{subsec:scalar-real-complex}.

\subsection{Complex Random Vectors}

Complex notation will be used to represent rotations in complex vector spaces and distinguish the rotation-invariant and rotation-sensitive components of second moments.
We first recall some basic definitions for complex random vectors; see, for example, \citet[Chapter~2]{schreier2010statistical}.

\begin{defn}[Covariance and pseudo-covariance]\label{def:complex-covariance}
Let \(\mathbf{Z}=\mathbf{X}+\mathrm{i}\mathbf{Y}\in\mathbb C^d\) be a complex random vector with finite second moment, and let \(\mathbf{Z}^\circ=\mathbf{Z}-\mathbb E \mathbf{Z}\). The \textit{(Hermitian) covariance} and \textit{pseudo-covariance} of \(\mathbf{Z}\) are defined by
\[
    \boldsymbol{\Gamma}_{\mathbf{Z}}
    :=
    \mathbb E\bigl[\mathbf{Z}^\circ(\mathbf{Z}^\circ)^{\mathsf H}\bigr]
    =
    \mathbb E\bigl[\mathbf{Z}^\circ(\overline{\mathbf{Z}^\circ})^\top\bigr],
    \ 
    \boldsymbol{\Pi}_{\mathbf{Z}}
    :=
    \mathbb E\bigl[\mathbf{Z}^\circ(\mathbf{Z}^\circ)^\top\bigr],
\]
respectively.
For complex random variables, \textit{covariance} and \textit{pseudo-covariance} reduce to \textit{variance} and \textit{pseudo-variance}.
\end{defn}

The matrix \(\boldsymbol{\Gamma}_{\mathbf{Z}}\) is Hermitian and positive semidefinite, and \(\boldsymbol{\Pi}_{\mathbf{Z}}\) is complex symmetric. 
To illustrate their roles, consider the scalar case \(d=1\). 
For the rotation \(\widetilde{{Z}}=e^{\mathrm{i}\theta}{Z}\), direct calculation gives
\(
    \boldsymbol{\Gamma}_{\widetilde{{Z}}}=\boldsymbol{\Gamma}_{{Z}}
\)
and
\(
    \boldsymbol{\Pi}_{\widetilde{{Z}}}=e^{2\mathrm{i}\theta}\boldsymbol{\Pi}_{{Z}}.
\)
Thus, the variance is invariant under rotations, whereas the pseudo-variance changes at twice the rotation angle and captures the ``rotation-sensitive'' second-order structure.

\subsection{Martingale Central Limit Theorems}
Our results are based on the following multivariate martingale central limit theorem (CLT).

\begin{prop}[CLT adapted from {\citealp[Theorem~2.1.9]{duflo1997random}}]
\label{prop:multivariate-martingale-clt}
For each \(n\), let \(\{\mathbf{X}_{n,k}\}_{k=1}^{m_n}\) be an \(\mathbb R^d\)-valued martingale difference array adapted to the filtration \(\{\mathcal F_{n,k}\}_{k=0}^{m_n}\), so that \(\mathbb E[\mathbf{X}_{n,k}\mid\mathcal F_{n,k-1}]=0\) for \(k=1,\ldots,m_n\). Suppose that, for a deterministic symmetric positive semidefinite matrix \(\boldsymbol{\Sigma}\), the following conditions hold as \(n\to\infty\):
\begin{enumerate}[label=(\roman*)]
    \item The conditional covariance matrices satisfy
    \(
        \sum_{k=1}^{m_n}
        \mathbb E[
        \mathbf{X}_{n,k}\mathbf{X}_{n,k}^{\top}
        \mid
        \mathcal F_{n,k-1}
        ]
        \xrightarrow{p}
        \boldsymbol{\Sigma}.
    \)

    \item For every \(\varepsilon>0\), the conditional Lindeberg condition
    \(
        \sum_{k=1}^{m_n}
        \mathbb E[
        \|\mathbf{X}_{n,k}\|^2
        \mathbf 1_{\{\|\mathbf{X}_{n,k}\|>\varepsilon\}}
        \mid
        \mathcal F_{n,k-1}
        ]
        \xrightarrow{p}
        0
    \)
    holds.
\end{enumerate}
Then, as \(n\to\infty\),
\(
    \sum_{k=1}^{m_n}\mathbf{X}_{n,k}
    \Rightarrow
    \mathcal N(\boldsymbol{0},\boldsymbol{\Sigma}).
\)
\end{prop}

Condition~(i) determines the limiting conditional covariance, and Condition~(ii) ensures that increments exceeding any fixed threshold make no asymptotic contribution.

\section{Assumptions}
\label{sec:assump}

This section states the assumptions for our analysis.

\begin{assump}[Conditions on step sizes]
\label{ass:standing-stepsizes}
Suppose the deterministic positive step sizes \(\{\eta_n\}_{n\ge0}\) and \(\{\gamma_n\}_{n\ge0}\) satisfy:
\begin{enumerate}[label=(\roman*)]
    \item \(\gamma_n\to0\) and \(\eta_n/\gamma_n\to0\).
    \item \(\sum_{n=0}^{\infty}\eta_n \gamma_n=\infty\).
    \item \(\sqrt{\frac{\eta_n/\gamma_n}{\eta_{n+1}/\gamma_{n+1}}}=1+o(\eta_n\gamma_n)\).
    \item \( \sum_{n=0}^{\infty}
\left(
|\eta_{n+1}-\eta_n|
+
|\gamma_{n+1}-\gamma_n|
\right)
<\infty. \)
\end{enumerate}
\end{assump}
Condition~(i) requires vanishing stepsizes with \(\eta_n=o(\gamma_n)\), as standard in CLTs for SA \citep[see, e.g.,][]{duflo1997random}; it also implies \(\eta_n\gamma_n\to0\).
Condition~(ii) eliminates the effect of initialization.
Condition~(iii) ensures that the normalization \(\sqrt{\eta_n/\gamma_n}\) varies slowly enough to avoid an additional drift term.
Condition~(iv) controls rotational errors by imposing finite total variation on both stepsizes, which holds automatically if both are nonincreasing and converge to zero.

A common choice is polynomially decaying stepsizes.

\begin{rema}[Polynomial stepsizes]
\label{rem:polynomial-stepsizes-main}
For
\(\eta_n=\eta_0(n+n_0)^{-\alpha}\) and
\(\gamma_n=\gamma_0(n+n_0)^{-\beta}\),
where \(\eta_0,\gamma_0>0\), \(n_0\ge1\), \(0<\beta<\alpha\), and \(\alpha+\beta<1\), Assumption~\ref{ass:standing-stepsizes} holds.
{For the extension to the case $\alpha+\beta = 1$, see {Appendix~\ref{subsec:relaxed-stepsizes}}.}
\end{rema}

Moreover, our assumption is incomparable with \citet[Assumption~4]{hsieh2020explore}: neither implies the other. Their assumption yields almost sure convergence for nonlinear problems, whereas ours targets a CLT for bilinear problems.

\begin{assump}[Conditions on noise]
\label{ass:standing-noise}
{Let $\boldsymbol u_0$ be deterministic.}
Define the filtration
\(
\mathcal F_n
:=
\sigma\bigl(
\boldsymbol{u}_0,
\{\boldsymbol{\xi}_k,\boldsymbol{\xi}_{k+\frac12}\}_{k=0}^{n-1}
\bigr),
\)
where \(\mathcal F_n\) contains all noise terms generated before iteration \(n\).
Suppose the following conditions hold:
\begin{enumerate}[label=(\roman*)]
    \item For every \(n\ge0\), the noise terms satisfy
    \(
    \mathbb E[\boldsymbol{\xi}_n\mid\mathcal F_n]= \boldsymbol 0
    \)
    and
    \(
    \mathbb E[\boldsymbol{\xi}_{n+\frac12}\mid\mathcal F_n]=\boldsymbol 0
    \).
    \item There exist \(\delta>0\) and \(C_\xi<\infty\) such that \(\sup_{n\ge0}\mathbb E[\|\boldsymbol{\xi}_n\|^{2+\delta}+\|\boldsymbol{\xi}_{n+\frac12}\|^{2+\delta}\mid\mathcal F_n]\le C_\xi\).
    \item The conditional covariance \(\boldsymbol{\Sigma}_n:=\mathbb E[\boldsymbol{\xi}_{n+\frac12}\boldsymbol{\xi}_{n+\frac12}^{\top}\mid\mathcal F_n]\) satisfies \(\boldsymbol{\Sigma}_n\xrightarrow{p}\boldsymbol{\Sigma}_\infty\), where \(\boldsymbol{\Sigma}_\infty\) is a deterministic symmetric positive semidefinite matrix.
\end{enumerate}
\end{assump}

Condition~(i) allows martingale-difference noise, including mean-zero i.i.d. noise as a special case. Condition~(ii) provides the moment bound needed to verify the Lindeberg condition in Proposition~\ref{prop:multivariate-martingale-clt}. Condition~(iii) requires covariance convergence only for \(\boldsymbol{\xi}_{n+\frac12}\), as the contribution of \(\boldsymbol{\xi}_n\) is asymptotically negligible; see Section~\ref{subsec:scalar-proof-mechanism}. {For example, mean-zero i.i.d. Gaussian noise and fixed linear transformations
of i.i.d. Rademacher vectors satisfy these conditions;
see Appendices~\ref{subsec:scalar-nongaussian-experiment}--\ref{subsec:nongaussian-bilinear-pathwise}.}

\begin{assump}[Conditions on  problems]
\label{ass:B}
For \(g(\boldsymbol{x},\boldsymbol{y})=\boldsymbol{x}^\top \boldsymbol{B} \boldsymbol{y}\) with \(\boldsymbol{B}\in\mathbb R^{{D_x}\times {D_y}}\), suppose
that \(\boldsymbol{B}\) satisfies one of the following:
\begin{enumerate}[label=(\alph*)]
    \item\label{ass:B:scalar} \({D_x}={D_y}=1\) and \(\boldsymbol{B}=1\).
    \item\label{ass:B:invertible} \({D_x}={D_y}\) and \(\boldsymbol{B}\) is invertible.
    \item\label{ass:B:general} \(\boldsymbol{B}\) is nonzero with rank \(r\).
\end{enumerate}
\end{assump}

Condition~\ref{ass:B:scalar} gives the basic scalar setting studied in Section~\ref{sec:scalar}. Section~\ref{sec:bilinear} studies the multidimensional settings: Condition~\ref{ass:B:invertible} treats invertible square matrices, and Condition~\ref{ass:B:general} further allows rectangular or rank-deficient matrices.

\section{The Scalar Case}
\label{sec:scalar}

In this section, we first study the scalar bilinear problem \(g(x,y)=xy\), 
with the unique saddle point \((0,0)\). This case captures the characteristic  rotation--contraction pattern 
and provides the basis for the general result in Section~\ref{sec:bilinear}. Section~\ref{subsec:scalar-main-result} states the main result, Section~\ref{subsec:scalar-real-complex} explains the limitations of the real representation and introduces the complex one, and Section~\ref{subsec:scalar-proof-mechanism} sketches the proof.

\subsection{Main Results}
\label{subsec:scalar-main-result}

When \({D_x}={D_y}=1\), denote the limiting noise covariance in Assumption~\ref{ass:standing-noise} as
\(
\boldsymbol{\Sigma}_\infty
=
\left(\begin{smallmatrix}
\Sigma_{\infty,xx} & \Sigma_{\infty,xy}\\
\Sigma_{\infty,xy} & \Sigma_{\infty,yy}
\end{smallmatrix}\right) \in \mathbb R^{2\times 2}.
\)

\begin{thm}[Last-iterate CLT for the scalar case]
\label{thm:scalar-last-iterate-clt-main}
Suppose that Assumptions~\ref{ass:standing-stepsizes}, \ref{ass:standing-noise}, and \ref{ass:B}~\ref{ass:B:scalar} hold.
Then, as \(n\to\infty\), the last iterate of DSEG in \eqref{eq:dseg-main} satisfies
\begin{equation}
\label{eq:scalar-main-real-clt}
\frac{1}{\sqrt{\eta_n/\gamma_n}}
\begin{pmatrix}
x_n\\
y_n
\end{pmatrix}
\Rightarrow
\mathcal N\left(
\boldsymbol{0},
\frac{\Sigma_{\infty,xx}+\Sigma_{\infty,yy}}{4}\boldsymbol{I}_2
\right).
\end{equation}
\end{thm}

\begin{rema}[Interpretations of Theorem~\ref{thm:scalar-last-iterate-clt-main}]
\leavevmode
\begin{itemize}
    \item The normalized \(x\)- and \(y\)-iterates are asymptotically uncorrelated and therefore independent in the Gaussian limit, despite being coupled at every finite iteration.

    \item The two components have the same asymptotic variance, 
    which reflects the rotational structure of the scalar bilinear problem and makes the limiting covariance isotropic.

    \item Only the sum \(\Sigma_{\infty,xx}+\Sigma_{\infty,yy}\) remains because repeated rotations eliminate the variance imbalance and the cross-covariance \(\Sigma_{\infty,xy}\).

    \item The limiting distribution depends only on the limiting covariance of the update-step noise \(\boldsymbol{\xi}_{n+\frac12}\).
\end{itemize}
\end{rema}

\begin{rema}[Comparison with \citealt{hsieh2020explore}]
For \(\eta_n\asymp n^{-\alpha}\) and \(\gamma_n\asymp n^{-\beta}\), with \(0<\beta<\alpha\) and \(\alpha+\beta<1\), our CLT identifies the squared fluctuation scale \(\eta_n/\gamma_n\asymp n^{-(\alpha-\beta)}\). Under the same stepsizes, the nonlinear analysis of \citet[Theorem~3(2)]{hsieh2020explore} would yield
\(
\mathcal O\bigl(n^{-(\alpha-\beta)}+n^{-\beta}\bigr).
\)
The first term matches this scale; the second arises from a nonlinear error term and is absent in the bilinear setting.

\end{rema}

\subsection{Real vs.\ Complex Representations}
\label{subsec:scalar-real-complex}

Let $A=\left(\begin{smallmatrix}0&1\\-1&0\end{smallmatrix}\right)$.
With $u_n=(x_n,y_n)^\top$,
{substituting \eqref{eq:dseg-main-extra} into \eqref{eq:dseg-main-update} and using $A^2=-I_2$ gives}
\begin{equation}
\label{eq:scalar-one-step-recursion-main}
\boldsymbol{u}_{n+1}
{=}
\bigl((1{-}\eta_n\gamma_n)\boldsymbol{I}_2{-}\eta_n\boldsymbol{A}\bigr)\boldsymbol{u}_n
{-}\eta_n\boldsymbol{\xi}_{n+\frac12}
{+}\eta_n\gamma_n\boldsymbol{A}\boldsymbol{\xi}_n.
\end{equation}
The contraction induced by \(\boldsymbol{I}_2\) is of order \(\eta_n\gamma_n\), whereas the rotation induced by \(\boldsymbol{A}\) is of order \(\eta_n\). Their ratio is \(\gamma_n\to0\), so rotation is not a lower-order perturbation.

The real representation suffices for mean-square analysis. With
\(\boldsymbol{T}_n:=(1-\eta_n\gamma_n)\boldsymbol{I}_2-\eta_n\boldsymbol{A}\),
we have
\(
\boldsymbol{T}_n^\top\boldsymbol{T}_n
=
\bigl((1-\eta_n\gamma_n)^2+\eta_n^2\bigr)\boldsymbol{I}_2.
\)
Since \(\eta_n/\gamma_n\to0\), the rotational contribution
\(\eta_n^2\) is negligible relative to the contraction
\(\eta_n\gamma_n\). Thus, the last-iterate mean-square rates follow
from the analysis of \citet{hsieh2020explore}.

This argument controls only the total mean square, i.e., the trace of
the second-moment matrix, whereas the CLT requires the full matrix.
Let \(\boldsymbol{V}_n:=\mathbb E[\boldsymbol{u}_n\boldsymbol{u}_n^\top]\), and denote the noise contribution in its recursion by \(\boldsymbol{Q}_n\). Then
\(
\boldsymbol{V}_{n+1}=\boldsymbol{T}_n\boldsymbol{V}_n\boldsymbol{T}_n^\top+\boldsymbol{Q}_n,
\)
where
\(
\boldsymbol{T}_n\boldsymbol{V}_n\boldsymbol{T}_n^\top
=\)
\[
(1-\eta_n\gamma_n)^2\boldsymbol{V}_n
+
(1-\eta_n\gamma_n)\eta_n(\boldsymbol{V}_n\boldsymbol{A}-\boldsymbol{A}\boldsymbol{V}_n)
+
\eta_n^2\boldsymbol{A}\boldsymbol{V}_n\boldsymbol{A}^\top.
\]
For \(\boldsymbol{V}_n=\left(\begin{smallmatrix}V_{n,xx}&V_{n,xy}\\V_{n,xy}&V_{n,yy}\end{smallmatrix}\right)\), we have \(\boldsymbol{V}_n\boldsymbol{A}-\boldsymbol{A}\boldsymbol{V}_n=\left(\begin{smallmatrix}-2V_{n,xy}&V_{n,xx}-V_{n,yy}\\V_{n,xx}-V_{n,yy}&2V_{n,xy}\end{smallmatrix}\right)\). 
Thus, the first-order rotational term couples the variance difference
and cross-covariance. Although its trace is zero, it affects the full
matrix, making the real representation less convenient for CLT analysis.

Define
\(
z_n:=x_n+\mathrm{i}y_n,
\)
\(
\varepsilon_n:=\xi_{x,n}+\mathrm{i}\xi_{y,n},
\)
and
\(
\varepsilon_{n+\frac12}:=\xi_{x,n+\frac12}+\mathrm{i}\xi_{y,n+\frac12}.
\)
Then \eqref{eq:scalar-one-step-recursion-main} becomes
\begin{equation}
\label{eq:scalar-complex-recursion-main}
z_{n+1}
=
(1-\eta_n\gamma_n+\mathrm{i}\eta_n)z_n
-\eta_n\varepsilon_{n+\frac12}
-\mathrm{i}\eta_n\gamma_n\varepsilon_n.
\end{equation}
For a {centered} complex random variable \(\mathrm{Z}=\mathrm{X}+\mathrm{i}\mathrm{Y}\), the variance \(\mathbb E[\mathrm{Z}\overline{\mathrm{Z}}]= \mathbb E[\mathrm{X}^2]+\mathbb E[\mathrm{Y}^2]\) records the total variance of \(\mathrm{X}\) and \(\mathrm{Y}\), whereas the pseudo-variance satisfies
\begin{equation}
\label{eq:complex-pseudo-covariance}
\mathbb E[\mathrm{Z}^2]
=
\mathbb E[\mathrm{X}^2]-\mathbb E[\mathrm{Y}^2]
+
2\mathrm{i}\mathbb E[\mathrm{X}\mathrm{Y}],
\end{equation}
and records the variance difference and cross-covariance between \(\mathrm{X}\) and \(\mathrm{Y}\).
Multiplication by \(d_n:=1-\eta_n\gamma_n+\mathrm{i}\eta_n\) multiplies these quantities by \(|d_n|^2\) and \(d_n^2\), respectively. The complex representation therefore separates the contraction and rotational effects, which is central to the last-iterate CLT.

\subsection{Proof Sketch}
\label{subsec:scalar-proof-mechanism}
The starting point is the normalized scalar recursion in complex representation. Let {\(\kappa_n:=\eta_n/\gamma_n\)}, 
\(\check z_n:=z_n/\sqrt{\kappa_n}\). With \(d_n=1-\eta_n\gamma_n+\mathrm{i}\eta_n\),
dividing
\eqref{eq:scalar-complex-recursion-main} by \(\sqrt{\kappa_{n+1}}\) gives
\begin{equation}
\label{eq:scalar-normalized-expansion}
\check z_{n+1}
=
d_n\check z_n
-\sqrt{\eta_n\gamma_n}\varepsilon_{n+\frac12}
+\rho_{n+1},
\end{equation}
{where $\rho_{n+1}$ collects
$(\sqrt{\kappa_n/\kappa_{n+1}}-1)d_n\check z_n$
and the higher-order noise terms}. This is because we assume $\gamma_n \to 0$.

The proof proceeds in three steps: approximate the normalized iterate by a complex martingale difference array, establish its conditional variance and pseudo-variance limits, and reduce the result to a real-vector martingale CLT.

\textbf{Step 1: Complex martingale difference approximation.}
Define \(\Phi_{n,k}:=\prod_{\ell=k+1}^{n}d_\ell\), with \(\Phi_{n,n}=1\). Iterating \eqref{eq:scalar-normalized-expansion} and controlling the remainder gives
\[
\check z_{n+1}
=
\mathrm{M}_n+o_p(1),
\
\mathrm{M}_n:=
-\sum_{k=0}^{n}
\Phi_{n,k}\sqrt{\eta_k\gamma_k}\varepsilon_{k+\frac12}.
\]
The summands in \(\mathrm{M}_n\) form a complex martingale difference array, so Proposition~\ref{prop:multivariate-martingale-clt}, which is stated for real vectors, cannot be applied directly. We therefore first determine the conditional variance and pseudo-variance sums of this array.

\textbf{Step 2: Variance and pseudo-variance limits.}
These sums satisfy
\begin{align*}
\sum_{k=0}^{n}
\eta_k\gamma_k|\Phi_{n,k}|^2
\mathbb E\left[
\left|\varepsilon_{k+\frac12}\right|^2
\mid\mathcal F_k
\right]
&\xrightarrow{p}
\frac{\Sigma_{\infty,xx}+\Sigma_{\infty,yy}}{2},
\nonumber\\
\sum_{k=0}^{n}
\eta_k\gamma_k\Phi_{n,k}^2
\mathbb E\left[
\varepsilon_{k+\frac12}^2
\mid\mathcal F_k
\right]
&\xrightarrow{p}
0.
\end{align*}
The variance sum contains no rotating factor. By contrast, the pseudo-variance sum contains
\(
\Phi_{n,k}^2=\prod_{\ell=k+1}^{n}d_\ell^2,
\)
where \(d_\ell=1-\eta_\ell\gamma_\ell+\mathrm{i}\eta_\ell\). Intuitively, because the rotation of order \(\eta_\ell\) dominates the contraction of order \(\eta_\ell\gamma_\ell\), the terms point in more and more directions in the complex plane before their magnitudes decay substantially, so their contributions cancel asymptotically.

\textbf{Step 3: Reduction to a real-vector CLT.}
Let \(\mathrm{M}_n=\mathrm{X}_n+\mathrm{i}\mathrm{Y}_n\). Combining the preceding limits with \eqref{eq:complex-pseudo-covariance} shows that the conditional covariance between \(\mathrm{X}_n\) and \(\mathrm{Y}_n\) converges to zero, and their conditional variances converge to the same limit,
\(
\frac{\Sigma_{\infty,xx}+\Sigma_{\infty,yy}}{4}.
\)
Equivalently, the conditional covariance matrix of \((\mathrm{X}_n,\mathrm{Y}_n)^\top\) converges in probability to
\(
\frac{\Sigma_{\infty,xx}+\Sigma_{\infty,yy}}{4}\boldsymbol{I}_2,
\)
verifying Condition~(i) of Proposition~\ref{prop:multivariate-martingale-clt}.
The uniform \((2+\delta)\)-moment bound in Assumption~\ref{ass:standing-noise}~(ii) implies Condition~(ii). {Proposition}~\ref{prop:multivariate-martingale-clt} and Slutsky's theorem then yield Theorem~\ref{thm:scalar-last-iterate-clt-main}.

\textbf{A different regime: \(\gamma_n\to\gamma_\infty>0\).}
{In this regime, rotation and contraction are of the same order, so
the terms undergo only bounded rotation before substantial decay, and
the pseudo-variance sum need not vanish.
Moreover, both noise terms in \eqref{eq:scalar-complex-recursion-main} have
coefficients of order $\eta_n$, so the exploration-step noise term
$-\mathrm{i}\eta_n\gamma_n\varepsilon_n$ may also affect the limiting
covariance. We leave this case for future research.}

\section{The General Case}
\label{sec:bilinear}

In this section, we focus on the general bilinear problem{.} 
Section~\ref{subsec:invertible-bilinear-reduction} uses the singular value decomposition (SVD) to reduce the general problem to coupled scalar components, Section~\ref{subsec:invertible-bilinear-main-result} states the main results, and Section~\ref{subsec:invertible-bilinear-proof-mechanism} presents the arguments additional to those in Section~\ref{subsec:scalar-proof-mechanism}.

\subsection{SVD Reduction}
\label{subsec:invertible-bilinear-reduction}

Consider the bilinear objective \(g(\boldsymbol{x},\boldsymbol{y})=\boldsymbol{x}^\top \boldsymbol{B}\boldsymbol{y}\), where \(\boldsymbol{B}\in\mathbb R^{{D_x}\times {D_y}}\) has rank \(r\). 
Let the SVD of \(\boldsymbol{B}\) be 
\begin{equation}
\label{eq:general-bilinear-svd}
\begin{aligned}
\boldsymbol{B}&=\boldsymbol{P}\boldsymbol{\Lambda}\boldsymbol{Q}^\top,
\quad
\boldsymbol{P}\in\mathbb R^{{D_x}\times {D_x}},
\quad
\boldsymbol{Q}\in\mathbb R^{{D_y}\times {D_y}}, \\
\boldsymbol{\Lambda} & \in\mathbb R^{{D_x}\times {D_y}}
\text{ with }
\boldsymbol{\Lambda}_{jk}
=
\begin{cases}
\sigma_j>0, & j=k\le r,\\
0, & \text{otherwise}.
\end{cases}
\end{aligned}
\end{equation}
where \(\boldsymbol{P}\) and \(\boldsymbol{Q}\) are orthogonal. {We first fix an arbitrary deterministic SVD of $B$.}

Define \(\widetilde{\boldsymbol{P}}:=\left(\begin{smallmatrix}\boldsymbol{P}&\boldsymbol{0}\\\boldsymbol{0}&\boldsymbol{Q}\end{smallmatrix}\right)\), \(\widetilde{\boldsymbol{u}}_n:=\widetilde{\boldsymbol{P}}^\top \boldsymbol{u}_n\), and \(\widetilde{\boldsymbol{\xi}}_n:=\widetilde{\boldsymbol{P}}^\top\boldsymbol{\xi}_n\), and \(\widetilde{\boldsymbol{\xi}}_{n+\frac12} = \widetilde{\boldsymbol{P}}^\top\boldsymbol{\xi}_{n+\frac12}\). With \(\widetilde{\boldsymbol{u}}_n=(\widetilde{\boldsymbol{x}}_n^\top,\widetilde{\boldsymbol{y}}_n^\top)^\top\), we have \(\widetilde{\boldsymbol{x}}_n=\boldsymbol{P}^\top \boldsymbol{x}_n\) and \(\widetilde{\boldsymbol{y}}_n=\boldsymbol{Q}^\top \boldsymbol{y}_n\). Because \(\widetilde{\boldsymbol{P}}\) is orthogonal, results for the transformed iterates translate directly to the original iterates.

Let
\(
\widetilde{\boldsymbol{A}}
:=
\left(\begin{smallmatrix}
\boldsymbol{0}&\boldsymbol{\Lambda}\\
-\boldsymbol{\Lambda}^\top&\boldsymbol{0}
\end{smallmatrix}\right).
\)
From \eqref{eq:dseg-main}, we have
\begin{equation}
\label{eq:general-bilinear-transformed-recursion}
\widetilde{\boldsymbol{u}}_{n+1}
{=}
\bigl(\boldsymbol{I}_{{D_x}+{D_y}}{-}\eta_n\widetilde{\boldsymbol{A}}+\eta_n\gamma_n\widetilde{\boldsymbol{A}}^2\bigr)\widetilde{\boldsymbol{u}}_n
-\eta_n\widetilde{\boldsymbol{\xi}}_{n+\frac12}
+\eta_n\gamma_n\widetilde{\boldsymbol{A}}\widetilde{\boldsymbol{\xi}}_n.
\end{equation}
Moreover,
\(
\widetilde{\boldsymbol{A}}^2
=
-\operatorname{diag}(\boldsymbol{\Lambda}\boldsymbol{\Lambda}^\top,\boldsymbol{\Lambda}^\top\boldsymbol{\Lambda}).
\)
Thus, the deterministic part in \eqref{eq:general-bilinear-transformed-recursion} separates across singular-vector components. For each \(j\le r\), the pair \((\widetilde x_{j,n},\widetilde y_{j,n})\) follows the scalar recursion with coefficient \(\sigma_j\),
which determines rotation rates.

The transformed update-step noise has conditional covariance
\(
\widetilde{\boldsymbol{\Sigma}}_n
{=}
\widetilde{\boldsymbol{P}}^\top\boldsymbol{\Sigma}_n\widetilde{\boldsymbol{P}}
\xrightarrow{p}
\widetilde{\boldsymbol{\Sigma}}_\infty
{:=}
\widetilde{\boldsymbol{P}}^\top\boldsymbol{\Sigma}_\infty\widetilde{\boldsymbol{P}}.
\)
Although the deterministic part separates across singular values, the transformed noise may remain correlated across components,
which determine the structure of the limiting covariance.

\subsection{Main Results}
\label{subsec:invertible-bilinear-main-result}

We first consider an invertible square \(\boldsymbol{B}\) with \({D_x}={D_y}=d\), and introduce some notation for the theorem.

We partition the limiting covariance of the transformed {update}-step noise \(\widetilde{\boldsymbol{\xi}}_{n+\frac12}\) in \eqref{eq:general-bilinear-transformed-recursion} as
\begin{equation}
\label{eq:noise-cov-partition}
\widetilde{\boldsymbol{\Sigma}}_\infty
{:=}
\begin{pmatrix}
\boldsymbol{P}^\top&\boldsymbol{0}\\
\boldsymbol{0}&\boldsymbol{Q}^\top
\end{pmatrix}
\boldsymbol{\Sigma}_\infty
\begin{pmatrix}
\boldsymbol{P}&\boldsymbol{0}\\
\boldsymbol{0}&\boldsymbol{Q}
\end{pmatrix}
{=}
\begin{pmatrix}
\widetilde{\boldsymbol{\Sigma}}_{\infty,xx} & \widetilde{\boldsymbol{\Sigma}}_{\infty,xy}\\
\widetilde{\boldsymbol{\Sigma}}_{\infty,xy}^\top & \widetilde{\boldsymbol{\Sigma}}_{\infty,yy}
\end{pmatrix}.
\end{equation}

Next, let \(\boldsymbol{\Lambda}=\operatorname{diag}(\sigma_1,\ldots,\sigma_d)\). For \(\boldsymbol{M}\in\mathbb R^{d\times d}\), define the linear operator \(\mathcal R_{\boldsymbol{\Lambda}}:\mathbb R^{d\times d}\to\mathbb R^{d\times d}\) by
\begin{equation}
\label{eq:singular-value-covariance-operator}
\bigl[\mathcal R_{\boldsymbol{\Lambda}}(\boldsymbol{M})\bigr]_{jk}
:=
\mathbf 1_{\{\sigma_j=\sigma_k\}}
\frac{\boldsymbol{M}_{jk}}{\sigma_j^2+\sigma_k^2},
\quad
1\le j,k\le d.
\end{equation}
This operator retains only the entries associated with equal singular values and removes the cross terms between distinct singular values. Let \(\bar\sigma_1,\ldots,\bar\sigma_s\) be the distinct singular values, and define \(\mathcal I_q:=\{j:\sigma_j=\bar\sigma_q\}\). Assume that the singular values are indexed so that
\(
\mathcal I_q=\{m_{q-1}+1,\ldots,m_q\}
\)
for some \(0=m_0<m_1<\cdots<m_s=d\). Then
\begin{equation*}
\mathcal R_{\boldsymbol{\Lambda}}(\boldsymbol{M})
=
\operatorname{diag}\left(
\frac{\boldsymbol{M}_{\mathcal I_1,\mathcal I_1}}{2\bar\sigma_1^2},
\ldots,
\frac{\boldsymbol{M}_{\mathcal I_s,\mathcal I_s}}{2\bar\sigma_s^2}
\right).
\end{equation*}
Thus, \(\mathcal R_{\boldsymbol{\Lambda}}(\boldsymbol{M})\) is block diagonal across the distinct singular values, and the block associated with \(\bar\sigma_q\) is scaled by \(1/(2\bar\sigma_q^2)\).

\begin{thm}[Last-iterate CLT for an invertible \(\boldsymbol{B}\)]
\label{thm:invertible-bilinear-last-iterate-clt-main}
Suppose that Assumptions~\ref{ass:standing-stepsizes}, \ref{ass:standing-noise}, and \ref{ass:B}~\ref{ass:B:invertible} hold.
Using the notation in \eqref{eq:general-bilinear-svd}, \eqref{eq:noise-cov-partition}, and \eqref{eq:singular-value-covariance-operator}, define
\begin{equation}
\label{eq:invertible-bilinear-transformed-covariance}
\boldsymbol{\Omega}_\infty
:=
\frac12
\begin{pmatrix}
\mathcal R_{\boldsymbol{\Lambda}}
\bigl(
\widetilde{\boldsymbol{\Sigma}}_{\infty,xx}
+
\widetilde{\boldsymbol{\Sigma}}_{\infty,yy}
\bigr)
&
\mathcal R_{\boldsymbol{\Lambda}}
\bigl(
\widetilde{\boldsymbol{\Sigma}}_{\infty,xy}
-
\widetilde{\boldsymbol{\Sigma}}_{\infty,xy}^\top
\bigr)
\\
\mathcal R_{\boldsymbol{\Lambda}}
\bigl(
\widetilde{\boldsymbol{\Sigma}}_{\infty,xy}^\top
-
\widetilde{\boldsymbol{\Sigma}}_{\infty,xy}
\bigr)
&
\mathcal R_{\boldsymbol{\Lambda}}
\bigl(
\widetilde{\boldsymbol{\Sigma}}_{\infty,xx}
+
\widetilde{\boldsymbol{\Sigma}}_{\infty,yy}
\bigr)
\end{pmatrix}.
\end{equation}
Then, as \(n\to\infty\),
\begin{equation}
\label{eq:invertible-bilinear-transformed-real-clt}
\frac{1}{\sqrt{\eta_n/\gamma_n}}
\begin{pmatrix}
\boldsymbol{P}^\top \boldsymbol{x}_n\\
\boldsymbol{Q}^\top \boldsymbol{y}_n
\end{pmatrix}
\Rightarrow
\mathcal N(\boldsymbol{0},\boldsymbol{\Omega}_\infty).
\end{equation}
Consequently,
\begin{equation}
\label{eq:invertible-bilinear-main-real-clt}
\frac{1}{\sqrt{\eta_n/\gamma_n}}
\begin{pmatrix}
\boldsymbol{x}_n\\
\boldsymbol{y}_n
\end{pmatrix}
\Rightarrow
\mathcal N\left(
\boldsymbol{0},
\begin{pmatrix}
\boldsymbol{P}&\boldsymbol{0}\\
\boldsymbol{0}&\boldsymbol{Q}
\end{pmatrix}
\boldsymbol{\Omega}_\infty
\begin{pmatrix}
\boldsymbol{P}^\top&\boldsymbol{0}\\
\boldsymbol{0}&\boldsymbol{Q}^\top
\end{pmatrix}
\right).
\end{equation}
\end{thm}

The normalization agrees with Theorem~\ref{thm:scalar-last-iterate-clt-main}; the main distinction lies in the covariance structure.

\begin{rema}[Marginal asymptotic distributions]
Let
\(
\boldsymbol{V}_\infty
:=
\frac12
\mathcal R_{\boldsymbol{\Lambda}}
\bigl(
\widetilde{\boldsymbol{\Sigma}}_{\infty,xx}
+
\widetilde{\boldsymbol{\Sigma}}_{\infty,yy}
\bigr).
\)
Theorem~\ref{thm:invertible-bilinear-last-iterate-clt-main} implies
\[
\frac{\boldsymbol{x}_n}{\sqrt{\eta_n/\gamma_n}}
\Rightarrow
\mathcal N(\boldsymbol{0},\boldsymbol{P}\boldsymbol{V}_\infty \boldsymbol{P}^\top),
\
\frac{\boldsymbol{y}_n}{\sqrt{\eta_n/\gamma_n}}
\Rightarrow
\mathcal N(\boldsymbol{0},\boldsymbol{Q}\boldsymbol{V}_\infty \boldsymbol{Q}^\top).
\]
Thus, the transformed \(\boldsymbol{x}\)- and \(\boldsymbol{y}\)-iterates have the same marginal asymptotic covariance, reflecting their symmetric roles in the bilinear interaction, and this covariance depends only on \(\widetilde{\boldsymbol{\Sigma}}_{\infty,xx}+\widetilde{\boldsymbol{\Sigma}}_{\infty,yy}\). The noise cross-covariance \(\widetilde{\boldsymbol{\Sigma}}_{\infty,xy}\) contributes only to their asymptotic cross-covariance.
\end{rema}

\begin{rema}[Asymptotic cross-covariance]
Let
\(
\boldsymbol{C}_\infty
:=
\frac12
\mathcal R_{\boldsymbol{\Lambda}}
\bigl(
\widetilde{\boldsymbol{\Sigma}}_{\infty,xy}
-
\widetilde{\boldsymbol{\Sigma}}_{\infty,xy}^\top
\bigr).
\)
{Under additional conditions
ensuring convergence of second moments, we have}
$\operatorname{Cov}(\boldsymbol{x}_n,\boldsymbol{y}_n)
=(\eta_n/\gamma_n)\boldsymbol{P} \boldsymbol{C}_\infty \boldsymbol{Q}^\top+o(\eta_n/\gamma_n)$.
Hence, only the antisymmetric part of the noise cross-covariance contributes. In particular, the antisymmetric contribution vanishes in the scalar
case and when all singular values are distinct, since
\(\mathcal R_{\boldsymbol{\Lambda}}\) then retains only diagonal entries.
\end{rema}

\begin{rema}[Block structure across singular values]
The operator \(\mathcal R_{\boldsymbol{\Lambda}}\) defined in
\eqref{eq:singular-value-covariance-operator} retains only entries
corresponding to equal singular values, 
{scaling each block associated
with a positive singular value \(\sigma\) by \(1/(2\sigma^2)\).}
Consequently, \(\boldsymbol{\Omega}_\infty\) is block diagonal across
distinct singular values, reflecting the elimination of interactions
between blocks with different rotation rates; see
Section~\ref{subsec:invertible-bilinear-proof-mechanism}.
{For fixed \(B\), cross-covariances across distinct singular
values vanish asymptotically, though smaller gaps may slow finite-\(n\)
convergence; see Appendix~\ref{subsec:small-singular-value-gaps}.}

For comparison, the asymptotic covariance \(\boldsymbol{V}\) in standard linear stochastic approximation satisfies the Lyapunov equation
\(
\boldsymbol{H}\boldsymbol{V}+\boldsymbol{V}\boldsymbol{H}^\top=\boldsymbol{\Sigma}
\)
\citep[Chapter~10]{kushner2003stochastic}. Taking \(\boldsymbol{H}=\operatorname{diag}(\lambda_1,\ldots,\lambda_d)\), we obtain
\(
\boldsymbol{V}_{jk}=\boldsymbol{\Sigma}_{jk}/(\lambda_j+\lambda_k).
\)
Thus, cross terms associated with different eigenvalues generally remain whenever \(\boldsymbol{\Sigma}_{jk}\ne0\), unlike in our setting.
\end{rema}

For rank-deficient or rectangular \(\boldsymbol{B}\), the result follows by restricting the transformed recursion to the components associated with positive singular values.

\begin{cor}[{Projected} Last-iterate CLT for a general \(\boldsymbol{B}\)]
\label{cor:general-bilinear-positive-singular-last-iterate-clt-main}
Suppose that Assumptions~\ref{ass:standing-stepsizes}, \ref{ass:standing-noise}, and \ref{ass:B}~\ref{ass:B:general} hold.
Let \(\boldsymbol{P}_r\) and \(\boldsymbol{Q}_r\) contain the first \(r\) columns of \(\boldsymbol{P}\) and \(\boldsymbol{Q}\) in \eqref{eq:general-bilinear-svd}, and let
\(
\boldsymbol{\Lambda}_r:=\operatorname{diag}(\sigma_1,\ldots,\sigma_r).
\)
For \(a,b\in\{x,y\}\), define
\(
\widetilde{\boldsymbol{\Sigma}}_{\infty,ab}^{(r)}
:=
[\widetilde{\boldsymbol{\Sigma}}_{\infty,ab}]_{1:r,1:r},
\)
and let \(\mathcal R_{\boldsymbol{\Lambda}_r}\) be defined as in \eqref{eq:singular-value-covariance-operator}. Set \(\boldsymbol{\Omega}_{\infty,r}
:=\)
\begin{equation*}
\frac12\begin{pmatrix}
\mathcal R_{\boldsymbol{\Lambda}_r}
\bigl(
\widetilde{\boldsymbol{\Sigma}}_{\infty,xx}^{(r)}
{+}
\widetilde{\boldsymbol{\Sigma}}_{\infty,yy}^{(r)}
\bigr)
&
\mathcal R_{\boldsymbol{\Lambda}_r}
\bigl(
\widetilde{\boldsymbol{\Sigma}}_{\infty,xy}^{(r)}
{-}
(\widetilde{\boldsymbol{\Sigma}}_{\infty,xy}^{(r)})^\top
\bigr)
\\
\mathcal R_{\boldsymbol{\Lambda}_r}
\bigl(
(\widetilde{\boldsymbol{\Sigma}}_{\infty,xy}^{(r)})^\top
{-}
\widetilde{\boldsymbol{\Sigma}}_{\infty,xy}^{(r)}
\bigr)
&
\mathcal R_{\boldsymbol{\Lambda}_r}
\bigl(
\widetilde{\boldsymbol{\Sigma}}_{\infty,xx}^{(r)}
{+}
\widetilde{\boldsymbol{\Sigma}}_{\infty,yy}^{(r)}
\bigr)
\end{pmatrix}.
\end{equation*}
Define
\(
\widetilde{\boldsymbol{u}}_n^{(r)}
:=
\bigl((\boldsymbol{P}_r^\top \boldsymbol{x}_n)^\top,(\boldsymbol{Q}_r^\top \boldsymbol{y}_n)^\top\bigr)^\top.
\)
Then, as \(n\to\infty\),
\(
\widetilde{\boldsymbol{u}}_n^{(r)}/\sqrt{\eta_n/\gamma_n}
\Rightarrow
\mathcal N(\boldsymbol{0},\boldsymbol{\Omega}_{\infty,r}).
\)
\end{cor}

Returning to the original variables, we now explicitly define \(\boldsymbol{S}_r:=\operatorname{diag}(\boldsymbol{P}_r,\boldsymbol{Q}_r)\) and \(\boldsymbol{u}_n^{(r)}:=\boldsymbol{S}_r\widetilde{\boldsymbol{u}}_n^{(r)}=\bigl((\boldsymbol{P}_r\boldsymbol{P}_r^\top \boldsymbol{x}_n)^\top,(\boldsymbol{Q}_r\boldsymbol{Q}_r^\top \boldsymbol{y}_n)^\top\bigr)^\top\). Then
\(
\boldsymbol{u}_n^{(r)}/\sqrt{\eta_n/\gamma_n}
\Rightarrow
\mathcal N\bigl(\boldsymbol{0},\boldsymbol{S}_r\boldsymbol{\Omega}_{\infty,r}\boldsymbol{S}_r^\top\bigr).
\)
{The result covers only components associated with positive singular
values. Those associated with zero singular values behave differently;
see {Appendix~\ref{subsec:extended-discussion}}.}

\begin{rema}[Invariance to the SVD choice]
{Within repeated positive-singular-value blocks, a common orthogonal
change of the left and right singular-vector bases changes the limiting
covariance of the transformed iterate, but leaves that of the original
iterate unchanged. The projected CLT is also independent of the choice
of null-space bases.}
\end{rema}

{Relaxation of Assumption~\ref{ass:standing-stepsizes}, extensions to nonlinear $F$ and implications for statistical inference and algorithm design are also discussed in Appendix~\ref{app:full-results}.}

\subsection{General-Case Argument: Singular-Value Interactions}
\label{subsec:invertible-bilinear-proof-mechanism}

The proof of Theorem~\ref{thm:invertible-bilinear-last-iterate-clt-main} extends the scalar argument in Section~\ref{subsec:scalar-proof-mechanism}. Steps~1 and 3 carry over nearly without modification. The new issue arises in Step~2, where components associated with different singular values rotate at different rates and interact through the covariance terms. We therefore focus on these singular-value interactions, retaining only the necessary details for the parts that parallel the scalar case.

Following Section~\ref{subsec:scalar-real-complex}, we first rewrite \eqref{eq:general-bilinear-transformed-recursion} in complex form.
For an invertible \(\boldsymbol{B}\), define
\(
\boldsymbol{z}_n:=\boldsymbol{P}^\top \boldsymbol{x}_n+\mathrm{i}\boldsymbol{Q}^\top \boldsymbol{y}_n
\),
\(
\boldsymbol{\varepsilon}_n:=\boldsymbol{P}^\top\boldsymbol{\xi}_{x,n}+\mathrm{i}\boldsymbol{Q}^\top\boldsymbol{\xi}_{y,n}
\),
and
\(
\boldsymbol{\varepsilon}_{n+\frac12}:=\boldsymbol{P}^\top\boldsymbol{\xi}_{x,n+\frac12}+\mathrm{i}\boldsymbol{Q}^\top\boldsymbol{\xi}_{y,n+\frac12}.
\)
Then
\(
\boldsymbol{z}_{n+1}
=
\boldsymbol{D}_n\boldsymbol{z}_n
-\eta_n\boldsymbol{\varepsilon}_{n+\frac12}
-\mathrm{i}\eta_n\gamma_n\boldsymbol{\Lambda}\boldsymbol{\varepsilon}_n,
\)
where
\(
\boldsymbol{D}_n:=\operatorname{diag}(d_{1,n},\ldots,d_{d,n})
\)
and
\(
d_{j,n}:=1-\sigma_j^2\eta_n\gamma_n+\mathrm{i}\sigma_j\eta_n.
\)

Let
\(
\check{\boldsymbol{z}}_n:=\boldsymbol{z}_n/\sqrt{\eta_n/\gamma_n}.
\)
As in Step~1 of Section~\ref{subsec:scalar-proof-mechanism}, iterating the normalized recursion and controlling the initial condition and remainder gives
\(
\check{\boldsymbol{z}}_{n+1}
=
\mathbf{M}_n+o_p(1),
\)
where
\(
\mathbf{M}_n
:=
-\sum_{k=0}^{n}
\boldsymbol{\Phi}_{n,k}\sqrt{\eta_k\gamma_k}\,
\boldsymbol{\varepsilon}_{k+\frac12},
\)
\(
\boldsymbol{\Phi}_{n,k}:=\operatorname{diag}(\Phi_{1,n,k},\ldots,\Phi_{d,n,k})
\)
and
\(
\Phi_{j,n,k}:=\prod_{m=k+1}^{n}d_{j,m}.
\)

Let
\(
\boldsymbol{\Gamma}_n
:=
\sum_{k=0}^{n}
\eta_k\gamma_k
\boldsymbol{\Phi}_{n,k}
\mathbb E[
\boldsymbol{\varepsilon}_{k+\frac12}
\boldsymbol{\varepsilon}_{k+\frac12}^{\mathsf H}
|\mathcal F_k
]
\boldsymbol{\Phi}_{n,k}^{\mathsf H}
\)
and
\(
\boldsymbol{\Pi}_n
:=
\sum_{k=0}^{n}
\eta_k\gamma_k
\boldsymbol{\Phi}_{n,k}
\mathbb E[
\boldsymbol{\varepsilon}_{k+\frac12}
\boldsymbol{\varepsilon}_{k+\frac12}^{\top}
|\mathcal F_k
]
\boldsymbol{\Phi}_{n,k}^{\top}
\)
denote the conditional covariance and pseudo-covariance sums of the martingale array defining \(\mathbf{M}_n\), respectively. Define
\(
\boldsymbol{H}_\infty
:=
\widetilde{\boldsymbol{\Sigma}}_{\infty,xx}
+
\widetilde{\boldsymbol{\Sigma}}_{\infty,yy}
+
\mathrm{i}
\bigl(
\widetilde{\boldsymbol{\Sigma}}_{\infty,xy}^{\top}
-
\widetilde{\boldsymbol{\Sigma}}_{\infty,xy}
\bigr).
\)
Then, entrywise,
\begin{equation*}
(\boldsymbol{\Gamma}_n)_{j\ell}
\xrightarrow{p}
\mathbf 1_{\{\sigma_j=\sigma_\ell\}}
\frac{(\boldsymbol{H}_\infty)_{j\ell}}{\sigma_j^2+\sigma_\ell^2},
\quad
(\boldsymbol{\Pi}_n)_{j\ell}
\xrightarrow{p}
0.
\end{equation*}

The entry \((\boldsymbol{\Gamma}_n)_{j\ell}\) contains
\(
\Phi_{j,n,k}\overline{\Phi_{\ell,n,k}},
\)
which represents relative rotation determined by \(\sigma_j-\sigma_\ell\). If \(\sigma_j\ne\sigma_\ell\), the relative rotation averages out the corresponding entry by the same argument as in Step~2 of Section~\ref{subsec:scalar-proof-mechanism}; if \(\sigma_j=\sigma_\ell\), the corresponding covariance block persists. 
In contrast,
{the} entry \((\boldsymbol{\Pi}_n)_{j\ell}\) contains
\(
\Phi_{j,n,k}\Phi_{\ell,n,k}
\),
which represents joint rotation determined by \(\sigma_j+\sigma_\ell>0\).
Following Step~2 of Section~\ref{subsec:scalar-proof-mechanism} again, all pseudo-covariance entries vanish. These limits give rise to the operator \(\mathcal R_{\boldsymbol{\Lambda}}\) in \eqref{eq:singular-value-covariance-operator} and the covariance matrix \(\boldsymbol{\Omega}_\infty\) in \eqref{eq:invertible-bilinear-transformed-covariance}.

The remaining conversion from complex to real form and the application of Proposition~\ref{prop:multivariate-martingale-clt} proceed as Step~3 of Section~\ref{subsec:scalar-proof-mechanism},
yielding \eqref{eq:invertible-bilinear-transformed-real-clt} and \eqref{eq:invertible-bilinear-main-real-clt}.

\section{Numerical Experiments}
\label{sec:numerical}
\begin{figure}[!t]
    \centering
    \includegraphics[width=\columnwidth]
    {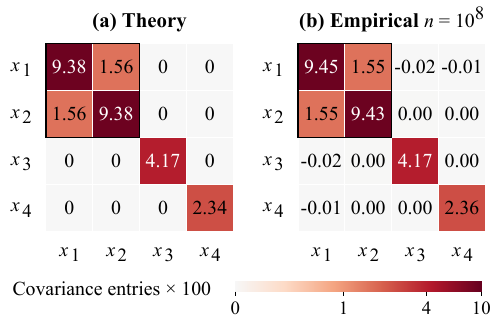}
\caption{{Marginal covariance of the normalized transformed
\(\boldsymbol{x}\)-iterate: (a) theoretical; (b) empirical from
\(200{,}000\) independent terminal samples.
Entries are multiplied by \(10^2\).}}
    \label{fig:full-omega-heatmap}
\end{figure}

For \(\boldsymbol{B}{=}2\boldsymbol{R}_{-\pi/4}{\oplus}\operatorname{diag}(3,4)\), where \(\boldsymbol{R}_{\theta}{:=}\)\(\left(\begin{smallmatrix}\cos\theta&-\sin\theta\\ \sin\theta&\cos\theta\end{smallmatrix}\right)\) and \(\oplus\) denotes block-diagonal direct sum, one SVD is given by \(\boldsymbol{P}{=}\boldsymbol{I}_4\), \(\boldsymbol{\Lambda}{=}\operatorname{diag}(2,2,3,4)\), and \(\boldsymbol{Q}{=}\boldsymbol{R}_{\pi/4}{\oplus}\boldsymbol{I}_2\). Let \(\boldsymbol{J}_4{\in}\mathbb{R}^{4\times4}\) denote the all-ones matrix. We use Gaussian noise with \(\boldsymbol{\Sigma}_{\infty,xx}{=}0.75\boldsymbol{I}_4{+}0.25\boldsymbol{J}_4\), \(\boldsymbol{\Sigma}_{\infty,yy}{=}\boldsymbol{I}_4/2\), and \(\boldsymbol{\Sigma}_{\infty,xy}{=}0.1\boldsymbol{I}_4\). Then \(\widetilde{\boldsymbol{\Sigma}}_{\infty,xx}{+}\widetilde{\boldsymbol{\Sigma}}_{\infty,yy}{=}1.25\boldsymbol{I}_4{+}0.25\boldsymbol{J}_4\) has no zero entries. Moreover, \(\widetilde{\boldsymbol{\Sigma}}_{\infty,xy}
{=}0.1\boldsymbol{Q}\) has a nonzero antisymmetric part in the singular-value-\(2\) block, yielding nonzero \(x\)--\(y\) cross-covariances. 
{We initialize \(P^\top x_0=\mathbf 1_4/2\) and
\(Q^\top y_0=-\mathbf 1_4/2\), and use
\(\eta_t=0.244(t+100)^{-1/2}\) and
\(\gamma_t=0.320(t+100)^{-1/4}\).
Since the recursion is linear and the noise is Gaussian, the finite-time
iterates are Gaussian. We recursively compute their moments and draw
\(200{,}000\) independent terminal samples of the normalized transformed
last iterate from the resulting Gaussian distribution.}

{The results in Figure~\ref{fig:full-omega-heatmap} agree with
the limiting marginal covariance in
\eqref{eq:invertible-bilinear-transformed-covariance}.
The empirical \(x\)-marginal covariance closely matches theory:
covariances across distinct singular values vanish theoretically
and are negligible empirically, while the nonzero off-diagonal entries
within the repeated-singular-value block are reproduced.
The extended version includes the \(y\)-marginal and \(x\)--\(y\)
cross-covariances, Gaussianity diagnostics under non-Gaussian noise,
and experiments on the effects of small singular-value gaps.}

\section{Concluding Remarks}
\label{sec:conclusion}
This paper establishes last-iterate CLTs for DSEG in bilinear saddle-point problems under variable stepsize scaling.
The analysis shows how rotation induced by the bilinear structure averages out certain variance imbalances and noise cross-covariances, yielding a limiting covariance that is block diagonal across distinct singular values.
A complex representation provides a unified description of these effects.

\bibliographystyle{references}
\bibliography{ref}

\onecolumn
\appendix

{\textbf{Organization of the appendices.}
Appendix~\ref{app:additional-preliminaries} provides additional preliminaries.
Appendix~\ref{app:full-results} presents extended results under a relaxed
step-size condition and the tools used in their proofs.
Appendices~\ref{app:scalar-proof} and~\ref{app:bilinear-proof} contain the
detailed proofs for the scalar and general cases, respectively.
Appendix~\ref{app:additional-experiments} presents additional numerical experiments.}

\section{Additional Preliminaries}
\label{app:additional-preliminaries}

This appendix supplements the preliminaries in the main
paper, including the proof of equivalent conditions for saddle points and additional discussion on complex random vectors.
In particular, we will give the exact correspondence between complex random vectors and the corresponding stacked real representation, and the definition of the complex Gaussian distribution.
These will help us to establish Theorems~\ref{thm:scalar-last-iterate-clt-main} and \ref{thm:invertible-bilinear-last-iterate-clt-main}.

\subsection{Equivalent Conditions for Saddle Points}

\begin{proof}[Proof of Proposition~\ref{prop:saddle}]
Suppose first that \((\boldsymbol{x}^\star,\boldsymbol{y}^\star)\) is a saddle point. Then
\[
    \boldsymbol{x}^{\star\top}\boldsymbol{B}\boldsymbol{y}
    \leq
    \boldsymbol{x}^{\star\top}\boldsymbol{B}\boldsymbol{y}^\star
    \leq
    \boldsymbol{x}^{\top}\boldsymbol{B}\boldsymbol{y}^\star
\]
for all \(\boldsymbol{x}\in\mathbb R^{{D_x}}\) and \(\boldsymbol{y}\in\mathbb R^{{D_y}}\). If \(\boldsymbol{B}^{\top}\boldsymbol{x}^\star\neq\boldsymbol{0}\), choosing
\(
\boldsymbol{y}=\boldsymbol{y}^\star+t\boldsymbol{B}^{\top}\boldsymbol{x}^\star
\)
with \(t>0\) gives
\[
    \boldsymbol{x}^{\star\top}\boldsymbol{B}\boldsymbol{y}
    =
    \boldsymbol{x}^{\star\top}\boldsymbol{B}\boldsymbol{y}^\star
    +
    t\|\boldsymbol{B}^{\top}\boldsymbol{x}^\star\|^2
    >
    \boldsymbol{x}^{\star\top}\boldsymbol{B}\boldsymbol{y}^\star,
\]
which contradicts the first saddle-point inequality. Hence \(\boldsymbol{B}^{\top}\boldsymbol{x}^\star=\boldsymbol{0}\). Similarly, if \(\boldsymbol{B}\boldsymbol{y}^\star\neq\boldsymbol{0}\), choosing
\(
\boldsymbol{x}=\boldsymbol{x}^\star-t\boldsymbol{B}\boldsymbol{y}^\star
\)
with \(t>0\) gives
\[
    \boldsymbol{x}^{\top}\boldsymbol{B}\boldsymbol{y}^\star
    =
    \boldsymbol{x}^{\star\top}\boldsymbol{B}\boldsymbol{y}^\star
    -
    t\|\boldsymbol{B}\boldsymbol{y}^\star\|^2
    <
    \boldsymbol{x}^{\star\top}\boldsymbol{B}\boldsymbol{y}^\star,
\]
which contradicts the second saddle-point inequality. Thus \(\boldsymbol{B}\boldsymbol{y}^\star=\boldsymbol{0}\).

Conversely, suppose that \(\boldsymbol{B}^{\top}\boldsymbol{x}^\star=\boldsymbol{0}\) and \(\boldsymbol{B}\boldsymbol{y}^\star=\boldsymbol{0}\). Then, for every \(\boldsymbol{x}\in\mathbb R^{{D_x}}\) and \(\boldsymbol{y}\in\mathbb R^{{D_y}}\),
\[
    g(\boldsymbol{x}^\star,\boldsymbol{y})
    =
    g(\boldsymbol{x}^\star,\boldsymbol{y}^\star)
    =
    g(\boldsymbol{x},\boldsymbol{y}^\star)
    =
    0.
\]
Therefore, the saddle-point inequalities hold, and \((\boldsymbol{x}^\star,\boldsymbol{y}^\star)\) is a saddle point.
\end{proof}

\subsection{Real Representations for Complex Random Vectors}
\label{subsec:complex-prelim}

Let \(\mathbf{Z}=\mathbf{X}+\mathrm{i}\mathbf{Y}\in\mathbb C^d\), where \(\mathbf{X},\mathbf{Y}\in\mathbb R^d\), and define \(\mathbf{X}^\circ=\mathbf{X}-\mathbb E\mathbf{X}\) and \(\mathbf{Y}^\circ=\mathbf{Y}-\mathbb E\mathbf{Y}\). Denote the covariance blocks of the real representation by
\[
\begin{aligned}
    \boldsymbol{\Sigma}_{XX}
    &:=
    \mathbb E\bigl[\mathbf{X}^\circ(\mathbf{X}^\circ)^\top\bigr],
    &
    \boldsymbol{\Sigma}_{XY}
    &:=
    \mathbb E\bigl[\mathbf{X}^\circ(\mathbf{Y}^\circ)^\top\bigr],\\
    \boldsymbol{\Sigma}_{YX}
    &:=
    \mathbb E\bigl[\mathbf{Y}^\circ(\mathbf{X}^\circ)^\top\bigr],
    &
    \boldsymbol{\Sigma}_{YY}
    &:=
    \mathbb E\bigl[\mathbf{Y}^\circ(\mathbf{Y}^\circ)^\top\bigr].
\end{aligned}
\]
Expanding the covariance and pseudo-covariance in Definition~\ref{def:complex-covariance} gives
\[
\begin{aligned}
    \boldsymbol{\Gamma}_{\mathbf{Z}}
    &=
    \mathbb E\bigl[
        (\mathbf{X}^\circ+\mathrm{i}\mathbf{Y}^\circ)
        (\mathbf{X}^\circ-\mathrm{i}\mathbf{Y}^\circ)^\top
    \bigr]
    =
    \boldsymbol{\Sigma}_{XX}
    +
    \boldsymbol{\Sigma}_{YY}
    +
    \mathrm{i}
    \bigl(
        \boldsymbol{\Sigma}_{YX}
        -
        \boldsymbol{\Sigma}_{XY}
    \bigr),\\
    \boldsymbol{\Pi}_{\mathbf{Z}}
    &=
    \mathbb E\bigl[
        (\mathbf{X}^\circ+\mathrm{i}\mathbf{Y}^\circ)
        (\mathbf{X}^\circ+\mathrm{i}\mathbf{Y}^\circ)^\top
    \bigr]
    =
    \boldsymbol{\Sigma}_{XX}
    -
    \boldsymbol{\Sigma}_{YY}
    +
    \mathrm{i}
    \bigl(
        \boldsymbol{\Sigma}_{XY}
        +
        \boldsymbol{\Sigma}_{YX}
    \bigr).
\end{aligned}
\]
Solving these identities for the four covariance blocks yields
\[
\begin{aligned}
    \boldsymbol{\Sigma}_{XX}
    &=
    \frac12
    \operatorname{Re}
    \bigl(
        \boldsymbol{\Gamma}_{\mathbf{Z}}
        +
        \boldsymbol{\Pi}_{\mathbf{Z}}
    \bigr),
    &
    \boldsymbol{\Sigma}_{YY}
    &=
    \frac12
    \operatorname{Re}
    \bigl(
        \boldsymbol{\Gamma}_{\mathbf{Z}}
        -
        \boldsymbol{\Pi}_{\mathbf{Z}}
    \bigr),\\
    \boldsymbol{\Sigma}_{XY}
    &=
    -\frac12
    \operatorname{Im}
    \bigl(
        \boldsymbol{\Gamma}_{\mathbf{Z}}
        -
        \boldsymbol{\Pi}_{\mathbf{Z}}
    \bigr),
    &
    \boldsymbol{\Sigma}_{YX}
    &=
    \frac12
    \operatorname{Im}
    \bigl(
        \boldsymbol{\Gamma}_{\mathbf{Z}}
        +
        \boldsymbol{\Pi}_{\mathbf{Z}}
    \bigr).
\end{aligned}
\]
Therefore,
\begin{equation}
\label{eq:complex-vector-real-covariance}
\operatorname{Cov}
\begin{pmatrix}
\mathbf{X}\\
\mathbf{Y}
\end{pmatrix}
=
\frac12
\begin{pmatrix}
\operatorname{Re}
\bigl(
\boldsymbol{\Gamma}_{\mathbf{Z}}
+
\boldsymbol{\Pi}_{\mathbf{Z}}
\bigr)
&
-\operatorname{Im}
\bigl(
\boldsymbol{\Gamma}_{\mathbf{Z}}
-
\boldsymbol{\Pi}_{\mathbf{Z}}
\bigr)
\\
\operatorname{Im}
\bigl(
\boldsymbol{\Gamma}_{\mathbf{Z}}
+
\boldsymbol{\Pi}_{\mathbf{Z}}
\bigr)
&
\operatorname{Re}
\bigl(
\boldsymbol{\Gamma}_{\mathbf{Z}}
-
\boldsymbol{\Pi}_{\mathbf{Z}}
\bigr)
\end{pmatrix}.
\end{equation}
Thus, the pair
\(
(\boldsymbol{\Gamma}_{\mathbf{Z}},\boldsymbol{\Pi}_{\mathbf{Z}})
\)
and the covariance matrix of the real representation determine each other and contain the same second-order information.

For \(d=1\), write \(Z=X+\mathrm{i}Y\). Then \(\Gamma_Z\) is real and nonnegative, and \eqref{eq:complex-vector-real-covariance} reduces to
\begin{equation}
\label{eq:complex-scalar-real-covariance}
\operatorname{Cov}
\begin{pmatrix}
X\\
Y
\end{pmatrix}
=
\frac12
\begin{pmatrix}
\Gamma_Z+\operatorname{Re}\Pi_Z
&
\operatorname{Im}\Pi_Z
\\
\operatorname{Im}\Pi_Z
&
\Gamma_Z-\operatorname{Re}\Pi_Z
\end{pmatrix}.
\end{equation}
Equivalently,
\[
\operatorname{Cov}
\begin{pmatrix}
X\\
Y
\end{pmatrix}
=
\frac{\Gamma_Z}{2}\boldsymbol{I}_2
+
\frac12
\begin{pmatrix}
\operatorname{Re}\Pi_Z & \operatorname{Im}\Pi_Z\\
\operatorname{Im}\Pi_Z & -\operatorname{Re}\Pi_Z
\end{pmatrix}.
\]
The first term is isotropic, and the second is symmetric and trace-free. Thus, the pseudo-variance represents the anisotropic component of the second-order structure.

\subsection{Properness of Complex Random Vectors}

\begin{defn}[Properness]\label{def:proper}
A complex random vector \(\mathbf{Z}\) with finite second moment is called \textit{proper} if its pseudo-covariance vanishes, that is, if \(\boldsymbol{\Pi}_{\mathbf{Z}}=\mathbf{0}\).
\end{defn}

If \(\mathbf{Z}\) is proper, substituting \(\boldsymbol{\Pi}_{\mathbf{Z}}=\mathbf{0}\) into \eqref{eq:complex-vector-real-covariance} gives
\begin{equation}
\label{eq:proper-complex-vector-real-covariance}
\operatorname{Cov}
\begin{pmatrix}
\mathbf{X}\\
\mathbf{Y}
\end{pmatrix}
=
\frac12
\begin{pmatrix}
\operatorname{Re}\boldsymbol{\Gamma}_{\mathbf{Z}}
&
-\operatorname{Im}\boldsymbol{\Gamma}_{\mathbf{Z}}
\\
\operatorname{Im}\boldsymbol{\Gamma}_{\mathbf{Z}}
&
\operatorname{Re}\boldsymbol{\Gamma}_{\mathbf{Z}}
\end{pmatrix}.
\end{equation}

In the scalar case, expanding the pseudo-variance gives
\[
\begin{aligned}
    \Pi_Z
    &=
    \mathbb E\bigl[(X^\circ+\mathrm{i}Y^\circ)^2\bigr]
    =
    \operatorname{Var}(X)
    -
    \operatorname{Var}(Y)
    +
    2\mathrm{i}\operatorname{Cov}(X,Y).
\end{aligned}
\]
It follows that \(\Pi_Z=0\) if and only if
\[
    \operatorname{Var}(X)=\operatorname{Var}(Y)
    \quad\text{and}\quad
    \operatorname{Cov}(X,Y)=0.
\]
In this case, \eqref{eq:proper-complex-vector-real-covariance} becomes
\(
    \operatorname{Cov}
    \bigl(
    \begin{smallmatrix}
    X\\
    Y
    \end{smallmatrix}
    \bigr)
    =
    \frac{\Gamma_Z}{2}\boldsymbol{I}_2.
\)
Thus, in the scalar case, properness means that the second-order structure does not distinguish among directions in the complex plane.

For a common rotation
\(
\widetilde{\mathbf{Z}}
=
e^{\mathrm{i}\theta}\mathbf{Z},
\)
its centered version satisfies
\(
\widetilde{\mathbf{Z}}^\circ
=
e^{\mathrm{i}\theta}\mathbf{Z}^\circ.
\)
Therefore,
\[
\begin{aligned}
    \boldsymbol{\Gamma}_{\widetilde{\mathbf{Z}}}
    &=
    \mathbb E\bigl[
        e^{\mathrm{i}\theta}\mathbf{Z}^\circ
        (e^{\mathrm{i}\theta}\mathbf{Z}^\circ)^{\mathsf H}
    \bigr]
    =
    \boldsymbol{\Gamma}_{\mathbf{Z}},\\
    \boldsymbol{\Pi}_{\widetilde{\mathbf{Z}}}
    &=
    \mathbb E\bigl[
        e^{\mathrm{i}\theta}\mathbf{Z}^\circ
        (e^{\mathrm{i}\theta}\mathbf{Z}^\circ)^\top
    \bigr]
    =
    e^{2\mathrm{i}\theta}
    \boldsymbol{\Pi}_{\mathbf{Z}}.
\end{aligned}
\]
Hence, if \(\mathbf{Z}\) is proper, then
\(
(\boldsymbol{\Gamma}_{\widetilde{\mathbf{Z}}},
\boldsymbol{\Pi}_{\widetilde{\mathbf{Z}}})
=
(\boldsymbol{\Gamma}_{\mathbf{Z}},
\boldsymbol{\Pi}_{\mathbf{Z}})
\)
for every \(\theta\in\mathbb R\). Conversely, if the second-order structure is invariant under every common rotation, then
\(
e^{2\mathrm{i}\theta}\boldsymbol{\Pi}_{\mathbf{Z}}
=
\boldsymbol{\Pi}_{\mathbf{Z}}
\)
for every \(\theta\in\mathbb R\). Taking \(\theta=\pi/2\) gives
\(
\boldsymbol{\Pi}_{\mathbf{Z}}
=
-\boldsymbol{\Pi}_{\mathbf{Z}},
\)
and therefore \(\boldsymbol{\Pi}_{\mathbf{Z}}=\mathbf{0}\). Properness is thus equivalent to invariance of the second-order structure under every common rotation.

Properness alone does not imply invariance of the full distribution. For example, let a scalar random variable \(Z\) take the values \(1\), \(-1\), \(\mathrm{i}\), and \(-\mathrm{i}\) with equal probabilities. Then \(\mathbb E Z=0\) and
\(
\Pi_Z=\mathbb E[Z^2]=0,
\)
so \(Z\) is proper. However, \(e^{\mathrm{i}\theta}Z\) does not have the same distribution as \(Z\) for a general rotation angle \(\theta\).

\subsection{Complex Gaussian Distributions}

\begin{defn}[Complex Gaussian distribution]\label{def:complex-gaussian}
A complex random vector \(\mathbf{Z}\in\mathbb C^d\) is called \textit{Gaussian} if
\(
    ((\operatorname{Re}\mathbf{Z})^\top,
    (\operatorname{Im}\mathbf{Z})^\top)^\top
\)
is a real Gaussian random vector. We write
\(
    \mathbf{Z}
    \sim
    \mathcal{CN}
    (
        \boldsymbol{\mu}_{\mathbf{Z}},
        \boldsymbol{\Gamma}_{\mathbf{Z}},
        \boldsymbol{\Pi}_{\mathbf{Z}}
    )
\)
if \(\mathbf{Z}\) has mean \(\boldsymbol{\mu}_{\mathbf{Z}}\), covariance \(\boldsymbol{\Gamma}_{\mathbf{Z}}\), and pseudo-covariance \(\boldsymbol{\Pi}_{\mathbf{Z}}\).
For a proper complex Gaussian vector, we abbreviate
\(
    \mathcal{CN}
    (
        \mathbf{0},
        \boldsymbol{\Gamma}_{\mathbf{Z}},
        \mathbf{0}
    )
\)
as
\(
    \mathcal{CN}
    (
        \mathbf{0},
        \boldsymbol{\Gamma}_{\mathbf{Z}}
    ).
\)
\end{defn}

As in the real case, the distribution of a complex Gaussian random vector is completely determined by its first- and second-order moments.

For a centered complex Gaussian vector, properness is equivalent to
\(
    e^{\mathrm{i}\theta}\mathbf{Z}
    \overset{\mathrm d}{=}
    \mathbf{Z}
\)
for every \(\theta\in\mathbb R\). Indeed, if \(\mathbf{Z}\) is proper, then \(e^{\mathrm{i}\theta}\mathbf{Z}\) has the same zero mean, covariance \(\boldsymbol{\Gamma}_{\mathbf{Z}}\), and pseudo-covariance \(\boldsymbol{\Pi}_{\mathbf{Z}}=\mathbf{0}\) as \(\mathbf{Z}\). The two Gaussian vectors therefore have the same distribution. Conversely, equality in distribution implies
\(
    \boldsymbol{\Pi}_{\mathbf{Z}}
    =
    \boldsymbol{\Pi}_{e^{\mathrm{i}\theta}\mathbf{Z}}
    =
    e^{2\mathrm{i}\theta}\boldsymbol{\Pi}_{\mathbf{Z}}
\)
for every \(\theta\in\mathbb R\), which yields \(\boldsymbol{\Pi}_{\mathbf{Z}}=\mathbf{0}\).

By Definition~\ref{def:complex-gaussian} and \eqref{eq:proper-complex-vector-real-covariance},
\begin{align*}
    &
    \mathbf{Z}
    \sim
    \mathcal{CN}
    \bigl(
        \mathbf{0},
        \boldsymbol{\Gamma}_{\mathbf{Z}}
    \bigr)
    \Longleftrightarrow\
    \begin{pmatrix}
        \operatorname{Re}\mathbf{Z}\\
        \operatorname{Im}\mathbf{Z}
    \end{pmatrix}
    \sim
    \mathcal N\left(
        \mathbf{0},
        \frac12
        \begin{pmatrix}
            \operatorname{Re}\boldsymbol{\Gamma}_{\mathbf{Z}}
            &
            -\operatorname{Im}\boldsymbol{\Gamma}_{\mathbf{Z}}
            \\
            \operatorname{Im}\boldsymbol{\Gamma}_{\mathbf{Z}}
            &
            \operatorname{Re}\boldsymbol{\Gamma}_{\mathbf{Z}}
        \end{pmatrix}
    \right).
\end{align*}

\section{Extended Theoretical Results {and Preparations for the Proofs}}
\label{app:full-results}

This appendix extends the last-iterate limits to step sizes for which normalization changes the first-order contraction. We first state the step-size condition and the extended real limits, and then discuss the choice of singular-vector bases and the behavior of the null-space components. The complex recursions, auxiliary assumptions and complex versions of the limits used in the proofs are given later in this appendix. The scalar and general proofs retain their original organization in Appendices~\ref{app:scalar-proof} and \ref{app:bilinear-proof}, respectively.

\subsection[Relaxed step-size condition]{Relaxation of Assumption~\ref{ass:standing-stepsizes}}
\label{subsec:relaxed-stepsizes}
This subsection relaxes Condition~(iii) of Assumption~\ref{ass:standing-stepsizes}, while retaining its other three conditions. All limits in the step-size conditions are taken as \(n\to\infty\).

\begingroup
\renewcommand{\theassump}{\ref*{ass:standing-stepsizes}\ensuremath{^{\dagger}}}
\renewcommand{\theHassump}{extended.stepsizes}
\begin{assump}[Conditions on step sizes]
\label{ass:standing-stepsizes-extended}
Suppose the positive deterministic step sizes \(\{\eta_n\}_{n\ge0}\) and \(\{\gamma_n\}_{n\ge0}\) satisfy, for a fixed constant \(c_\star\in[0,\infty)\):
\begin{enumerate*}[label=(\roman*), itemjoin=\quad]
\item \(\gamma_n\to0\) and \(\eta_n/\gamma_n\to0\).
\item \(\sum_{n=0}^{\infty}\eta_n\gamma_n=\infty\).
\item \(\sqrt{\frac{\eta_n/\gamma_n}{\eta_{n+1}/\gamma_{n+1}}}=1+c_\star\eta_n\gamma_n+o(\eta_n\gamma_n)\).
\item \(\sum_{n=0}^{\infty}(|\eta_{n+1}-\eta_n|+|\gamma_{n+1}-\gamma_n|)<\infty\).
\end{enumerate*}
\end{assump}
\addtocounter{assump}{-1}
\endgroup
Condition~(iii) is equivalently
\begin{equation}
\label{eq:extended-normalization}
\frac{\sqrt{(\eta_n/\gamma_n)/(\eta_{n+1}/\gamma_{n+1})}-1}{\eta_n\gamma_n}
\longrightarrow c_\star,\qquad n\to\infty.
\end{equation}
Thus Assumption~\ref{ass:standing-stepsizes} is the case \(c_\star=0\). For \(c_\star>0\), the normalization contributes an additional drift of order \(\eta_n\gamma_n\), and the results below require \(c_\star<1\) in the scalar case and \(c_\star<\sigma_j^2\) for each positive singular value \(\sigma_j\) in the general case.
The role of 
Condition~(iv) in controlling the oscillating covariance terms is proved in Appendix~\ref{subsec:supp-assumptions}.

\begin{rema}[Polynomial step sizes]
\label{rem:extended-polynomial}
Compared with Remark~\ref{rem:polynomial-stepsizes-main},
Assumption~\ref{ass:standing-stepsizes-extended} additionally allows
$\alpha+\beta=1$, with all other conditions on the polynomial step sizes
unchanged. The normalization constant is
\begin{equation}
\label{eq:extended-polynomial-c}
c_\star=
\begin{cases}
0,&\alpha+\beta<1,\\[2pt]
\dfrac{\alpha-\beta}{2\eta_0\gamma_0},&\alpha+\beta=1.
\end{cases}
\end{equation}
\end{rema}

For $\alpha+\beta=1$, the condition $c_\star<\sigma_j^2$ is equivalent to
$\eta_0\gamma_0>(\alpha-\beta)/(2\sigma_j^2)$ for every positive singular
value $\sigma_j$ of $\boldsymbol B$; in the scalar case, take $\sigma_j=1$.
Thus, the product of the step-size prefactors, and hence the product of
the initial step sizes for fixed $n_0$, must be sufficiently large.
Similar lower bounds on the coefficient of a $1/n$ step size arise in
the $O(1/n)$ mean-square error bounds for strongly convex stochastic
optimization \citep[Section~2.1]{nemirovski2009robust} and in the usual
$\sqrt n$-scaled last-iterate CLTs for stochastic approximation
\citep[Theorems~3--4]{borkar2025ode}.

\subsection{Extended Last-Iterate Limits}
\label{subsec:extended-theorems}
This subsection extends Theorems~\ref{thm:scalar-last-iterate-clt-main} and \ref{thm:invertible-bilinear-last-iterate-clt-main} and Corollary~\ref{cor:general-bilinear-positive-singular-last-iterate-clt-main}. All limits in this subsection are taken as \(n\to\infty\), and \(c_\star\) is the constant in Assumption~\ref{ass:standing-stepsizes-extended}.

For the scalar case \(\boldsymbol B=1\), let \(\boldsymbol\Sigma_\infty\in\mathbb R^{2\times2}\) be the limiting update-noise covariance in Assumption~\ref{ass:standing-noise}. Its trace \(\operatorname{tr}(\boldsymbol\Sigma_\infty)=\Sigma_{\infty,xx}+\Sigma_{\infty,yy}\) is the total limiting variance of the two noise components.

\begingroup
\renewcommand{\thethm}{\ref*{thm:scalar-last-iterate-clt-main}\ensuremath{^{\dagger}}}
\renewcommand{\theHthm}{extended.scalar}
\begin{thm}[Extended last-iterate CLT: scalar case]
\label{thm:scalar-last-iterate-clt-extended}
Suppose that Assumptions~\ref{ass:standing-stepsizes-extended}, \ref{ass:standing-noise}, and \ref{ass:B}\,\ref{ass:B:scalar} hold, with \(0\leq c_\star<1\). Then the iterates of \eqref{eq:dseg-main} satisfy
\begin{equation}
\label{eq:extended-scalar-real-clt}
\frac1{\sqrt{\eta_n/\gamma_n}}\begin{pmatrix}x_n\\y_n\end{pmatrix}
\Rightarrow\mathcal N\left(\boldsymbol0,
\frac{\operatorname{tr}(\boldsymbol\Sigma_\infty)}{4(1-c_\star)}\boldsymbol I_2\right).
\end{equation}
\end{thm}
\addtocounter{thm}{-1}
\endgroup
Theorem~\ref{thm:scalar-last-iterate-clt-extended} retains equal marginal variances and zero limiting cross-covariance. Relative to \(c_\star=0\), the covariance is multiplied by \((1-c_\star)^{-1}\), because the normalization reduces the effective contraction.

We next consider an invertible square \(\boldsymbol B\) with \(D_x=D_y=d\). To use the same notation for the later extension to a general matrix, write the singular value decomposition for rank \(r\geq1\), taking \(r=d\) in the invertible case:
\begin{equation}
\label{eq:extended-thin-svd}
\boldsymbol B=\boldsymbol P_r\boldsymbol\Lambda_r\boldsymbol Q_r^\top,
\quad \boldsymbol P_r^\top\boldsymbol P_r=\boldsymbol Q_r^\top\boldsymbol Q_r=\boldsymbol I_r,
\quad \boldsymbol\Lambda_r=\operatorname{diag}(\sigma_1,\ldots,\sigma_r),\quad \sigma_j>0.
\end{equation}
Here \(\boldsymbol P_r\) and \(\boldsymbol Q_r\) have \(r\) columns. Define
\begin{equation}
\label{eq:extended-projected-coordinates}
\boldsymbol S_r:=\operatorname{diag}(\boldsymbol P_r,\boldsymbol Q_r),\qquad
\widetilde{\boldsymbol u}_n^{(r)}:=\boldsymbol S_r^\top\boldsymbol u_n
=\begin{pmatrix}\boldsymbol P_r^\top\boldsymbol x_n\\\boldsymbol Q_r^\top\boldsymbol y_n\end{pmatrix},\qquad
\boldsymbol u_n^{(r)}:=\boldsymbol S_r\widetilde{\boldsymbol u}_n^{(r)}.
\end{equation}
The limiting covariance of the transformed update noise is obtained from Assumption~\ref{ass:standing-noise} as
\begin{equation}
\label{eq:extended-projected-noise-covariance}
\boldsymbol S_r^\top\boldsymbol\Sigma_\infty\boldsymbol S_r
=\begin{pmatrix}
\widetilde{\boldsymbol\Sigma}_{\infty,xx}^{(r)}&\widetilde{\boldsymbol\Sigma}_{\infty,xy}^{(r)}\\
(\widetilde{\boldsymbol\Sigma}_{\infty,xy}^{(r)})^\top&\widetilde{\boldsymbol\Sigma}_{\infty,yy}^{(r)}
\end{pmatrix}.
\end{equation}
When \(\min_{1\leq j\leq r}\sigma_j^2>c_\star\), define the linear map \(\mathcal R_{\boldsymbol\Lambda_r,c_\star}:\mathbb C^{r\times r}\to\mathbb C^{r\times r}\) by
\begin{equation}
\label{eq:extended-covariance-operator}
\left[\mathcal R_{\boldsymbol\Lambda_r,c_\star}(\boldsymbol M)\right]_{jk}
:=\boldsymbol1_{\{\sigma_j=\sigma_k\}}
\frac{M_{jk}}{\sigma_j^2+\sigma_k^2-2c_\star},\qquad 1\leq j,k\leq r.
\end{equation}
The indicator retains the entries within each equal-singular-value block and sets the entries between different blocks to zero. The condition \(\min_{1\leq\ell\leq r}\sigma_\ell^2>c_\star\) gives \(\sigma_j^2+\sigma_k^2-2c_\star>0\) for all \(1\leq j,k\leq r\). Using the blocks in \eqref{eq:extended-projected-noise-covariance}, set
\begin{equation}
\label{eq:extended-real-covariance}
\boldsymbol\Omega_{\infty,r}^{(c_\star)}:=\frac12
\begin{pmatrix}
\mathcal R_{\boldsymbol\Lambda_r,c_\star}(\widetilde{\boldsymbol\Sigma}_{\infty,xx}^{(r)}+\widetilde{\boldsymbol\Sigma}_{\infty,yy}^{(r)})
&\mathcal R_{\boldsymbol\Lambda_r,c_\star}(\widetilde{\boldsymbol\Sigma}_{\infty,xy}^{(r)}-(\widetilde{\boldsymbol\Sigma}_{\infty,xy}^{(r)})^\top)\\
\mathcal R_{\boldsymbol\Lambda_r,c_\star}((\widetilde{\boldsymbol\Sigma}_{\infty,xy}^{(r)})^\top-\widetilde{\boldsymbol\Sigma}_{\infty,xy}^{(r)})
&\mathcal R_{\boldsymbol\Lambda_r,c_\star}(\widetilde{\boldsymbol\Sigma}_{\infty,xx}^{(r)}+\widetilde{\boldsymbol\Sigma}_{\infty,yy}^{(r)})
\end{pmatrix}.
\end{equation}

\begingroup
\renewcommand{\thethm}{\ref*{thm:invertible-bilinear-last-iterate-clt-main}\ensuremath{^{\dagger}}}
\renewcommand{\theHthm}{extended.invertible}
\begin{thm}[Extended last-iterate CLT: invertible case]
\label{thm:invertible-bilinear-last-iterate-clt-extended}
Suppose that Assumptions~\ref{ass:standing-stepsizes-extended}, \ref{ass:standing-noise}, and \ref{ass:B}\,\ref{ass:B:invertible} hold, and that \(\min_{1\leq j\leq d}\sigma_j^2>c_\star\). With \(r=d\) in \eqref{eq:extended-projected-coordinates}--\eqref{eq:extended-real-covariance}, the iterates of \eqref{eq:dseg-main} satisfy
\begin{equation}
\label{eq:extended-invertible-real-clt}
\frac{\widetilde{\boldsymbol u}_n^{(d)}}{\sqrt{\eta_n/\gamma_n}}
\Rightarrow\mathcal N(\boldsymbol0,\boldsymbol\Omega_{\infty,d}^{(c_\star)}),
\qquad
\frac{\boldsymbol u_n}{\sqrt{\eta_n/\gamma_n}}
\Rightarrow\mathcal N(\boldsymbol0,\boldsymbol S_d\boldsymbol\Omega_{\infty,d}^{(c_\star)}\boldsymbol S_d^\top).
\end{equation}
\end{thm}
\addtocounter{thm}{-1}
\endgroup
Different singular-value blocks remain asymptotically independent because the limiting vector is Gaussian and its cross-block covariances are zero. Within a block with singular value \(\sigma\), the complex covariance factor becomes \(1/[2(\sigma^2-c_\star)]\).

For a rank-deficient or rectangular matrix \(\boldsymbol B\in\mathbb R^{D_x\times D_y}\) of rank \(r\geq1\), use its thin singular value decomposition in \eqref{eq:extended-thin-svd}. The projected iterates in \eqref{eq:extended-projected-coordinates} then retain only the components associated with its positive singular values.

\begingroup
\renewcommand{\thecor}{\ref*{cor:general-bilinear-positive-singular-last-iterate-clt-main}\ensuremath{^{\dagger}}}
\renewcommand{\theHcor}{extended.projected}
\begin{cor}[Extended projected last-iterate CLT: general case]
\label{cor:general-bilinear-positive-singular-last-iterate-clt-extended}
Suppose that Assumptions~\ref{ass:standing-stepsizes-extended}, \ref{ass:standing-noise}, and \ref{ass:B}\,\ref{ass:B:general} hold, and that \(\min_{1\leq j\leq r}\sigma_j^2>c_\star\). For the projected iterates and covariance in \eqref{eq:extended-projected-coordinates}--\eqref{eq:extended-real-covariance}, the iterates of \eqref{eq:dseg-main} satisfy
\begin{equation}
\label{eq:extended-projected-real-clt}
\frac{\widetilde{\boldsymbol u}_n^{(r)}}{\sqrt{\eta_n/\gamma_n}}
\Rightarrow\mathcal N(\boldsymbol0,\boldsymbol\Omega_{\infty,r}^{(c_\star)}),
\qquad
\frac{\boldsymbol u_n^{(r)}}{\sqrt{\eta_n/\gamma_n}}
\Rightarrow\mathcal N(\boldsymbol0,\boldsymbol S_r\boldsymbol\Omega_{\infty,r}^{(c_\star)}\boldsymbol S_r^\top).
\end{equation}
\end{cor}
\addtocounter{cor}{-1}
\endgroup
Only the positive-singular-value projection is normalized in Corollary~\ref{cor:general-bilinear-positive-singular-last-iterate-clt-extended}; the null-space components are discussed in Remark~\ref{rem:null-space-dynamics}. At \(c_\star=0\), \eqref{eq:extended-covariance-operator} reduces to \eqref{eq:singular-value-covariance-operator}, so the three results recover the corresponding limits in the main paper. Their complex versions are given in Appendix~\ref{subsec:full-theoretical-results}, and their proofs are in Appendices~\ref{app:scalar-proof} and \ref{app:bilinear-proof}.

\subsection{Additional Interpretations and Discussion}
\label{subsec:extended-discussion}
This subsection discusses extensions beyond the bilinear setting, potential implications for statistical inference and algorithm design, and the behavior of null-space components. We then examine basis choices within repeated positive singular values and within the null spaces in separate remarks.

\begin{rema}[Extensions beyond the bilinear setting]
Consider a nonlinear extension of the operator \(F\) in
\eqref{eq:saddle-operator}. Near an interior zero \(\boldsymbol u^\star\) of \(F\), suppose
\(F(\boldsymbol u^\star+\boldsymbol h)=\boldsymbol A\boldsymbol h+O(\|\boldsymbol h\|^2)\)
as \(\|\boldsymbol h\|\to0\), where \(\boldsymbol A\) is the nonsingular
skew-symmetric matrix in \eqref{eq:saddle-operator}.
Extending the CLTs in Theorems~\ref{thm:scalar-last-iterate-clt-extended}
and \ref{thm:invertible-bilinear-last-iterate-clt-extended} to this
setting requires controlling the iterates near \(\boldsymbol u^\star\)
and showing that the accumulated nonlinear terms vanish in probability
after normalization by \(\sqrt{\eta_n/\gamma_n}\).
Evaluating \(F\) at the noisy exploration point in
\eqref{eq:dseg-main-extra} may also introduce a nonlinear bias.
Non-skew-symmetric Jacobians may alter stability and the limiting
covariance, while constraints may introduce projection and boundary
effects. These extensions are left for future work.
\end{rema}

\begin{rema}[Potential implications for statistical inference and algorithm design]
For an affine bilinear problem with known invertible $\boldsymbol B$,
a consistent estimate of the update-step noise covariance can be plugged
into \eqref{eq:extended-real-covariance} to estimate the limiting covariance
of the original iterate in \eqref{eq:extended-invertible-real-clt} and construct
asymptotically valid confidence intervals for linear combinations of the
saddle-point coordinates with positive limiting variance. See
Appendix~\ref{subsec:affine-bilinear-confidence-intervals}
for experiments with $c_\star=0$.
Extending confidence-region construction to the general setting is left
for future work. Moreover, asymptotic independence across distinct-singular-value
blocks may facilitate blockwise joint confidence regions.
In terms of algorithm design, since only update-step noise enters the
limiting covariance, larger mini-batches of independent samples at that
step may help reduce the asymptotic variance.
\end{rema}

\begin{rema}[Null-space components and accumulated update noise]
\label{rem:null-space-dynamics}
Corollary~\ref{cor:general-bilinear-positive-singular-last-iterate-clt-extended}
describes only the components associated with positive singular values.
For components associated with zero singular values, the deterministic
part of the update vanishes, so the iterates accumulate update-step noise
without rotation or contraction. Their behavior therefore depends on the
initialization and accumulated noise. A limit theorem for the full iterate would require
a separate analysis of these components, including suitable centering and
normalization. We leave this analysis for future work.
\end{rema}

We now examine how the SVD choice affects the projected CLT.
We first consider the nonuniqueness of the singular-vector bases
within repeated positive-singular-value blocks, and then the
independent choices of bases for the left and right null spaces.
For this discussion, take $c_\star=0$ and impose the step-size
condition in Assumption~\ref{ass:standing-stepsizes}.
We retain the positive singular values, the matrices
$\boldsymbol P_r$, $\boldsymbol Q_r$, and $\boldsymbol\Lambda_r$,
and the covariance $\boldsymbol\Omega_{\infty,r}$ from
Corollary~\ref{cor:general-bilinear-positive-singular-last-iterate-clt-main}.
The transformed and projected original iterates and the matrix
$\boldsymbol S_r$ are defined in \eqref{eq:extended-projected-coordinates}.

To describe the repeated-singular-value blocks, write
$\bar\sigma_1,\ldots,\bar\sigma_s$ for the distinct positive
singular values, and set
$\mathcal I_q:=\{j\le r:\sigma_j=\bar\sigma_q\}$.
For each $q$, let $\boldsymbol E_q\in\mathbb R^{r\times r}$ be the
diagonal matrix with diagonal entry $1$ at the indices in
$\mathcal I_q$ and $0$ elsewhere.
Thus, $\boldsymbol E_q$ is the orthogonal projection onto the coordinates
associated with $\bar\sigma_q$, and
$\sum_{q=1}^s\boldsymbol E_q=\boldsymbol I_r$.
For $\boldsymbol M\in\mathbb R^{r\times r}$, the covariance operator
in \eqref{eq:singular-value-covariance-operator} has the block
representation
\begin{equation}
\label{eq:extended-covariance-blocks}
\mathcal R_{\boldsymbol\Lambda_r}(\boldsymbol M)
=\sum_{q=1}^s
  \frac{\boldsymbol E_q\boldsymbol M\boldsymbol E_q}
       {2\bar\sigma_q^2}.
\end{equation}

\begin{rema}[Invariance under repeated-block basis changes]
\label{rem:svd-invariance}
Fix a deterministic matrix $\boldsymbol B$ of rank $r>0$ and a
deterministic noise covariance $\boldsymbol\Sigma_\infty$.
Consider two deterministic SVDs in
\eqref{eq:extended-thin-svd}, with their positive singular values
listed in the same order.
For each distinct positive singular value $\bar\sigma_q$, let
$\boldsymbol P_{\mathcal I_q}$ and $\boldsymbol Q_{\mathcal I_q}$
denote the submatrices formed by the columns of
$\boldsymbol P_r$ and $\boldsymbol Q_r$ indexed by
$\mathcal I_q$, respectively.
Since both SVDs represent the same matrix $\boldsymbol B$,
the corresponding right singular-vector bases span the same
eigenspace of $\boldsymbol B^\top\boldsymbol B$. Hence, they
differ by an orthogonal transformation:
$\boldsymbol Q_{\mathcal I_q}'=
\boldsymbol Q_{\mathcal I_q}\boldsymbol O_q$.
The SVD identity
$\boldsymbol B\boldsymbol Q_{\mathcal I_q}
=\bar\sigma_q\boldsymbol P_{\mathcal I_q}$
then forces
$\boldsymbol P_{\mathcal I_q}'=
\boldsymbol P_{\mathcal I_q}\boldsymbol O_q$.
Thus, the left and right bases must undergo the same orthogonal
change within each repeated positive-singular-value block, as
required by the SVD of $\boldsymbol B$.
Consequently, there exists a blockwise orthogonal matrix
$\boldsymbol O\in\mathbb R^{r\times r}$ such that
\begin{equation}
\label{eq:extended-svd-basis-change}
\boldsymbol P_r'=\boldsymbol P_r\boldsymbol O,
\qquad
\boldsymbol Q_r'=\boldsymbol Q_r\boldsymbol O,
\qquad
\boldsymbol O\boldsymbol E_q=\boldsymbol E_q\boldsymbol O
\quad(1\le q\le s).
\end{equation}
A different ordering of the singular values amounts to a common
permutation of the corresponding left and right singular vectors
and does not affect the conclusion.

Define $\boldsymbol T:=\operatorname{diag}(\boldsymbol O,\boldsymbol O)$
and $\boldsymbol S_r':=\operatorname{diag}(\boldsymbol P_r',\boldsymbol Q_r')$.
Since $\boldsymbol O$ commutes with each $\boldsymbol E_q$,
the block representation in \eqref{eq:extended-covariance-blocks}
implies
\(
\mathcal R_{\boldsymbol\Lambda_r}
(\boldsymbol O^\top\boldsymbol M\boldsymbol O)
=
\boldsymbol O^\top
\mathcal R_{\boldsymbol\Lambda_r}(\boldsymbol M)\boldsymbol O.
\)
Moreover, the transformed noise covariance blocks undergo the same
change of basis, so the limiting covariance satisfies
\begin{equation}
\label{eq:extended-svd-covariance-invariance}
\begin{aligned}
\boldsymbol\Omega_{\infty,r}'
&=\boldsymbol T^\top\boldsymbol\Omega_{\infty,r}\boldsymbol T,\\
\boldsymbol S_r'\boldsymbol\Omega_{\infty,r}'(\boldsymbol S_r')^\top
&=\boldsymbol S_r\boldsymbol\Omega_{\infty,r}\boldsymbol S_r^\top,
\qquad
\boldsymbol S_r'(\boldsymbol S_r')^\top
=\boldsymbol S_r\boldsymbol S_r^\top.
\end{aligned}
\end{equation}
Since $\boldsymbol S_r'=\boldsymbol S_r\boldsymbol T$ and
$\boldsymbol T$ is orthogonal, the change of basis in the transformed
limiting covariance cancels when returning to the original iterate.
Thus, although the limiting covariance of the transformed iterate
depends on the SVD choice, the projected original iterate and its
limiting covariance are unchanged. Hence, the projected CLT is
invariant to the choice of singular-vector bases. When
$\boldsymbol B$ is invertible, this gives invariance of the full
original-iterate CLT.
\end{rema}

\begin{rema}[Invariance under null-space basis choices]
\label{rem:null-space-basis-invariance}
Fix the positive singular vectors $\boldsymbol P_r$ and $\boldsymbol Q_r$
in \eqref{eq:extended-thin-svd}.
Let $\boldsymbol P_0$ and $\boldsymbol Q_0$ have orthonormal columns spanning
$\operatorname{null}(\boldsymbol B^\top)$ and
$\operatorname{null}(\boldsymbol B)$, respectively.
For arbitrary orthogonal matrices $\boldsymbol O_x$ and $\boldsymbol O_y$
of sizes $D_x-r$ and $D_y-r$, respectively, consider
$\boldsymbol P_0'=\boldsymbol P_0\boldsymbol O_x$ and
$\boldsymbol Q_0'=\boldsymbol Q_0\boldsymbol O_y$.
Since the left and right null spaces are orthogonal to the corresponding
positive-singular-value subspaces, we have
\[
\begin{aligned}
\boldsymbol P_0'(\boldsymbol P_0')^\top
&=\boldsymbol P_0\boldsymbol P_0^\top
=\boldsymbol I_{D_x}-\boldsymbol P_r\boldsymbol P_r^\top,\\
\boldsymbol Q_0'(\boldsymbol Q_0')^\top
&=\boldsymbol Q_0\boldsymbol Q_0^\top
=\boldsymbol I_{D_y}-\boldsymbol Q_r\boldsymbol Q_r^\top.
\end{aligned}
\]
Thus, the left and right null-space bases can be changed independently,
without affecting the positive-singular-value subspaces or their
orthogonal projectors.
In particular, $\boldsymbol S_r$ and the projected noise covariance
$\boldsymbol S_r^\top\boldsymbol\Sigma_\infty\boldsymbol S_r$
remain unchanged. Since the limiting covariance
$\boldsymbol\Omega_{\infty,r}$ is determined by these quantities,
it is also unchanged.
Consequently, both the projected original iterate
$\boldsymbol u_n^{(r)}=\boldsymbol S_r\boldsymbol S_r^\top\boldsymbol u_n$
and its limiting covariance
$\boldsymbol S_r\boldsymbol\Omega_{\infty,r}\boldsymbol S_r^\top$
are independent of the null-space bases. Hence, the projected CLT
is invariant to their choice. The limiting behavior of the null-space
iterates remains a separate question, as discussed in
Remark~\ref{rem:null-space-dynamics}.
\end{rema}

We conclude this subsection with the proofs of
Remarks~\ref{rem:svd-invariance} and \ref{rem:null-space-basis-invariance}
for $c_\star=0$.
We use the sets $\mathcal I_q$ and the projectors $\boldsymbol E_q$
defined before \eqref{eq:extended-covariance-blocks}, and write
$\boldsymbol\Omega_{\infty,r}
=\boldsymbol\Omega_{\infty,r}^{(0)}$ in \eqref{eq:extended-real-covariance}.

\begin{proof}[Proof of Remark~\ref{rem:svd-invariance}]
\noindent\textbf{Step 1: The left and right changes must agree on each positive block.}
Fix a distinct positive singular value $\bar\sigma_q$.
Write $\boldsymbol P_{\mathcal I_q}$ and
$\boldsymbol Q_{\mathcal I_q}$ for the columns of $\boldsymbol P_r$ and
$\boldsymbol Q_r$ indexed by $\mathcal I_q$, respectively.
The columns of $\boldsymbol Q_r$ indexed by $\mathcal I_q$ form an
orthonormal basis of
$\operatorname{null}(\boldsymbol B^\top\boldsymbol B-
\bar\sigma_q^2\boldsymbol I_{D_y})$.
Define
$\boldsymbol O_q:=\boldsymbol Q_{\mathcal I_q}^\top
\boldsymbol Q_{\mathcal I_q}'$.
Since the two bases span the same eigenspace,
\[
\begin{aligned}
\boldsymbol Q_{\mathcal I_q}\boldsymbol O_q
&=\boldsymbol Q_{\mathcal I_q}\boldsymbol Q_{\mathcal I_q}^\top
  \boldsymbol Q_{\mathcal I_q}'=\boldsymbol Q_{\mathcal I_q}',\\
\boldsymbol O_q^\top\boldsymbol O_q
&=(\boldsymbol Q_{\mathcal I_q}')^\top
  \boldsymbol Q_{\mathcal I_q}\boldsymbol Q_{\mathcal I_q}^\top
  \boldsymbol Q_{\mathcal I_q}'
=(\boldsymbol Q_{\mathcal I_q}')^\top\boldsymbol Q_{\mathcal I_q}'
=\boldsymbol I_{|\mathcal I_q|}.
\end{aligned}
\]
Thus, $\boldsymbol O_q$ is orthogonal and
$\boldsymbol Q_{\mathcal I_q}'=\boldsymbol Q_{\mathcal I_q}\boldsymbol O_q$.
The identity
$\boldsymbol B\boldsymbol Q_{\mathcal I_q}
=\bar\sigma_q\boldsymbol P_{\mathcal I_q}$ then gives
\[
\boldsymbol P_{\mathcal I_q}'
=\bar\sigma_q^{-1}\boldsymbol B\boldsymbol Q_{\mathcal I_q}'
=\bar\sigma_q^{-1}\boldsymbol B\boldsymbol Q_{\mathcal I_q}
  \boldsymbol O_q
=\boldsymbol P_{\mathcal I_q}\boldsymbol O_q.
\]
Putting the matrices $\boldsymbol O_q$ into their corresponding coordinate
blocks proves \eqref{eq:extended-svd-basis-change}.
In particular, an independent rotation of the left basis and the right
basis of the same positive block would generally change
$\boldsymbol B$; the rotations in
\eqref{eq:extended-svd-basis-change} are the same.

\noindent\textbf{Step 2: The covariance operator respects this change of coordinates.}
For every $\boldsymbol M\in\mathbb R^{r\times r}$,
\eqref{eq:extended-covariance-blocks} and
\eqref{eq:extended-svd-basis-change} give
\begin{align*}
\mathcal R_{\boldsymbol\Lambda_r}
  (\boldsymbol O^\top\boldsymbol M\boldsymbol O)
&=\sum_{q=1}^s
  \frac{\boldsymbol E_q\boldsymbol O^\top\boldsymbol M
        \boldsymbol O\boldsymbol E_q}{2\bar\sigma_q^2}\\
&=\boldsymbol O^\top
  \left(\sum_{q=1}^s
  \frac{\boldsymbol E_q\boldsymbol M\boldsymbol E_q}
       {2\bar\sigma_q^2}\right)\boldsymbol O
=\boldsymbol O^\top
  \mathcal R_{\boldsymbol\Lambda_r}(\boldsymbol M)\boldsymbol O.
\end{align*}
By \eqref{eq:extended-svd-basis-change},
$\boldsymbol S_r'=\boldsymbol S_r\boldsymbol T$ with
$\boldsymbol T=\operatorname{diag}(\boldsymbol O,\boldsymbol O)$.
Hence the projected noise covariance in
\eqref{eq:extended-projected-noise-covariance} transforms as
\[
(\boldsymbol S_r')^\top\boldsymbol\Sigma_\infty\boldsymbol S_r'
=\boldsymbol T^\top
  (\boldsymbol S_r^\top\boldsymbol\Sigma_\infty\boldsymbol S_r)
  \boldsymbol T.
\]
In particular, its blocks satisfy, for $a,b\in\{x,y\}$,
\[
\bigl(\widetilde{\boldsymbol\Sigma}_{\infty,ab}^{(r)}\bigr)'
=\boldsymbol O^\top
  \widetilde{\boldsymbol\Sigma}_{\infty,ab}^{(r)}\boldsymbol O.
\]
The same identity holds for their sums, differences, and transposes.
Substituting these block transformations into
\eqref{eq:extended-real-covariance} with $c_\star=0$, and using the
block formula \eqref{eq:extended-covariance-blocks}, proves
$\boldsymbol\Omega_{\infty,r}'
=\boldsymbol T^\top\boldsymbol\Omega_{\infty,r}\boldsymbol T$,
the first equality in \eqref{eq:extended-svd-covariance-invariance}.
Since $\boldsymbol S_r'=\boldsymbol S_r\boldsymbol T$ and
$\boldsymbol T\boldsymbol T^\top=\boldsymbol I_{2r}$,
\[
\begin{aligned}
\boldsymbol S_r'\boldsymbol\Omega_{\infty,r}'(\boldsymbol S_r')^\top
&=\boldsymbol S_r\boldsymbol T
  \boldsymbol T^\top\boldsymbol\Omega_{\infty,r}
  \boldsymbol T\boldsymbol T^\top\boldsymbol S_r^\top
=\boldsymbol S_r\boldsymbol\Omega_{\infty,r}\boldsymbol S_r^\top,\\
\boldsymbol S_r'(\boldsymbol S_r')^\top
&=\boldsymbol S_r\boldsymbol T\boldsymbol T^\top\boldsymbol S_r^\top
=\boldsymbol S_r\boldsymbol S_r^\top.
\end{aligned}
\]
These identities show that a change of basis changes the representation
of the Gaussian limit for the transformed iterate, while the projected
original iterate and its limiting distribution are unchanged.

\noindent\textbf{Step 3: Ordering of the positive singular values.}
A different ordering of the positive singular values is a common
permutation of the columns of $\boldsymbol P_r$ and $\boldsymbol Q_r$.
For its permutation matrix $\boldsymbol\Pi$, direct substitution into the
entrywise definition in
\eqref{eq:singular-value-covariance-operator} gives
\[
\mathcal R_{\boldsymbol\Pi^\top\boldsymbol\Lambda_r\boldsymbol\Pi}
  (\boldsymbol\Pi^\top\boldsymbol M\boldsymbol\Pi)
=\boldsymbol\Pi^\top
  \mathcal R_{\boldsymbol\Lambda_r}(\boldsymbol M)\boldsymbol\Pi.
\]
The cancellation in Step~2 therefore applies to permutations as well.
\end{proof}

\begin{proof}[Proof of Remark~\ref{rem:null-space-basis-invariance}]
Let $\boldsymbol P_0$, $\boldsymbol Q_0$, $\boldsymbol O_x$, and
$\boldsymbol O_y$ be as in Remark~\ref{rem:null-space-basis-invariance}.
The null-space equations give
\[
\boldsymbol B\boldsymbol Q_0'
=\boldsymbol B\boldsymbol Q_0\boldsymbol O_y=\boldsymbol0,
\qquad
\boldsymbol B^\top\boldsymbol P_0'
=\boldsymbol B^\top\boldsymbol P_0\boldsymbol O_x=\boldsymbol0.
\]
Thus, no relation between $\boldsymbol O_x$ and $\boldsymbol O_y$ is required.
The matrices $[\boldsymbol P_r\ \boldsymbol P_0]$ and
$[\boldsymbol Q_r\ \boldsymbol Q_0]$ are square orthogonal matrices,
because their columns form orthonormal bases of the positive-singular-value
subspaces and their orthogonal complements.
Together with the orthogonality of $\boldsymbol O_x$ and $\boldsymbol O_y$,
this gives
\[
\begin{aligned}
\boldsymbol P_0'(\boldsymbol P_0')^\top
&=\boldsymbol P_0\boldsymbol O_x\boldsymbol O_x^\top\boldsymbol P_0^\top
=\boldsymbol P_0\boldsymbol P_0^\top
=\boldsymbol I_{D_x}-\boldsymbol P_r\boldsymbol P_r^\top,\\
\boldsymbol Q_0'(\boldsymbol Q_0')^\top
&=\boldsymbol Q_0\boldsymbol O_y\boldsymbol O_y^\top\boldsymbol Q_0^\top
=\boldsymbol Q_0\boldsymbol Q_0^\top
=\boldsymbol I_{D_y}-\boldsymbol Q_r\boldsymbol Q_r^\top.
\end{aligned}
\]
Since $\boldsymbol P_r$ and $\boldsymbol Q_r$ are fixed, the matrix
$\boldsymbol S_r$ in \eqref{eq:extended-projected-coordinates} and the
projected noise covariance $\boldsymbol S_r^\top\boldsymbol\Sigma_\infty\boldsymbol S_r$
in \eqref{eq:extended-projected-noise-covariance} are unchanged.
Consequently, \eqref{eq:extended-real-covariance} with $c_\star=0$
gives the same $\boldsymbol\Omega_{\infty,r}$.
Both the projected original iterate
$\boldsymbol u_n^{(r)}=\boldsymbol S_r\boldsymbol S_r^\top\boldsymbol u_n$
and its limiting covariance
$\boldsymbol S_r\boldsymbol\Omega_{\infty,r}\boldsymbol S_r^\top$
are therefore independent of the null-space bases.
\end{proof}

\subsection{{Complex Recursions for the Proofs}}
\label{subsec:supp-recurrences}
{We now prepare the proofs of the extended limits in
Appendix~\ref{subsec:extended-theorems}
by writing DSEG in complex form. For these proofs, define
\begin{equation}
\label{eq:supp-akappa}
a_n:=\eta_n\gamma_n,\qquad
\kappa_n:=\frac{\eta_n}{\gamma_n},\qquad
s_n:=\sqrt{\frac{\kappa_n}{\kappa_{n+1}}},\qquad n\geq0.
\end{equation}
Here $a_n$ is the contraction scale, $\sqrt{\kappa_n}$ is the normalization,
and $s_n$ is the change in normalization between consecutive iterates.
With $c_\star$ from Assumption~\ref{ass:standing-stepsizes-extended},
Condition~(iii) of Assumption~\ref{ass:standing-stepsizes-extended}
becomes $s_n=1+c_\star a_n+o(a_n)$ as $n\to\infty$.
Condition~(i) of Assumption~\ref{ass:standing-stepsizes-extended} gives $\eta_n=\kappa_n\gamma_n\to0$, $a_n\to0$, and
$\eta_n^2/a_n=\kappa_n\to0$ as $n\to\infty$.
}

\paragraph{Scalar case.}
Under Assumption~\ref{ass:B}~\ref{ass:B:scalar}, the saddle-point
operator \eqref{eq:saddle-operator} is linear with
\(
\boldsymbol{A}=
\begin{pmatrix}
0&1\\
-1&0
\end{pmatrix},
\)
and its unique zero is the origin. Let
\(
\boldsymbol u_n=
\begin{pmatrix}
x_n\\
y_n
\end{pmatrix}.
\)
With initial iterate \(\boldsymbol u_0\in\mathbb R^2\), the operator
recursion \eqref{eq:dseg-main} specializes to
\begin{equation*}
\boldsymbol u_{n+\frac12}
=
\boldsymbol u_n-\gamma_n(\boldsymbol A\boldsymbol u_n+\boldsymbol\xi_n),
\quad
\boldsymbol u_{n+1}
=
\boldsymbol u_n-\eta_n(\boldsymbol A\boldsymbol u_{n+\frac12}+\boldsymbol\xi_{n+\frac12}).
\end{equation*}
Since \(\boldsymbol A^2=-\boldsymbol I_2\), eliminating the extrapolated iterate gives
\begin{equation}
\label{eq:scalar-one-step-recursion}
\boldsymbol u_{n+1}
=
\bigl((1-a_n)\boldsymbol I_2-\eta_n \boldsymbol A\bigr)\boldsymbol u_n
-\eta_n\boldsymbol\xi_{n+\frac12}
+a_n \boldsymbol A  \boldsymbol\xi_n.
\end{equation}
Introduce the complex iterate and complex noises
\(
z_n:=x_n+\mathrm{i}y_n,
\
\varepsilon_n:=\xi_{x,n}+\mathrm{i}\xi_{y,n},
\
\varepsilon_{n+\frac12}
:=
\xi_{x,n+\frac12}
+\mathrm{i}\xi_{y,n+\frac12}.
\)
Then \eqref{eq:scalar-one-step-recursion} is equivalently
\begin{equation}
\label{eq:scalar-complex-recursion}
z_{n+1}
=
{(d_n-c_\star a_n)} z_n
-\eta_n\varepsilon_{n+\frac12}
-\mathrm{i}a_n\varepsilon_n,
\quad
d_n:=1-{(1-c_\star)}a_n+\mathrm{i}\eta_n.
\end{equation}

\paragraph{Invertible case.}
Under Assumption~\ref{ass:B}~\ref{ass:B:invertible},
\(\boldsymbol B\in\mathbb R^{d\times d}\) is invertible. The associated
saddle-point operator \eqref{eq:saddle-operator} has the unique zero \((\boldsymbol 0,\boldsymbol 0)\), and the operator
recursion \eqref{eq:dseg-main} has the component form
\begin{equation}
\label{eq:general-bilinear-dseg-recursion}
\begin{aligned}
\boldsymbol x_{n+\frac12}
&=
\boldsymbol x_n-\gamma_n(\boldsymbol B\boldsymbol y_n+\boldsymbol\xi_{x,n}),
& \boldsymbol y_{n+\frac12}
&=
\boldsymbol y_n+\gamma_n(\boldsymbol B^\top \boldsymbol x_n-\boldsymbol\xi_{y,n}),\\
\boldsymbol x_{n+1}
&=
\boldsymbol x_n-\eta_n(\boldsymbol B\boldsymbol y_{n+\frac12}+\boldsymbol\xi_{x,n+\frac12}),
&\boldsymbol y_{n+1}
&=
\boldsymbol y_n+\eta_n(\boldsymbol B^\top \boldsymbol x_{n+\frac12}-\boldsymbol\xi_{y,n+\frac12}),
\end{aligned}
\end{equation}
where \( \boldsymbol{\xi}_n = (\boldsymbol{\xi}_{x,n}^\top, \boldsymbol{\xi}_{y,n}^\top)^{{\top}} \) and \( \boldsymbol{\xi}_{n+\frac12} = (\boldsymbol{\xi}_{x,n+\frac12}^\top, \boldsymbol{\xi}_{y,n+\frac12}^\top)^{{\top}} \). 

Under the SVD in \eqref{eq:general-bilinear-svd} and the transformation in \eqref{eq:general-bilinear-transformed-recursion},
we have
\begin{equation}
\label{eq:transform-component}
    \widetilde{\boldsymbol x}_n:=\boldsymbol P^\top \boldsymbol x_n,
    \quad
    \widetilde{\boldsymbol y}_n:=\boldsymbol Q^\top \boldsymbol y_n,
    \quad
    \widetilde{\boldsymbol\xi}_{x,n}:=\boldsymbol P^\top\boldsymbol\xi_{x,n},
    \quad
    \widetilde{\boldsymbol\xi}_{y,n}:=\boldsymbol Q^\top\boldsymbol\xi_{y,n}.
\end{equation}
Define
the complex iterate and complex noises by
\begin{equation}
\label{eq:transform-complex}
\boldsymbol z_n
:=
\widetilde{\boldsymbol x}_n+\mathrm{i}\widetilde{\boldsymbol y}_n,
\quad 
\boldsymbol\varepsilon_n
:=
\widetilde{\boldsymbol\xi}_{x,n}
+\mathrm{i}\widetilde{\boldsymbol\xi}_{y,n},
\quad
\boldsymbol\varepsilon_{n+\frac12}
:=
\widetilde{\boldsymbol\xi}_{x,n+\frac12}
+\mathrm{i}\widetilde{\boldsymbol\xi}_{y,n+\frac12}.
\end{equation}
For \(j\in\{1,\ldots,d\}\), define
\(
d_{j,n}
:=
1-{(\sigma_j^2-c_\star)}a_n+\mathrm{i}\sigma_j\eta_n,
\)
and let
\(
\boldsymbol D_n
:=
\operatorname{diag}(d_{1,n},\ldots,d_{d,n}).
\)
Eliminating the extrapolated iterate in
\eqref{eq:general-bilinear-dseg-recursion} gives the exact complex
recursion
\begin{equation}
\label{eq:general-bilinear-complex-recursion}
\boldsymbol z_{n+1}
=
{(\boldsymbol D_n-c_\star a_n\boldsymbol I_d)}\boldsymbol z_n
-\eta_n\boldsymbol\varepsilon_{n+\frac12}
-\mathrm{i}a_n \boldsymbol \Lambda \boldsymbol\varepsilon_n,
\ 
\boldsymbol D_n
:=
\operatorname{diag}(d_{1,n},\ldots,d_{d,n}),
\ 
d_{j,n}
:=
1-{(\sigma_j^2-c_\star)}a_n+\mathrm{i}\sigma_j\eta_n.
\end{equation}

\paragraph{General case.}
For a rectangular or rank-deficient $\boldsymbol B$, let
\(\boldsymbol{P}_r\), \(\boldsymbol{Q}_r\), and
\(\boldsymbol{\Lambda}_r=\operatorname{diag}(\sigma_1,\ldots,\sigma_r)\)
be defined as in
Corollary~\ref{cor:general-bilinear-positive-singular-last-iterate-clt}.
Define projected complex iterates and
noises by
\(
\boldsymbol{z}_n^{(r)}
:=
\boldsymbol{P}_r^\top\boldsymbol{x}_n
+\mathrm{i}\boldsymbol{Q}_r^\top\boldsymbol{y}_n,
\)
\(
\boldsymbol{\varepsilon}_n^{(r)}
:=
\boldsymbol{P}_r^\top\boldsymbol{\xi}_{x,n}
+\mathrm{i}\boldsymbol{Q}_r^\top\boldsymbol{\xi}_{y,n}\), and
\(\boldsymbol{\varepsilon}_{n+\frac12}^{(r)}
:=
\boldsymbol{P}_r^\top\boldsymbol{\xi}_{x,n+\frac12}
+\mathrm{i}\boldsymbol{Q}_r^\top\boldsymbol{\xi}_{y,n+\frac12}.
\)
With \(d_{j,n}\) defined in \eqref{eq:general-bilinear-complex-recursion},
eliminating the extrapolated iterate {yields}
\begin{equation}
\label{eq:general-bilinear-positive-singular-complex-recursion}
\boldsymbol{z}_{n+1}^{(r)}
=
{(\boldsymbol{D}_n^{(r)}-c_\star a_n\boldsymbol I_r)}\boldsymbol{z}_n^{(r)}
-\eta_n\boldsymbol{\varepsilon}_{n+\frac12}^{(r)}
-\mathrm{i}a_n\boldsymbol{\Lambda}_r\boldsymbol{\varepsilon}_n^{(r)},
\quad\boldsymbol{D}_n^{(r)}
:=
\operatorname{diag}(d_{1,n},\ldots,d_{r,n}).
\end{equation}

\paragraph{{Effect of normalization.}}
{In \eqref{eq:scalar-complex-recursion},
\eqref{eq:general-bilinear-complex-recursion}, and
\eqref{eq:general-bilinear-positive-singular-complex-recursion},
the unnormalized deterministic multiplier associated with a positive
singular value $\sigma$ is $1-\sigma^2a_n+\mathrm{i}\sigma\eta_n$;
take $\sigma=1$ in the scalar case.
Thus, $a_n$ determines the contraction scale.
After normalization by $\sqrt{\kappa_n}$, this contraction is modified
by the factor $s_n$ from \eqref{eq:supp-akappa}, which accounts for
the effect of the stepsize scaling on the normalization.
By Conditions~(i) and~(iii) of
Assumption~\ref{ass:standing-stepsizes-extended},
$s_n=1+c_\star a_n+o(a_n)$, $a_n\to0$, and
$\eta_n^2/a_n\to0$ as $n\to\infty$. Consequently,
\begin{equation}
\label{eq:extended-effective-contraction}
\begin{aligned}
\left|s_n(1-\sigma^2a_n+\mathrm{i}\sigma\eta_n)\right|^2
&=s_n^2\bigl[(1-\sigma^2a_n)^2+\sigma^2\eta_n^2\bigr]\\
&=1-2(\sigma^2-c_\star)a_n+o(a_n),\qquad n\to\infty.
\end{aligned}
\end{equation}
Hence, normalization reduces the effective contraction coefficient
from $\sigma^2$ to $\sigma^2-c_\star$, requiring
$\sigma^2>c_\star$ to ensure contraction.
Under $\sigma^2>c_\star$, Condition~(ii) of
Assumption~\ref{ass:standing-stepsizes-extended}, which requires
$\sum_{n=0}^\infty a_n=\infty$, ensures that the cumulative contraction
diverges. In particular, the product of the normalized deterministic
multipliers vanishes, eliminating the effect of initialization.
Together with the vanishing stepsizes, this allows the iterates to
approach the solution, with their normalized fluctuations governed
by the noise.
The multipliers $d_n$ and $d_{j,n}$ in
\eqref{eq:scalar-complex-recursion} and
\eqref{eq:general-bilinear-complex-recursion} incorporate the leading
normalization correction; their exact unnormalized counterparts are
$d_n-c_\star a_n$ and $d_{j,n}-c_\star a_n$, respectively.
At $c_\star=0$, they agree with the multipliers used for the main-paper results.}

\subsection{{Auxiliary Assumptions Derived from the Original Assumptions}}
\label{subsec:supp-assumptions}
{This subsection records auxiliary step-size and complex-noise conditions
used in the proofs. Proposition~\ref{lem:finite-variation} derives
Assumption~\ref{ass:oscillatory-step-regularity} from
Assumption~\ref{ass:standing-stepsizes-extended}; it also derives
Assumption~\ref{ass:stepsize-scalar} when $c_\star<1$, as already required
by the scalar Theorem~\ref{thm:scalar-last-iterate-clt-extended}.
Proposition~\ref{prop:noise-condition-equiv} derives
Assumption~\ref{ass:complex-noise} from Assumption~\ref{ass:standing-noise}.
Thus, these auxiliary assumptions impose no additional requirements
on the limit theorems.}

\begin{assump}
\label{ass:stepsize-scalar}
{Let \(0\leq c_\star<1\).}
{Suppose that conditions~(i)--(iii) of Assumption~{\ref{ass:standing-stepsizes-extended}} hold.} With the abbreviations in  \eqref{eq:supp-akappa} and \(d_n\) defined in \eqref{eq:scalar-complex-recursion}, we define \(b_n=a_n/(1-d_n^2)\), and assume 
\(
\sum_{n=N}^{\infty}|b_{n+1}-b_n|\longrightarrow0{\quad(N\to\infty)}.
\)
\end{assump}

\begin{assump}
\label{ass:oscillatory-step-regularity}
With the abbreviations in  \eqref{eq:supp-akappa} and \(d_{j,n}\) defined in \eqref{eq:general-bilinear-complex-recursion}, we define
\[
b_{jk,n}^{-}
:=
\frac{a_n}{1-d_{j,n}\overline{d_{k,n}}}
\quad(\sigma_j\ne\sigma_k),
\quad
b_{jk,n}^{+}
:=
\frac{a_n}{1-d_{j,n}d_{k,n}},
\]
and assume {that, as \(N\to\infty\),}
\[
\sum_{n=N}^{\infty}
|b_{jk,n+1}^{-}-b_{jk,n}^{-}|\longrightarrow0
\ (\sigma_j\ne\sigma_k),
\quad
\sum_{n=N}^{\infty}
|b_{jk,n+1}^{+}-b_{jk,n}^{+}|\longrightarrow0
\quad(1\le j,k\le d).
\]
\end{assump}

Assumptions~\ref{ass:stepsize-scalar} and \ref{ass:oscillatory-step-regularity} can be directly applied to derive the auxiliary results in Appendices~\ref{subsec:scalar-proof-tools} and \ref{subsec:bilinear-proof-tools}.

\begin{prop}
\label{lem:finite-variation}
    Under Assumption~{\ref{ass:standing-stepsizes-extended}}, Assumption~\ref {ass:oscillatory-step-regularity} holds. {If \(c_\star<1\), Assumption~\ref{ass:stepsize-scalar} also holds.}
\end{prop}

\begin{assump}[Complex form of the {initialization and} noise conditions]
\label{ass:complex-noise}
{Use the deterministic initial iterate $\boldsymbol u_0$ and the
filtration $\{\mathcal F_n\}_{n\ge0}$ specified in
Assumption~\ref{ass:standing-noise}.
Within this assumption, $\boldsymbol\varepsilon_t$ denotes the scalar noise
$\varepsilon_t\in\mathbb C$ in \eqref{eq:scalar-complex-recursion},
the noise $\boldsymbol\varepsilon_t\in\mathbb C^d$ in \eqref{eq:transform-complex},
or the projected noise $\boldsymbol\varepsilon_t^{(r)}\in\mathbb C^r$ in
\eqref{eq:general-bilinear-positive-singular-complex-recursion},
in the scalar, invertible, or general case, respectively,
for $t=n,n+\tfrac12$.
For each $n\ge0$, both $\boldsymbol\varepsilon_n$ and
$\boldsymbol\varepsilon_{n+\frac12}$ are $\mathcal F_{n+1}$-measurable
and satisfy the following conditions:}
\begin{enumerate}[label=(\roman*)]
    \item For every \(n\ge0\), the noise terms satisfy
    \(
    \mathbb E[\boldsymbol{\varepsilon}_n\mid\mathcal F_n]=0
    \)
    and
    \(
    \mathbb E[\boldsymbol{\varepsilon}_{n+\frac12}\mid\mathcal F_n]=0
    \).
    \item There exist \(\delta>0\) and {a deterministic} \({C_\varepsilon}<\infty\) such that \(\sup_{n\ge0}\mathbb E[\|\boldsymbol{\varepsilon}_n\|^{2+\delta}+\|\boldsymbol{\varepsilon}_{n+\frac12}\|^{2+\delta}\mid\mathcal F_n]\le C_\varepsilon\).
    \item The conditional covariance \(\boldsymbol H_n
    :=
    \mathbb E[
    \boldsymbol\varepsilon_{n+\frac12}\boldsymbol\varepsilon_{n+\frac12}^{\mathsf H}
    \mid\mathcal F_n]\) and pseudo-covariance \({\boldsymbol J_n:=}\mathbb E[
    \boldsymbol\varepsilon_{n+\frac12}\boldsymbol\varepsilon_{n+\frac12}^{\top}
    \mid\mathcal F_n]\) 
    satisfy \(\boldsymbol H_n\xrightarrow{p} \boldsymbol H\) and \(\boldsymbol J_n\xrightarrow{p} \boldsymbol J\), where {the limits are deterministic,}
    \(\boldsymbol H\) is Hermitian positive semidefinite and \(\boldsymbol J\) is complex
    symmetric.
\end{enumerate}
\end{assump}
Assumption~\ref{ass:complex-noise} is the equivalent complex version of Assumption~\ref{ass:standing-noise} {for the scalar and invertible cases}.
\begin{prop}\label{prop:noise-condition-equiv}
    {In the scalar and invertible cases,} Assumption~\ref{ass:standing-noise} is equivalent to Assumption~\ref{ass:complex-noise}.
    {In the general case, Assumption~\ref{ass:standing-noise} implies Assumption~\ref{ass:complex-noise} for the projected noise in \eqref{eq:general-bilinear-positive-singular-complex-recursion}.}
    Moreover, {in the scalar and invertible cases,} under Assumption~\ref{ass:standing-noise}, with \(\widetilde{\boldsymbol{P}}\) {defined in} \eqref{eq:general-bilinear-transformed-recursion} and the partition of covariance \(\widetilde{\boldsymbol{\Sigma}}_\infty
    :=
    \widetilde{\boldsymbol{P}}^\top\boldsymbol{\Sigma}_\infty\widetilde{\boldsymbol{P}}\) in \eqref{eq:noise-cov-partition}, we have 
\begin{align}
\label{eq:supp-H-real}
\boldsymbol H
&=
\widetilde {\boldsymbol{\Sigma}}_{\infty,xx}
+\widetilde {\boldsymbol{\Sigma}}_{\infty,yy}
+\mathrm{i}\bigl(
\widetilde {\boldsymbol{\Sigma}}_{\infty,xy}^{\top}
-\widetilde {\boldsymbol{\Sigma}}_{\infty,xy}
\bigr),\\
\label{eq:supp-J-real}
\boldsymbol J
&=
\widetilde {\boldsymbol{\Sigma}}_{\infty,xx}
-\widetilde {\boldsymbol{\Sigma}}_{\infty,yy}
+\mathrm{i}\bigl(
\widetilde {\boldsymbol{\Sigma}}_{\infty,xy}
+ 
\widetilde {\boldsymbol{\Sigma}}_{\infty,xy}^{\top}
\bigr).
\end{align}
\end{prop}

\begin{proof}[Proof of Proposition~\ref{lem:finite-variation}]
We first prove Assumption~\ref{ass:stepsize-scalar} {when \(c_\star<1\)}.
Under Assumption~{\ref{ass:standing-stepsizes-extended}}, we have
\((\eta_n,\gamma_n)\to(0,0)\).
Direct expansion gives
\(1-d_n^2=\eta_nH_0(\eta_n,\gamma_n)\), where
\(
H_0(\eta,\gamma)
:=2{(1-c_\star)}\gamma+\eta-{(1-c_\star)^2}\eta\gamma^2-2\mathrm{i}(1-{(1-c_\star)}\eta\gamma).
\)
Thus \(b_n=F_0(\eta_n,\gamma_n)\), with
\(F_0(\eta,\gamma):=\gamma/H_0(\eta,\gamma)\). Since
\(H_0(0,0)=-2\mathrm{i}\), \(F_0\) is continuously differentiable and
therefore locally Lipschitz near the origin. For all sufficiently large
\(n\),
\(
|b_{n+1}-b_n|
\le
C\bigl(|\eta_{n+1}-\eta_n|+|\gamma_{n+1}-\gamma_n|\bigr).
\)
Summability of the right-hand side, together with the finitely many
initial terms, proves Assumption~\ref{ass:stepsize-scalar}. {The denominators defining $b_n$ in Assumption~\ref{ass:stepsize-scalar}
and $b_{jk,n}^{\pm}$ in Assumption~\ref{ass:oscillatory-step-regularity}
are nonzero for all sufficiently large indices; the tail-variation
claims in these two assumptions do not require values at earlier indices.}

Next, we prove Assumption~\ref{ass:oscillatory-step-regularity}.
Direct expansion gives
\begin{align*}
1- & d_{j,n}\overline{d_{k,n}}
=
\eta_n H_{jk}^{-}(\eta_n,\gamma_n),
\quad
1-d_{j,n}d_{k,n}
=
\eta_n H_{jk}^{+}(\eta_n,\gamma_n),\\
H_{jk}^{-}(\eta,\gamma)
&:=
(\sigma_j^2+\sigma_k^2{-2c_\star})\gamma
-{(\sigma_j^2-c_\star)(\sigma_k^2-c_\star)}\eta\gamma^2-\sigma_j\sigma_k\eta
-\mathrm{i}(\sigma_j-\sigma_k)(1+{(\sigma_j\sigma_k+c_\star)}\eta\gamma),\\
H_{jk}^{+}(\eta,\gamma)
&:=
(\sigma_j^2+\sigma_k^2{-2c_\star})\gamma
-{(\sigma_j^2-c_\star)(\sigma_k^2-c_\star)}\eta\gamma^2+\sigma_j\sigma_k\eta
-\mathrm{i}(\sigma_j+\sigma_k)(1-{(\sigma_j\sigma_k-c_\star)}\eta\gamma).
\end{align*}
Therefore \(b_{jk,n}^{\pm}=F_{jk}^{\pm}(\eta_n,\gamma_n)\), where
\(F_{jk}^{\pm}(\eta,\gamma):=\gamma/H_{jk}^{\pm}(\eta,\gamma)\).
At the origin,
\[
H_{jk}^{-}(0,0)=-\mathrm{i}(\sigma_j-\sigma_k),
\quad
H_{jk}^{+}(0,0)=-\mathrm{i}(\sigma_j+\sigma_k).
\]
Thus every required \(F_{jk}^{-}\) with \(\sigma_j\ne\sigma_k\), and
every \(F_{jk}^{+}\), is locally Lipschitz. There are finitely many
pairs, so one common Lipschitz constant applies. The finite total
variation of \((\eta_n,\gamma_n)\) then proves both summability claims, yielding Assumption~\ref{ass:oscillatory-step-regularity}.
\end{proof}

\begin{proof}[Proof of Proposition~\ref{prop:noise-condition-equiv}]
We first give the relationship between the real and complex noise terms.
The real noise terms {are} decomposed as
\( \boldsymbol{\xi}_n = (\boldsymbol{\xi}_{x,n}^\top, \boldsymbol{\xi}_{y,n}^\top)^{{\top}} \) and \( \boldsymbol{\xi}_{n+\frac12} = (\boldsymbol{\xi}_{x,n+\frac12}^\top, \boldsymbol{\xi}_{y,n+\frac12}^\top)^{{\top}} \).
Then
from the definition in \eqref{eq:transform-component} and \eqref{eq:transform-complex}, we have \(
\boldsymbol\varepsilon_n
:=
\boldsymbol P^\top {\boldsymbol\xi}_{x,n}
+\mathrm{i} \boldsymbol Q^\top {\boldsymbol\xi}_{y,n},
\
\boldsymbol\varepsilon_{n+\frac12}
:=
\boldsymbol P^\top {\boldsymbol\xi}_{x,n+\frac12}
+\mathrm{i} \boldsymbol Q^\top {\boldsymbol\xi}_{y,n+\frac12}.
\)
Because \( \boldsymbol  P\) and \(  \boldsymbol  Q\) are orthogonal matrices, the equivalence of Condition~(i) {of Assumption~\ref{ass:standing-noise}
and Condition~(i) of Assumption~\ref{ass:complex-noise}} follows.
By expanding {Definition~\ref{def:complex-covariance}}, we obtain the equivalence of Condition~(iii) {of Assumption~\ref{ass:standing-noise}
and Condition~(iii) of Assumption~\ref{ass:complex-noise}}, and the expressions in \eqref{eq:supp-H-real} and \eqref{eq:supp-J-real}.
{For the reverse implication, \eqref{eq:complex-vector-real-covariance},
applied to the conditional second moments given $\mathcal F_n$, recovers
the transformed real conditional covariance from
$(\boldsymbol H_n,\boldsymbol J_n)$. The inverse orthogonal transformation
in \eqref{eq:transform-component} then recovers the original real
conditional covariance. Both maps are fixed and linear, so they preserve
convergence in probability as $n\to\infty$.}
As for the equivalence of Condition~(ii) {of Assumption~\ref{ass:standing-noise}
and Condition~(ii) of Assumption~\ref{ass:complex-noise}}, we notice that \(\|\boldsymbol \xi_n\|^2 = \|\boldsymbol \xi_{x,n}\|^2 + \|\boldsymbol \xi_{y,n}\|^2
= \|\widetilde{\boldsymbol {\xi}}_{x,n}\|^2 + \|\widetilde{\boldsymbol{ \xi}}_{y,n}\|^2 
= \| \boldsymbol{\varepsilon}_{n} \|^2 \).
Thus, for any $\delta > 0$, \( \| \boldsymbol \xi_n\|^{2+\delta} = \| \boldsymbol{\varepsilon}_{n} \|^{2+\delta} \).
Similarly, \( \| \boldsymbol \xi_{n+\frac12}\|^{2+\delta} = \| \boldsymbol{\varepsilon}_{n+\frac12} \|^{2+\delta} \).
Then we obtain the equivalence of Condition~(ii) {of Assumption~\ref{ass:standing-noise}
and Condition~(ii) of Assumption~\ref{ass:complex-noise}}.
{For the scalar case, the noise transformation in
\eqref{eq:scalar-complex-recursion} is the identity on \((\xi_x,\xi_y)\),
so the same argument applies. For a rectangular or rank-deficient matrix,
the matrices $\boldsymbol P_r$ and $\boldsymbol Q_r$ in
\eqref{eq:extended-thin-svd}, used in the noise transformation in
\eqref{eq:general-bilinear-positive-singular-complex-recursion},
have orthonormal columns. Hence, the projected noises satisfy
\[
\|\boldsymbol\varepsilon_t^{(r)}\|^2
=\|\boldsymbol P_r^\top\boldsymbol\xi_{x,t}\|^2+\|\boldsymbol Q_r^\top\boldsymbol\xi_{y,t}\|^2
\leq\|\boldsymbol\xi_t\|^2,\qquad t=n,n+\tfrac12.
\]
Consequently, Assumption~\ref{ass:standing-noise} implies Conditions~(i)--(iii)
of Assumption~\ref{ass:complex-noise} for the projected noises in
\eqref{eq:general-bilinear-positive-singular-complex-recursion}, with the
filtration specified in Assumption~\ref{ass:standing-noise};
the reverse implication is not needed. For this projection, define
\begin{equation}
\label{eq:supp-projected-HJ}
\begin{aligned}
\boldsymbol H^{(r)}
&:=\widetilde{\boldsymbol\Sigma}_{\infty,xx}^{(r)}+\widetilde{\boldsymbol\Sigma}_{\infty,yy}^{(r)}
+\mathrm{i}\bigl((\widetilde{\boldsymbol\Sigma}_{\infty,xy}^{(r)})^\top-\widetilde{\boldsymbol\Sigma}_{\infty,xy}^{(r)}\bigr),\\
\boldsymbol J^{(r)}
&:=\widetilde{\boldsymbol\Sigma}_{\infty,xx}^{(r)}-\widetilde{\boldsymbol\Sigma}_{\infty,yy}^{(r)}
+\mathrm{i}\bigl(\widetilde{\boldsymbol\Sigma}_{\infty,xy}^{(r)}+(\widetilde{\boldsymbol\Sigma}_{\infty,xy}^{(r)})^\top\bigr),
\end{aligned}
\end{equation}
using the covariance blocks in \eqref{eq:extended-projected-noise-covariance}. Conditional multiplication of \(\boldsymbol\varepsilon_{n+1/2}^{(r)}\) by its conjugate transpose and transpose gives, respectively,
\[
\mathbb E[\boldsymbol\varepsilon_{n+1/2}^{(r)}(\boldsymbol\varepsilon_{n+1/2}^{(r)})^{\mathsf H}\mid\mathcal F_n]\xrightarrow{p}\boldsymbol H^{(r)},\qquad
\mathbb E[\boldsymbol\varepsilon_{n+1/2}^{(r)}(\boldsymbol\varepsilon_{n+1/2}^{(r)})^\top\mid\mathcal F_n]\xrightarrow{p}\boldsymbol J^{(r)}
\]
as \(n\to\infty\), by Condition~(iii) of Assumption~\ref{ass:standing-noise}.}

\end{proof}

\subsection{{Complex Versions of the Limit Theorems}}
\label{subsec:full-theoretical-results}
{This subsection states the complex versions of
Theorems~\ref{thm:scalar-last-iterate-clt-extended} and
\ref{thm:invertible-bilinear-last-iterate-clt-extended} and
Corollary~\ref{cor:general-bilinear-positive-singular-last-iterate-clt-extended}
for use in the proofs in Appendices~\ref{app:scalar-proof} and
\ref{app:bilinear-proof}.}
The complex Gaussian notation is defined in Definition~\ref{def:complex-gaussian},
and all the limiting complex distributions are proper.

\begin{thm}[Last-iterate CLT for the scalar
case, {complex form}]
\label{thm:scalar-last-iterate-clt}
Suppose that Assumptions~{\ref{ass:standing-stepsizes-extended}}, \ref{ass:standing-noise}, and \ref{ass:B}~\ref{ass:B:scalar} hold. {Assume \(0\leq c_\star<1\).}
With \(H\) defined in \eqref{eq:supp-H-real},
the last iterate of \eqref{eq:scalar-complex-recursion} satisfies
\(
 \frac{z_n}{\sqrt{\eta_n/\gamma_n}}
\Rightarrow \mathcal{CN}\left(0,\frac{H}{2{(1-c_\star)}}\right)
\)
as \(n \to \infty\).
\end{thm}
{Since $z_n=x_n+\mathrm{i}y_n$ in \eqref{eq:scalar-complex-recursion},
taking real and imaginary parts and using
\eqref{eq:proper-complex-vector-real-covariance} converts
Theorem~\ref{thm:scalar-last-iterate-clt} into the real limit}
for the last iterate of {\eqref{eq:scalar-one-step-recursion}}:
\[
\frac{1}{\sqrt{\eta_n/\gamma_n}}
\begin{pmatrix}
x_n\\
y_n
\end{pmatrix}
\Rightarrow
\mathcal N\left(
0,\frac{H}{4{(1-c_\star)}}\boldsymbol I_2
\right),\qquad n\to\infty.
\]

For the scalar case \(\boldsymbol B=1\), \(H \) defined in \eqref{eq:supp-H-real} is also a scalar.
One can check \( H
=
\widetilde {{\Sigma}}_{\infty,xx}
+\widetilde {{\Sigma}}_{\infty,yy} =  {{\Sigma}}_{\infty,xx}
+ {{\Sigma}}_{\infty,yy}\),
and thus, Theorem~\ref{thm:scalar-last-iterate-clt} implies {Theorem~\ref{thm:scalar-last-iterate-clt-extended}; when \(c_\star=0\), it recovers} Theorem~\ref{thm:scalar-last-iterate-clt-main}.

\begin{thm}[Last-iterate CLT for an invertible \(\boldsymbol{B}\), {complex form}]
\label{thm:invertible-bilinear-last-iterate-clt}
Suppose that Assumptions~{\ref{ass:standing-stepsizes-extended}}, \ref{ass:standing-noise}, and \ref{ass:B}~\ref{ass:B:invertible} hold. {Assume \(\min_{1\leq j\leq d}\sigma_j^2>c_\star\).}
With  \(\mathcal R_{\boldsymbol{\Lambda}{,c_\star}} \) defined in {\eqref{eq:extended-covariance-operator}} and \(\boldsymbol H\)  defined in \eqref{eq:supp-H-real}, the last iterate of \eqref{eq:general-bilinear-complex-recursion} satisfies
\(
    \frac{\boldsymbol{z}_n}{\sqrt{\eta_n/\gamma_n}}
    \Rightarrow \mathcal{CN}\left(\boldsymbol 0,\mathcal R_{\boldsymbol{\Lambda}{,c_\star}}(\boldsymbol{H}) \right)
\)
as \(n \to \infty\).
\end{thm}
{Taking real and imaginary parts of the complex iterate in
\eqref{eq:transform-complex} and using
\eqref{eq:proper-complex-vector-real-covariance} converts the limit in
Theorem~\ref{thm:invertible-bilinear-last-iterate-clt} into the limiting law
of the transformed real iterate. Applying the inverse orthogonal
transformation in \eqref{eq:transform-component}, the original iterate
of \eqref{eq:general-bilinear-dseg-recursion} satisfies}
\begin{equation*}
\frac{1}{\sqrt{\eta_n/\gamma_n}}
\begin{pmatrix}
\boldsymbol{x}_n\\
\boldsymbol{y}_n
\end{pmatrix}
\Rightarrow
\mathcal N\left(
\boldsymbol{0},
\ \frac12\begin{pmatrix}
\boldsymbol{P}&\boldsymbol{0}\\
\boldsymbol{0}&\boldsymbol{Q}
\end{pmatrix}
\begin{pmatrix}
\operatorname{Re} \bigl(\mathcal R_{\boldsymbol{\Lambda}{,c_\star}}(\boldsymbol{H})\bigr) & -\operatorname{Im} \bigl(\mathcal R_{\boldsymbol{\Lambda}{,c_\star}}(\boldsymbol{H})\bigr) \\
\operatorname{Im} \bigl(\mathcal R_{\boldsymbol{\Lambda}{,c_\star}}(\boldsymbol{H})\bigr) & \operatorname{Re} \bigl(\mathcal R_{\boldsymbol{\Lambda}{,c_\star}}(\boldsymbol{H})\bigr)
\end{pmatrix}
\begin{pmatrix}
\boldsymbol{P}^\top&\boldsymbol{0}\\
\boldsymbol{0}&\boldsymbol{Q}^\top
\end{pmatrix}
\right)
\end{equation*}
as \(n \to \infty\).

Combining the definition in {\eqref{eq:extended-covariance-operator}} and \eqref{eq:supp-H-real},
Theorem~\ref{thm:invertible-bilinear-last-iterate-clt} implies {Theorem~\ref{thm:invertible-bilinear-last-iterate-clt-extended}; when \(c_\star=0\), it recovers} Theorem~\ref{thm:invertible-bilinear-last-iterate-clt-main}.

\begin{cor}[{Projected} Last-iterate CLT for a general \(\boldsymbol{B}\), {complex form}]
\label{cor:general-bilinear-positive-singular-last-iterate-clt}
Suppose that Assumptions~{\ref{ass:standing-stepsizes-extended}}, \ref{ass:standing-noise}, and \ref{ass:B}~\ref{ass:B:general} hold. {Assume \(\min_{1\leq j\leq r}\sigma_j^2>c_\star\).}
Let \(\boldsymbol{P}_r\) and \(\boldsymbol{Q}_r\) contain the first \(r\) columns of \(\boldsymbol{P}\) and \(\boldsymbol{Q}\) in \eqref{eq:general-bilinear-svd}, and let
\(
\boldsymbol{\Lambda}_r:=\operatorname{diag}(\sigma_1,\ldots,\sigma_r).
\)
Define \(\mathcal R_{\boldsymbol{\Lambda}_r{,c_\star}}\) as in {\eqref{eq:extended-covariance-operator}}.
{Use the projected complex noise covariance \(\boldsymbol H^{(r)}\) defined in \eqref{eq:supp-projected-HJ}.}
The last iterate of \eqref{eq:general-bilinear-positive-singular-complex-recursion} satisfies
\(
    \frac{\boldsymbol{z}_n^{(r)}}{\sqrt{\eta_n/\gamma_n}}
    \Rightarrow \mathcal{CN}\left(\boldsymbol 0,\mathcal R_{\boldsymbol{\Lambda}_r{,c_\star}}(\boldsymbol{H}^{(r)}) \right)
\)
as \(n \to \infty\).
\end{cor}
{The real and imaginary parts of the complex iterate in
\eqref{eq:general-bilinear-positive-singular-complex-recursion} are
$\boldsymbol P_r^\top\boldsymbol x_n$ and
$\boldsymbol Q_r^\top\boldsymbol y_n$.
By \eqref{eq:proper-complex-vector-real-covariance},
Corollary~\ref{cor:general-bilinear-positive-singular-last-iterate-clt}
therefore gives}

\begin{equation*}
\frac{1}{\sqrt{\eta_n/\gamma_n}}
\begin{pmatrix}
\boldsymbol{P}_r^\top \boldsymbol{x}_n\\
\boldsymbol{Q}_r^\top
\boldsymbol{y}_n
\end{pmatrix}
\Rightarrow
\mathcal N\left(
\boldsymbol{0},
\ \frac12
\begin{pmatrix}
\operatorname{Re} \bigl(\mathcal R_{\boldsymbol{\Lambda}_r{,c_\star}}(\boldsymbol{H}^{(r)})\bigr) & -\operatorname{Im} \bigl(\mathcal R_{\boldsymbol{\Lambda}_r{,c_\star}}(\boldsymbol{H}^{(r)})\bigr) \\
\operatorname{Im} \bigl(\mathcal R_{\boldsymbol{\Lambda}_r{,c_\star}}(\boldsymbol{H}^{(r)})\bigr) & \operatorname{Re} \bigl(\mathcal R_{\boldsymbol{\Lambda}_r{,c_\star}}(\boldsymbol{H}^{(r)})\bigr)
\end{pmatrix}
\right)
\end{equation*}
as \(n \to \infty\).

{Using the projected noise covariance in \eqref{eq:supp-projected-HJ}
identifies the real covariance obtained from
Corollary~\ref{cor:general-bilinear-positive-singular-last-iterate-clt}
through \eqref{eq:proper-complex-vector-real-covariance} with
$\boldsymbol\Omega_{\infty,r}^{(c_\star)}$ in \eqref{eq:extended-real-covariance}.
Multiplication by $\boldsymbol S_r$ in \eqref{eq:extended-projected-coordinates}
gives the limit of the projected original iterate.}
Thus, Corollary~\ref{cor:general-bilinear-positive-singular-last-iterate-clt} implies {Corollary~\ref{cor:general-bilinear-positive-singular-last-iterate-clt-extended}; when \(c_\star=0\), it recovers} Corollary~\ref{cor:general-bilinear-positive-singular-last-iterate-clt-main}.

\section{Proof for the Scalar Case}
\label{app:scalar-proof}

In this section, we first state several auxiliary results, and then give the proof of Theorem~\ref{thm:scalar-last-iterate-clt}, followed by the proofs of these auxiliary results.

\subsection{Auxiliary Results}
\label{subsec:scalar-proof-tools}

The first auxiliary result is the convergence rate of mean-squared errors, which identifies the normalization factor and helps to control higher-order error terms.

\begin{prop}[Mean-squared rate]
\label{prop:scalar-mean-square-rate}
Under the conditions of Theorem~\ref{thm:scalar-last-iterate-clt},
we have \({\mathbb E}|z_n|^2=\mathbb E[x_n^2+y_n^2]
=O(\kappa_n)\).
\end{prop}

Lemma~\ref{lem:scalar-basic-product} concerns the squared modulus of complex weights in the martingale difference approximation.
These results are useful for determining the variance limit and controlling error terms.

\begin{lem}
\label{lem:scalar-basic-product}
For \(a_n\) defined in \eqref{eq:supp-akappa},
let \(d_n=1-{(1-c_\star)}a_n+\mathrm{i}\eta_n\), \(\Phi_{n,k}=\prod_{\ell=k+1}^{n}d_\ell\), and \(S_{n,k}=\sum_{\ell=k+1}^{n}a_\ell {, -1\leq k\leq n}\), with \(\Phi_{n,n}=1\) {and \(S_{n,n}=0\)}. Under Assumption~\ref{ass:stepsize-scalar}, the following statements hold.
\begin{enumerate}[label=(\roman*)]
\item\label{item:product-global}
There exists \(C_0>0\), independent of \(n\) and \(k\), such that
\begin{equation}
\label{eq:product-global}
|\Phi_{n,k}|^2\le C_0e^{-{(1-c_\star)}S_{n,k}},\quad {-1} \le k\le n.
\end{equation}
Consequently, for every fixed \(k{\geq -1}\),
\begin{equation}
\label{eq:product-fixed-k}
\Phi_{n,k}\longrightarrow0\quad\text{as }n\to\infty.
\end{equation}

\item\label{item:product-sums}
For each \(q\in\{1,2\}\),
\begin{equation}
\label{eq:product-sum-bound}
B_q:=\sup_{n\ge0}\sum_{k=0}^{n}a_k|\Phi_{n,k}|^q<\infty.
\end{equation}

\item\label{item:product-window}
There exists \(N_0\) such that, for every fixed \(T>0\), defining
\[
m(n,T):=\min\{m\in\{N_0,\ldots,n\}:S_{n,m}\le T\},
\]
we have \(m(n,T)\to\infty\), \(S_{n,m(n,T)}\to T\), and \(S_{n,m(n,T)-1}\to T\) as \(n\to\infty\), and
\begin{equation}
\label{eq:product-window}
\sup_{m(n,T)\le k\le n}\left||\Phi_{n,k}|^2e^{2{(1-c_\star)}S_{n,k}}-1\right|\longrightarrow0.
\end{equation}

\item\label{item:product-limits}
The squared weights satisfy
\begin{align}
\label{eq:product-total-weight}
\sum_{k=0}^{n}a_k|\Phi_{n,k}|^2& \longrightarrow{\frac{1}{2(1-c_\star)}}\quad\text{as }n\to\infty,\\
\label{eq:product-max-weight}
\max_{0\le k\le n}a_k|\Phi_{n,k}|^2& \longrightarrow0\quad\text{as }n\to\infty.
\end{align}
\end{enumerate}
\end{lem}

Lemma~\ref{lem:scalar-accumulated-remainder} ensures that the remainder in the martingale difference approximation is negligible.
Under Proposition~\ref{prop:scalar-mean-square-rate},  we have \(
\mathbb E|\check z_n|^2
=
\frac{\mathbb E|z_n|^2}{\kappa_n}
=
O(1).
\)
Thus, the condition \(\sup_{n\ge0}\mathbb E|\check z_n|^2<\infty\) naturally holds.

\begin{lem}
\label{lem:scalar-accumulated-remainder}
Let \(\check z_{n+1}=d_n\check z_n-\sqrt{a_n}\varepsilon_{n+\frac12}+\rho_{n+1}\), where \(d_n=1-{(1-c_\star)}a_n+\mathrm{i}\eta_n\) and
\[
\rho_{n+1}={\bigl((s_n-1)d_n-s_n c_\star a_n\bigr)}\check z_n-(s_n-1)\sqrt{a_n}\varepsilon_{n+\frac12}-\mathrm{i}s_n\gamma_n\sqrt{a_n}\varepsilon_n,\quad s_n=\sqrt{\frac{\kappa_n}{\kappa_{n+1}}}.
\]
Suppose that Assumptions~\ref{ass:stepsize-scalar} and ~\ref{ass:complex-noise} hold. If \(\sup_{n\ge0}\mathbb E|\check z_n|^2<\infty\), then
\[
\sum_{k=0}^{n}\Phi_{n,k}\rho_{k+1}\longrightarrow0\quad\text{in probability}.
\]
\end{lem}

Lemmas~\ref{lem:weighted-l1-replacement} and \ref{lem:abel-oscillatory-cancellation} are technical lemmas on triangular arrays and are useful for determining the limits of variance {and} pseudo-variance. 

\begin{lem}
\label{lem:weighted-l1-replacement}
Let \(\boldsymbol{\Theta}_k\) and \(\boldsymbol{\Theta}\) be random matrices in \(\mathbb C^{r\times s}\), equipped with any fixed matrix norm, {with \(\mathbb E\|\boldsymbol\Theta\|<\infty\) and \(\mathbb E\|\boldsymbol\Theta_k\|<\infty\) for every \(k\geq0\)}. Let \(\{c_{n,k}:0\le k\le n\}\subset\mathbb C\) be a deterministic triangular array satisfying
\[
B_c:=\sup_{n\ge0}\sum_{k=0}^{n}|c_{n,k}|<\infty,\quad c_{n,k}\longrightarrow0\quad\text{for every fixed }k.
\]
If \(\mathbb E\|\boldsymbol{\Theta}_k-\boldsymbol{\Theta}\|\to0\), then
\(
\sum_{k=0}^{n}c_{n,k}(\boldsymbol{\Theta}_k-\boldsymbol{\Theta})\longrightarrow0\text{ in }L^1.
\)
In particular, the conclusion holds if \(\boldsymbol{\Theta}_k\xrightarrow{p}\boldsymbol{\Theta}\) and, for some deterministic constant \(K<\infty\),
\(
\sup_{k\ge0}\|\boldsymbol{\Theta}_k\|\le K.
\)
\end{lem}

\begin{lem}
\label{lem:abel-oscillatory-cancellation}
Let \(\{\alpha_k\}_{k\ge0}\subset\mathbb C\) and \(\{\chi_k\}_{k\ge0}\subset\mathbb C\), and define \(\Psi_{n,k}:=\prod_{\ell=k+1}^{n}\chi_\ell\) for \(0\le k\le n\), with \(\Psi_{n,n}=1\). Suppose that
\[
C_\Psi:=\sup_{n\ge0}\sup_{0\le k\le n}|\Psi_{n,k}|<\infty,\quad \Psi_{n,k}\longrightarrow0\quad\text{for every fixed }k.
\]
Assume further that there exists \(N_0\) such that \(\chi_k\neq1\) for every \(k\ge N_0\), and define \(\beta_k:=\alpha_k/(1-\chi_k)\) for \(k\ge N_0\). If
\(
\beta_k\longrightarrow0,\ \sum_{k=N}^{\infty}|\beta_{k+1}-\beta_k|\longrightarrow0\ \text{as }N\to\infty,
\)
then
\(
\sum_{k=0}^{n}\alpha_k\Psi_{n,k}\longrightarrow0.
\)
\end{lem}

The proofs of these auxiliary results are deferred later.

\subsection{Proof of Theorem~\ref{thm:scalar-last-iterate-clt}}
\label{subsec:scalar-proof-full}

\begin{proof}[Proof of Theorem~\ref{thm:scalar-last-iterate-clt}]

We first emphasize that by Propositions~\ref{lem:finite-variation} and \ref{prop:noise-condition-equiv}, Assumptions~\ref{ass:stepsize-scalar} and \ref{ass:complex-noise} hold. Thus, all the auxiliary results in Appendix~\ref{subsec:scalar-proof-tools} hold.
The whole proof is divided into three steps.

\paragraph{Step~1: Martingale difference approximation.}
Let \(\check z_n:=z_n/\sqrt{\kappa_n}\) and \(s_n:=\sqrt{\kappa_n/\kappa_{n+1}}\). Dividing \eqref{eq:scalar-complex-recursion} by \(\sqrt{\kappa_{n+1}}\) gives
\(
\check z_{n+1}=d_n\check z_n-\sqrt{a_n}\varepsilon_{n+\frac12}+\rho_{n+1},
\)
where
\(
\rho_{n+1}={\bigl((s_n-1)d_n-s_n c_\star a_n\bigr)}\check z_n-(s_n-1)\sqrt{a_n}\varepsilon_{n+\frac12}-\mathrm{i}s_n\gamma_n\sqrt{a_n}\varepsilon_n.
\)
Iterating the normalized recursion gives
\begin{equation}
\label{eq:scalar-complex-expansion}
\check z_{n+1}=\Phi_{n,{-1}}\check z_0-\sum_{k=0}^{n}\Phi_{n,k}\sqrt{a_k}\varepsilon_{k+\frac12}+\sum_{k=0}^{n}\Phi_{n,k}\rho_{k+1}.
\end{equation}
By Lemma~\ref{lem:scalar-basic-product}, \(\Phi_{n,{-1}}\to0\), and hence \({\Phi_{n,-1}\check z_0=o_p(1)}\). Moreover, Proposition~\ref{prop:scalar-mean-square-rate} gives \(\sup_{n\ge0}\mathbb E|\check z_n|^2<\infty\), so Lemma~\ref{lem:scalar-accumulated-remainder} yields
\(
\sum_{k=0}^{n}\Phi_{n,k}\rho_{k+1}=o_p(1).
\)
Therefore, the asymptotic distribution of \(\check z_{n+1}\) is determined by the martingale sum
\(
M_n:=-\sum_{k=0}^{n}\Phi_{n,k}\sqrt{a_k}\varepsilon_{k+\frac12}.
\)

For \(0\le k\le n\), define the complex martingale increment \(Z_{n,k}:=-\sqrt{a_k}\Phi_{n,k}\varepsilon_{k+\frac12}\) and its two-dimensional real representation
\[
\boldsymbol{X}_{n,k}:=\begin{pmatrix}\operatorname{Re}Z_{n,k}\\ \operatorname{Im}Z_{n,k}\end{pmatrix}=-\sqrt{a_k}\begin{pmatrix}\operatorname{Re}(\Phi_{n,k}\varepsilon_{k+\frac12})\\ \operatorname{Im}(\Phi_{n,k}\varepsilon_{k+\frac12})\end{pmatrix}.
\]
Since \(\Phi_{n,k}\) is deterministic and \(\mathbb E[\varepsilon_{k+\frac12}\mid\mathcal F_k]=0\), we have \(\mathbb E[\boldsymbol{X}_{n,k}\mid\mathcal F_k]=\boldsymbol{0}\). More precisely, setting \(\widetilde{\boldsymbol{X}}_{n,\ell}:=\boldsymbol{X}_{n,\ell-1}\) and \(\mathcal G_{n,\ell}:=\mathcal F_\ell\) for \(1\le\ell\le n+1\), the array \(\{\widetilde{\boldsymbol{X}}_{n,\ell}\}_{\ell=1}^{n+1}\) is a martingale-difference array with respect to \(\{\mathcal G_{n,\ell}\}_{\ell=0}^{n+1}\). By construction,
\(
\begin{pmatrix}\operatorname{Re}M_n\\ \operatorname{Im}M_n\end{pmatrix}=\sum_{k=0}^{n}\boldsymbol{X}_{n,k},
\)
so it remains to verify the conditional covariance and Lindeberg conditions of Proposition~\ref{prop:multivariate-martingale-clt}.

\paragraph{Step~2: Limits of conditional variance and pseudo-variance sum.}
Recall from Assumption~\ref{ass:complex-noise} that
\[
H_k:=\mathbb E\left[|\varepsilon_{k+\frac12}|^2\mid\mathcal F_k\right],\quad J_k:=\mathbb E\left[\varepsilon_{k+\frac12}^2\mid\mathcal F_k\right],
\]
where \(H_k\xrightarrow{p}H\) and \(J_k\xrightarrow{p}J\). The accumulated conditional variance and pseudo-variance of the increments \(Z_{n,k}\) are
\begin{align*}
Q_n&:=\sum_{k=0}^{n}\mathbb E\left[Z_{n,k}\overline{Z_{n,k}}\mid\mathcal F_k\right]=\sum_{k=0}^{n}a_k|\Phi_{n,k}|^2H_k \\
P_n&:=\sum_{k=0}^{n}\mathbb E\left[Z_{n,k}^{\,2}\mid\mathcal F_k\right]=\sum_{k=0}^{n}a_k\Phi_{n,k}^{\,2}J_k.
\end{align*}
We will show that \(Q_n\xrightarrow{p}{H/[2(1-c_\star)]}\) and \(P_n\xrightarrow{p}0\).

Let \(K:=C_\varepsilon^{2/(2+\delta)}\). By conditional Jensen's inequality and Assumption~\ref{ass:complex-noise},
\[
0\le H_k\le\left(\mathbb E\left[|\varepsilon_{k+\frac12}|^{2+\delta}\mid\mathcal F_k\right]\right)^{2/(2+\delta)}\le K.
\]
Moreover, \(|J_k|\le\mathbb E[|\varepsilon_{k+\frac12}|^2\mid\mathcal F_k]=H_k\le K\). Since \(H_k\xrightarrow{p}H\) and \(J_k\xrightarrow{p}J\), uniform boundedness implies
\begin{equation}
\label{eq:scalar-second-moment-l1}
\mathbb E|H_k-H|\longrightarrow0,\quad \mathbb E|J_k-J|\longrightarrow0.
\end{equation}

\paragraph{Step~2a: 
Variance limit.}
For $Q_n$,
set \(w_{n,k}:=a_k|\Phi_{n,k}|^2\). By Lemma~\ref{lem:scalar-basic-product},
\(
\sum_{k=0}^{n}w_{n,k}\longrightarrow{\frac{1}{2(1-c_\star)}},\  \sup_{n\ge0}\sum_{k=0}^{n}w_{n,k}<\infty,
\)
and \(w_{n,k}\to0\) for every fixed \(k\). Since \(Q_n=\sum_{k=0}^{n}w_{n,k}H_k\), we write
\[
Q_n=H\sum_{k=0}^{n}w_{n,k}+\sum_{k=0}^{n}w_{n,k}(H_k-H).
\]
The first term converges to \({H/[2(1-c_\star)]}\). By Lemma~\ref{lem:weighted-l1-replacement}, applied with \(c_{n,k}=w_{n,k}\) and \(\boldsymbol{\Theta}_k=H_k\), together with \eqref{eq:scalar-second-moment-l1},
\(
\sum_{k=0}^{n}w_{n,k}(H_k-H)\longrightarrow0 \text{ in }L^1.
\)
Consequently,
\begin{equation}
\label{eq:scalar-complex-variance-limit}
Q_n=\sum_{k=0}^{n}a_k|\Phi_{n,k}|^2H_k\longrightarrow{\frac{H}{2(1-c_\star)}}\quad\text{in }L^1,
\end{equation}
and hence also in probability.

\paragraph{Step~2b: Pseudo-variance limit.}
We first establish cancellation of the deterministic oscillatory weights. Apply Lemma~\ref{lem:abel-oscillatory-cancellation} with \(\alpha_k=a_k\), \(\chi_k=d_k^2\), and \(\Psi_{n,k}=\Phi_{n,k}^2\). Indeed, \(\Psi_{n,k-1}=d_k^2\Psi_{n,k}\), and Lemma~\ref{lem:scalar-basic-product} gives
\[
\sup_{n\ge0}\sup_{0\le k\le n}|\Psi_{n,k}|=\sup_{n\ge0}\sup_{0\le k\le n}|\Phi_{n,k}|^2\le C_0,
\]
while \(\Psi_{n,k}\to0\) for every fixed \(k\).

The corresponding coefficient in Lemma~\ref{lem:abel-oscillatory-cancellation} is \(\beta_k=a_k/(1-d_k^2)=b_k\). Since
\[
1-d_k^2=2{(1-c_\star)}a_k-{(1-c_\star)^2}a_k^2+\eta_k^2-2\mathrm{i}\eta_k(1-{(1-c_\star)}a_k),
\]
we have \(|1-d_k^2|\ge\eta_k\) for all sufficiently large \(k\), and therefore \(|b_k|\le a_k/\eta_k=\gamma_k\to0\). The required tail-variation condition is precisely the one imposed in Assumption~\ref{ass:stepsize-scalar}. Hence, Lemma~\ref{lem:abel-oscillatory-cancellation} gives
\begin{equation}
\label{eq:scalar-oscillatory-weight-limit}
\sum_{k=0}^{n}a_k\Phi_{n,k}^2\longrightarrow0.
\end{equation}

We now write
\[
P_n=J\sum_{k=0}^{n}a_k\Phi_{n,k}^2+\sum_{k=0}^{n}a_k\Phi_{n,k}^2(J_k-J).
\]
The first term converges to zero by \eqref{eq:scalar-oscillatory-weight-limit}. For the second term, set \(c_{n,k}:=a_k\Phi_{n,k}^2\). Then
\[
\sup_{n\ge0}\sum_{k=0}^{n}|c_{n,k}|=\sup_{n\ge0}\sum_{k=0}^{n}a_k|\Phi_{n,k}|^2<\infty,
\]
and \(c_{n,k}\to0\) for every fixed \(k\). Hence, Lemma~\ref{lem:weighted-l1-replacement}, together with \eqref{eq:scalar-second-moment-l1}, yields
\(
\sum_{k=0}^{n}a_k\Phi_{n,k}^2(J_k-J)\longrightarrow0 \text{in }L^1.
\)
Therefore,
\begin{equation}
\label{eq:scalar-complex-pseudovariance-limit}
P_n=\sum_{k=0}^{n}a_k\Phi_{n,k}^2J_k\xrightarrow{p}0.
\end{equation}

\paragraph{Step~3: Verification of the martingale CLT.}
Applying \eqref{eq:complex-scalar-real-covariance} conditionally to each centered complex increment \(Z_{n,k}\) and summing over \(k\), we obtain
\[
\sum_{k=0}^{n}\mathbb E\left[\boldsymbol{X}_{n,k}\boldsymbol{X}_{n,k}^{\top}\mid\mathcal F_k\right]=\frac12\begin{pmatrix}Q_n+\operatorname{Re}P_n&\operatorname{Im}P_n\\ \operatorname{Im}P_n&Q_n-\operatorname{Re}P_n\end{pmatrix}.
\]
Hence, by \eqref{eq:scalar-complex-variance-limit} and \eqref{eq:scalar-complex-pseudovariance-limit},
\(
\sum_{k=0}^{n}\mathbb E\left[\boldsymbol{X}_{n,k}\boldsymbol{X}_{n,k}^{\top}\mid\mathcal F_k\right]\xrightarrow{p}{\frac{H}{4(1-c_\star)}}\boldsymbol{I}_2.
\)

It remains to verify the conditional Lindeberg condition in Proposition~\ref{prop:multivariate-martingale-clt}. Since multiplication by a complex number scales the Euclidean norm of its real representation by its modulus,
\(
\|\boldsymbol{X}_{n,k}\|^2=w_{n,k}|\varepsilon_{k+\frac12}|^2.
\)
Thus, for every \(\epsilon>0\), Assumption~\ref{ass:complex-noise} gives
\[
\sum_{k=0}^{n}\mathbb E\left[\|\boldsymbol{X}_{n,k}\|^2\mathbf 1_{\{\|\boldsymbol{X}_{n,k}\|>\epsilon\}}\mid\mathcal F_k\right]\le\frac{C_\varepsilon}{\epsilon^\delta}\sum_{k=0}^{n}w_{n,k}^{1+\delta/2}\le\frac{C_\varepsilon}{\epsilon^\delta}\left(\max_{0\le k\le n}w_{n,k}\right)^{\delta/2}\sum_{k=0}^{n}w_{n,k}.
\]
By Lemma~\ref{lem:scalar-basic-product}, \(\sum_{k=0}^{n}w_{n,k}\to{1/[2(1-c_\star)]}\) and \(\max_{0\le k\le n}w_{n,k}\to0\), so the preceding upper bound converges to zero. Therefore, the conditional Lindeberg condition holds.
Then Proposition~\ref{prop:multivariate-martingale-clt} yields
\[
\begin{pmatrix}\operatorname{Re}M_n\\ \operatorname{Im}M_n\end{pmatrix}\Rightarrow\mathcal N\left(\boldsymbol{0},{\frac{H}{4(1-c_\star)}}\boldsymbol{I}_2\right)
\iff
M_n\Rightarrow \mathcal{CN}\left(0,{\frac{H}{2(1-c_\star)}}\right).
\]

Finally, Lemma~\ref{lem:scalar-basic-product} gives \(\Phi_{n,{-1}}\check z_0\to0\), while Lemma~\ref{lem:scalar-accumulated-remainder} gives \(\sum_{k=0}^{n}\Phi_{n,k}\rho_{k+1}=o_p(1)\). Hence, Slutsky's theorem and \eqref{eq:scalar-complex-expansion} imply
\begin{equation*}
\check z_{n+1}
\Rightarrow \mathcal{CN}\left(0,{\frac{H}{2(1-c_\star)}}\right)
 \iff
 \frac{1}{\sqrt{\eta_{n+1}/\gamma_{n+1}}}\begin{pmatrix}x_{n+1}\\ y_{n+1}\end{pmatrix}\Rightarrow\mathcal N\left(\boldsymbol{0},{\frac{H}{4(1-c_\star)}}\boldsymbol{I}_2\right).
\end{equation*}

{Finally, $H=\operatorname{tr}(\boldsymbol\Sigma_\infty)$
by \eqref{eq:supp-H-real}; the real limit just proved is therefore
the conclusion of Theorem~\ref{thm:scalar-last-iterate-clt-extended}.}
\end{proof}

\subsection{Proof of Proposition \ref{prop:scalar-mean-square-rate}}

\begin{proof}[Proof of Proposition \ref{prop:scalar-mean-square-rate}]
Recall that the scalar complex recursion is \(z_{n+1}={(d_n-c_\star a_n)}z_n-\eta_n\varepsilon_{n+\frac12}-\mathrm{i}a_n\varepsilon_n\), where \(d_n=1-{(1-c_\star)}a_n+\mathrm{i}\eta_n\). Define \(\zeta_{n+1}:=\eta_n\varepsilon_{n+\frac12}+\mathrm{i}a_n\varepsilon_n\). Then \(z_{n+1}={(d_n-c_\star a_n)}z_n-\zeta_{n+1}\). Since \(z_n\) is \(\mathcal F_n\)-measurable and Assumption~\ref{ass:complex-noise} gives \(\mathbb E[\varepsilon_n\mid\mathcal F_n]=\mathbb E[\varepsilon_{n+\frac12}\mid\mathcal F_n]=0\), we have \(\mathbb E[\zeta_{n+1}\mid\mathcal F_n]=0\).

The conditional \((2+\delta)\)-moment bound implies a uniform conditional second-moment bound. Hence, for some deterministic constant \(C<\infty\),
\[
\mathbb E\left[|\zeta_{n+1}|^2\mid\mathcal F_n\right]\le2\eta_n^2\mathbb E\left[|\varepsilon_{n+\frac12}|^2\mid\mathcal F_n\right]+2a_n^2\mathbb E\left[|\varepsilon_n|^2\mid\mathcal F_n\right]\le C(\eta_n^2+a_n^2)\le C\eta_n^2
\]
for all sufficiently large \(n\), where the last inequality follows from \(a_n=\eta_n\gamma_n\) and \(\gamma_n\to0\).

Taking conditional expectations in the recursion and using the conditional centering of \(\zeta_{n+1}\), we obtain
\[
\mathbb E\left[|z_{n+1}|^2\mid\mathcal F_n\right]={|d_n-c_\star a_n|^2}|z_n|^2+\mathbb E\left[|\zeta_{n+1}|^2\mid\mathcal F_n\right].
\]
Moreover, \({|d_n-c_\star a_n|^2}=(1-a_n)^2+\eta_n^2=1-2a_n+a_n^2+\eta_n^2=1-2a_n+a_n(a_n+\kappa_n)\), because \(\eta_n^2=a_n\kappa_n\). Since \(a_n\to0\) and \(\kappa_n\to0\), there exists \(N_0\) such that \({|d_n-c_\star a_n|^2\le1-(1+c_\star)a_n}\), \(n\ge N_0\). Therefore, writing \(V_n:=\mathbb E|z_n|^2\), we have
\begin{equation}
\label{eq:scalar-mean-square-recursion}
V_{n+1}\le{(1-(1+c_\star)a_n)}V_n+C\eta_n^2,\quad n\ge N_0.
\end{equation}

We now normalize by \(\kappa_n\). Set \(W_n:=V_n/\kappa_n\) and \(r_n:=\kappa_n/\kappa_{n+1}\). {Condition~(iii) of Assumption~\ref{ass:standing-stepsizes-extended},
required by Assumption~\ref{ass:stepsize-scalar},} implies \(r_n=\left(\sqrt{\kappa_n/\kappa_{n+1}}\right)^2=1+{2c_\star a_n}+o(a_n)\). Consequently, for all sufficiently large \(n\), \({r_n(1-(1+c_\star)a_n)=1-(1-c_\star)a_n+o(a_n)\le1-\frac{1-c_\star}{2}a_n}\) and \(r_n\le2\). Dividing \eqref{eq:scalar-mean-square-recursion} by \(\kappa_{n+1}\), and using \(\eta_n^2=a_n\kappa_n\), gives
\[
W_{n+1}\le r_n{(1-(1+c_\star)a_n)}W_n+C\frac{\eta_n^2}{\kappa_{n+1}}=r_n{(1-(1+c_\star)a_n)}W_n+Ca_nr_n\le\left(1-{\frac{1-c_\star}{2}}a_n\right)W_n+C_1a_n
\]
for some \(C_1<\infty\).

{The deterministic initialization and Condition~(ii) of
Assumption~\ref{ass:complex-noise}, applied inductively to
\eqref{eq:scalar-complex-recursion}, give $\mathbb E|z_n|^2<\infty$
for every finite $n\ge0$. Since $\kappa_n=\eta_n/\gamma_n>0$,
this also gives $W_n<\infty$.}
Choose \(N\) sufficiently large that the preceding inequality
{and $0\le1-(1-c_\star)a_n/2\le1$} hold for every \(n\ge N\),
and let \(M:=\max\{W_N,\,{2C_1/(1-c_\star)}\}\). If \(W_n\le M\), then \(W_{n+1}\le\left(1-{\frac{1-c_\star}{2}}a_n\right)M+C_1a_n\le M\). An induction therefore yields \(\sup_{n\ge N}W_n<\infty\). Hence \(V_n=O(\kappa_n)\), which is equivalent to \(\mathbb E[x_n^2+y_n^2]=O(\kappa_n)\).
\end{proof}

\subsection{Proof of Lemma~\ref{lem:scalar-basic-product}}

\begin{proof}[Proof of Lemma~\ref{lem:scalar-basic-product}]
Because \(\eta_n^2/a_n=\kappa_n\to0\) and \(a_n\to0\), we have \(|d_n|^2=(1-{(1-c_\star)}a_n)^2+\eta_n^2=1-2{(1-c_\star)}a_n+o(a_n)\). Hence, for some \(N_1\), \(|d_n|^2\le1-{(1-c_\star)}a_n\le e^{-{(1-c_\star)}a_n}\) whenever \(n\ge N_1\). Set
\(
C_0:=\prod_{\ell={0}}^{N_1-1}\max\{1,e^{{(1-c_\star)}a_\ell}|d_\ell|^2\}<\infty.
\)
Then, uniformly over \({-1}\le k\le n\),
\[
|\Phi_{n,k}|^2=e^{-{(1-c_\star)}S_{n,k}}\prod_{\ell=k+1}^{n}e^{{(1-c_\star)}a_\ell}|d_\ell|^2\le C_0e^{-{(1-c_\star)}S_{n,k}},
\]
which proves \eqref{eq:product-global}. For every fixed \(k\), \(S_{n,k}\to\infty\) because \(\sum_\ell a_\ell=\infty\), and hence \eqref{eq:product-fixed-k} follows.

We next prove Part~\ref{item:product-sums}. For \(q\in\{1,2\}\), \eqref{eq:product-global} gives \(a_k|\Phi_{n,k}|^q\le Ca_ke^{-{(q/2)(1-c_\star)}S_{n,k}}\). Because \(S_{n,k-1}=a_k+S_{n,k}\), then
\(
e^{-{(q/2)(1-c_\star)}S_{n,k}}-e^{-{(q/2)(1-c_\star)}S_{n,k-1}}=e^{-{(q/2)(1-c_\star)}S_{n,k}}\bigl(1-e^{-{(q/2)(1-c_\star)}a_k}\bigr).
\)
Choose \(K\) sufficiently large that \(1-e^{-{(q/2)(1-c_\star)}a_k}\ge c_qa_k\) for every \(k\ge K\). Then, uniformly in \(n\ge K\),
\[
\sum_{k=K}^{n}a_ke^{-{(q/2)(1-c_\star)}S_{n,k}}\le C\sum_{k=K}^{n}\left(e^{-{(q/2)(1-c_\star)}S_{n,k}}-e^{-{(q/2)(1-c_\star)}S_{n,k-1}}\right)\le C.
\]
The finitely many terms with \(k<K\) are uniformly bounded by \eqref{eq:product-global}, proving \eqref{eq:product-sum-bound}.

We now prove Part~\ref{item:product-window}. For all sufficiently large \(\ell\), write \(\log|d_\ell|^2=-2{(1-c_\star)}a_\ell+\theta_\ell\), where \(|\theta_\ell|\le C(a_\ell^2+\eta_\ell^2)\). Taking \(N_0\) sufficiently large, for \(k\ge N_0\),
\(
|\Phi_{n,k}|^2=\exp\{-2{(1-c_\star)}S_{n,k}+\Delta_{n,k}\}\)with \(  \Delta_{n,k}:=\sum_{\ell=k+1}^{n}\theta_\ell.
\)
Fix \(T>0\) throughout this paragraph and abbreviate \(m_n:=m(n,T)\). The index \(m_n\) is well defined because \(S_{n,n}=0\) and \(S_{n,k}\) is nonincreasing in \(k\). Moreover, \(m_n\to\infty\): for every fixed \(M\ge N_0\), \(S_{n,M}=\sum_{\ell=M+1}^{n}a_\ell\to\infty\), so \(S_{n,M}>T\) and therefore \(m_n>M\) for all sufficiently large \(n\).

For sufficiently large \(n\), \(m_n>N_0\), and the minimality of \(m_n\) gives \(S_{n,m_n}\le T<S_{n,m_n-1}=S_{n,m_n}+a_{m_n}\). Because \(m_n\to\infty\) and \(a_{m_n}\to0\), it follows that
\begin{equation}
\label{eq:effective-time-boundary}
S_{n,m_n}\to T,\quad S_{n,m_n-1}\to T\quad\text{as }n\to\infty\text{ with \(T\) fixed}.
\end{equation}

Using \(\eta_\ell^2=a_\ell\kappa_\ell\), for \(m_n\le k\le n\) we obtain
\[
|\Delta_{n,k}|\le C\sum_{\ell=k+1}^{n}a_\ell(a_\ell+\kappa_\ell)\le CT\sup_{\ell\ge m_n}(a_\ell+\kappa_\ell).
\]
Therefore,
\begin{equation}
\label{eq:delta-window}
\sup_{m_n\le k\le n}|\Delta_{n,k}|\le CT\sup_{\ell\ge m_n}(a_\ell+\kappa_\ell)\longrightarrow0
\end{equation}
as \(n\to\infty\) with \(T\) fixed, because \(a_\ell+\kappa_\ell\to0\) and \(m_n\to\infty\). Since \(|\Phi_{n,k}|^2e^{2{(1-c_\star)}S_{n,k}}=e^{\Delta_{n,k}}\), relation \eqref{eq:delta-window}, together with \(|e^x-1|\le e^{|x|}|x|\), proves \eqref{eq:product-window}.

It remains to prove Part~\ref{item:product-limits}. Fix \(T>0\), write \(m_n=m(n,T)\), and set \(D_{n,k}:=e^{-2{(1-c_\star)}S_{n,k}}-e^{-2{(1-c_\star)}S_{n,k-1}}\) and \(r_k:=(1-e^{-2{(1-c_\star)}a_k})/{(2(1-c_\star)a_k)}\). Because \(S_{n,k-1}=a_k+S_{n,k}\),
\(
D_{n,k}=2{(1-c_\star)}a_kr_ke^{-2{(1-c_\star)}S_{n,k}},\ r_k\to1,
\)
thus we have
\[
\left|\sum_{k=m_n}^{n}a_ke^{-2{(1-c_\star)}S_{n,k}}-{\frac{1}{2(1-c_\star)}}\sum_{k=m_n}^{n}D_{n,k}\right|\le{\frac{1}{2(1-c_\star)}}\sup_{k\ge m_n}\left|\frac1{r_k}-1\right|\sum_{k=m_n}^{n}D_{n,k}.
\]
The supremum on the right tends to zero because \(m_n\to\infty\), and the remaining sum telescopes as
\[
\sum_{k=m_n}^{n}D_{n,k}=e^{-2{(1-c_\star)}S_{n,n}}-e^{-2{(1-c_\star)}S_{n,m_n-1}}=1-e^{-2{(1-c_\star)}S_{n,m_n-1}}\le1.
\]
Combining this identity with \eqref{eq:effective-time-boundary} yields
\begin{equation}
\label{eq:exponential-window-limit}
\sum_{k=m(n,T)}^{n}a_ke^{-2{(1-c_\star)}S_{n,k}}\longrightarrow{\frac{1-e^{-2(1-c_\star)T}}{2(1-c_\star)}}\quad\text{as }n\to\infty\text{ with \(T\) fixed}.
\end{equation}

Define \(\delta_{n,T}:=\sup_{m(n,T)\le k\le n}\left||\Phi_{n,k}|^2e^{2{(1-c_\star)}S_{n,k}}-1\right|\). By \eqref{eq:product-window}, \(\delta_{n,T}\to0\) for every fixed \(T\). Hence,
\[
\left|\sum_{k=m_n}^{n}a_k|\Phi_{n,k}|^2-\sum_{k=m_n}^{n}a_ke^{-2{(1-c_\star)}S_{n,k}}\right|\le\delta_{n,T}\sum_{k=m_n}^{n}a_ke^{-2{(1-c_\star)}S_{n,k}}\longrightarrow0.
\]
Combining this with \eqref{eq:exponential-window-limit} gives
\begin{equation}
\label{eq:product-window-weight}
\sum_{k=m(n,T)}^{n}a_k|\Phi_{n,k}|^2\longrightarrow{\frac{1-e^{-2(1-c_\star)T}}{2(1-c_\star)}}\quad\text{as }n\to\infty\text{ with \(T\) fixed}.
\end{equation}

We next control the indices before the effective-time window. Choose \(K\) sufficiently large that \(1-e^{-{(1-c_\star)}a_k}\ge{c_0}a_k\) for every \(k\ge K\), {where \(c_0>0\) is a fixed constant}. By \eqref{eq:product-fixed-k}, for each fixed \(K\), \(\sum_{k=0}^{K-1}a_k|\Phi_{n,k}|^2\to0\). For \(K\le k<m_n\), \eqref{eq:product-global} and \(S_{n,k-1}=a_k+S_{n,k}\) give
\[
\begin{aligned}
\sum_{k=K}^{m_n-1}a_k|\Phi_{n,k}|^2
&\le C_0\sum_{k=K}^{m_n-1}a_ke^{-{(1-c_\star)}S_{n,k}}\\
&\le C\sum_{k=K}^{m_n-1}\left(e^{-{(1-c_\star)}S_{n,k}}-e^{-{(1-c_\star)}S_{n,k-1}}\right)
\le Ce^{-{(1-c_\star)}S_{n,m_n-1}}\le Ce^{-{(1-c_\star)}T}.
\end{aligned}
\]
Therefore, for every fixed \(T>0\),
\begin{equation}
\label{eq:product-early-weight}
\limsup_{n\to\infty}\sum_{k=0}^{m(n,T)-1}a_k|\Phi_{n,k}|^2\le Ce^{-{(1-c_\star)}T}.
\end{equation}

Combining \eqref{eq:product-window-weight} and \eqref{eq:product-early-weight}, for every fixed \(T>0\),
\[
{\frac{1-e^{-2(1-c_\star)T}}{2(1-c_\star)}}\le\liminf_{n\to\infty}\sum_{k=0}^{n}a_k|\Phi_{n,k}|^2\le\limsup_{n\to\infty}\sum_{k=0}^{n}a_k|\Phi_{n,k}|^2\le{\frac{1-e^{-2(1-c_\star)T}}{2(1-c_\star)}}+Ce^{-{(1-c_\star)}T}.
\]
Letting \(T\to\infty\) after taking the limits in \(n\) proves \eqref{eq:product-total-weight}.

Finally, fix \(N\ge1\). By \eqref{eq:product-fixed-k}, \(\max_{0\le k<N}a_k|\Phi_{n,k}|^2\to0\). For the remaining indices, \eqref{eq:product-global} gives \(\sup_{N\le k\le n}a_k|\Phi_{n,k}|^2\le C_0\sup_{k\ge N}a_k\). Thus,
\[
\limsup_{n\to\infty}\max_{0\le k\le n}a_k|\Phi_{n,k}|^2\le C_0\sup_{k\ge N}a_k.
\]
Letting \(N\to\infty\) and using \(a_k\to0\) proves \eqref{eq:product-max-weight}.
\end{proof}

\subsection{Proof of Lemma~\ref{lem:scalar-accumulated-remainder}}

\begin{proof}[Proof of Lemma~\ref{lem:scalar-accumulated-remainder}]
Let \(\vartheta_k:=s_k-1\). By {Conditions~(i) and~(iii) of
Assumption~\ref{ass:standing-stepsizes-extended}, required by
Assumption~\ref{ass:stepsize-scalar},} \(\vartheta_k={c_\star a_k+o(a_k)}\) and \(s_k\to1\).
{Define the drift-error coefficient
\(\tau_k:=(s_k-1)d_k-s_kc_\star a_k\). By
\eqref{eq:scalar-complex-recursion},
\(d_k=1-(1-c_\star)a_k+\mathrm{i}\eta_k\). Conditions~(i) and~(iii)
of Assumption~\ref{ass:standing-stepsizes-extended} give
\(\eta_k\to0\) and \(\vartheta_k=O(a_k)\) as $k\to\infty$. Hence,}
\[
{\tau_k=(s_k-1-c_\star a_k)+(s_k-1)(-a_k+\mathrm{i}\eta_k)=o(a_k).}
\]
{This estimate uses the normalization error
$s_k-1-c_\star a_k=o(a_k)$ from \eqref{eq:extended-normalization};
it does not require bounded variation of this error.} Decompose
\begin{align*}
\sum_{k=0}^{n}\Phi_{n,k}\rho_{k+1}=R_{n,1}+R_{n,2}+R_{n,3}, \text{ where }
R_{n,1}:=\sum_{k=0}^{n}\Phi_{n,k}{\tau_k}\check z_k,\\
R_{n,2}:=-\sum_{k=0}^{n}\Phi_{n,k}\vartheta_k\sqrt{a_k}\varepsilon_{k+\frac12},\quad R_{n,3}:=-\mathrm{i}\sum_{k=0}^{n}\Phi_{n,k}s_k\gamma_k\sqrt{a_k}\varepsilon_k.
\end{align*}
We control these three terms using Lemma~\ref{lem:scalar-basic-product}.

\paragraph{Control of \(R_{n,1}\).}
For \(N\ge1\), define \(r_N:=\sup_{k\ge N}|{\tau_k}/a_k|\), so that \(r_N\to0\). Split \(R_{n,1}\) at \(N\). By Lemma~\ref{lem:scalar-basic-product}\ref{item:product-global} and the \(L^2\)-boundedness of \(\check z_k\)
{assumed in Lemma~\ref{lem:scalar-accumulated-remainder}}, the finite part satisfies
\(
\mathbb E\left|\sum_{k=0}^{N-1}\Phi_{n,k}{\tau_k}\check z_k\right|\longrightarrow0.
\)
{By the bound $\sup_{k\ge0}\mathbb E|\check z_k|^2<\infty$
assumed in Lemma~\ref{lem:scalar-accumulated-remainder},} Lemma~\ref{lem:scalar-basic-product}\ref{item:product-sums} gives
\[
\mathbb E\left|\sum_{k=N}^{n}\Phi_{n,k}{\tau_k\check z_k}\right|\le Cr_N\sum_{k=N}^{n}a_k|\Phi_{n,k}|\le Cr_NB_1.
\]
Therefore, \(\limsup_{n\to\infty}\mathbb E|R_{n,1}|\le Cr_NB_1\). Letting \(N\to\infty\) yields \(R_{n,1}\to0\) in \(L^1\), and hence \(R_{n,1}=o_p(1)\).

\paragraph{Control of \(R_{n,2}\).}
For \(N\ge1\), define \(v_N:=\sup_{k\ge N}|\vartheta_k|\), so that \(v_N\to0\). By martingale orthogonality and the uniform conditional second-moment bound
{from Conditions~(i) and~(ii) of Assumption~\ref{ass:complex-noise}},
\[
\mathbb E\left|\sum_{k=0}^{N-1}\Phi_{n,k}\vartheta_k\sqrt{a_k}\varepsilon_{k+\frac12}\right|^2\le C\sum_{k=0}^{N-1}a_k|\Phi_{n,k}|^2|\vartheta_k|^2\longrightarrow0,
\]
where the convergence follows from Lemma~\ref{lem:scalar-basic-product}\ref{item:product-global}. For the tail, Lemma~\ref{lem:scalar-basic-product}\ref{item:product-sums} gives
\[
\mathbb E\left|\sum_{k=N}^{n}\Phi_{n,k}\vartheta_k\sqrt{a_k}\varepsilon_{k+\frac12}\right|^2\le Cv_N^2\sum_{k=N}^{n}a_k|\Phi_{n,k}|^2\le Cv_N^2B_2.
\]
Letting first \(n\to\infty\) and then \(N\to\infty\) yields \(R_{n,2}\to0\) in \(L^2\), and hence \(R_{n,2}=o_p(1)\).

\paragraph{Control of \(R_{n,3}\).}
For \(N\ge1\), define \(g_N:=\sup_{k\ge N}s_k^2\gamma_k^2\). Since \(s_k\to1\) and \(\gamma_k\to0\), we have \(g_N\to0\). By martingale orthogonality and the uniform conditional second-moment bound
{from Conditions~(i) and~(ii) of Assumption~\ref{ass:complex-noise}},
\[
\mathbb E\left|\sum_{k=0}^{N-1}\Phi_{n,k}s_k\gamma_k\sqrt{a_k}\varepsilon_k\right|^2\le C\sum_{k=0}^{N-1}a_k|\Phi_{n,k}|^2s_k^2\gamma_k^2\longrightarrow0,
\]
where the convergence again follows from Lemma~\ref{lem:scalar-basic-product}\ref{item:product-global}. For the tail, Lemma~\ref{lem:scalar-basic-product}\ref{item:product-sums} gives
\[
\mathbb E\left|\sum_{k=N}^{n}\Phi_{n,k}s_k\gamma_k\sqrt{a_k}\varepsilon_k\right|^2\le Cg_N\sum_{k=N}^{n}a_k|\Phi_{n,k}|^2\le Cg_NB_2.
\]
Letting first \(n\to\infty\) and then \(N\to\infty\) yields \(R_{n,3}\to0\) in \(L^2\), and hence \(R_{n,3}=o_p(1)\).

Combining the three estimates gives
\[
\sum_{k=0}^{n}\Phi_{n,k}\rho_{k+1}=R_{n,1}+R_{n,2}+R_{n,3}=o_p(1),
\]
which proves the result.
\end{proof}

\subsection{Proof of Lemma~\ref{lem:weighted-l1-replacement}}

\begin{proof}[Proof of Lemma~\ref{lem:weighted-l1-replacement}]
Fix \(N\ge1\). For every \(n\ge N\),
\[
\mathbb E\left\|\sum_{k=0}^{n}c_{n,k}(\boldsymbol{\Theta}_k-\boldsymbol{\Theta})\right\|\le\sum_{k=0}^{N-1}|c_{n,k}|\mathbb E\|\boldsymbol{\Theta}_k-\boldsymbol{\Theta}\|+\sup_{k\ge N}\mathbb E\|\boldsymbol{\Theta}_k-\boldsymbol{\Theta}\|\sum_{k=N}^{n}|c_{n,k}|.
\]
For fixed \(N\), the first term converges to zero because \(c_{n,k}\to0\) for every fixed \(k\). Therefore,
\[
\limsup_{n\to\infty}\mathbb E\left\|\sum_{k=0}^{n}c_{n,k}(\boldsymbol{\Theta}_k-\boldsymbol{\Theta})\right\|\le B_c\sup_{k\ge N}\mathbb E\|\boldsymbol{\Theta}_k-\boldsymbol{\Theta}\|.
\]
Letting \(N\to\infty\) proves the first assertion.

For the final assertion, convergence in probability yields a subsequence converging to \(\boldsymbol{\Theta}\) almost surely. Since \(\|\boldsymbol{\Theta}_k\|\le K\) almost surely, it follows that \(\|\boldsymbol{\Theta}\|\le K\) almost surely. Hence \(\|\boldsymbol{\Theta}_k-\boldsymbol{\Theta}\|\le2K\) almost surely, and bounded convergence in probability implies
\(
\mathbb E\|\boldsymbol{\Theta}_k-\boldsymbol{\Theta}\|\longrightarrow0.
\)
The first assertion now applies.
\end{proof}

\subsection{Proof of Lemma~\ref{lem:abel-oscillatory-cancellation}}

\begin{proof}[Proof of Lemma~\ref{lem:abel-oscillatory-cancellation}]
For every \(k\ge {\max\{N_0,1\}}\), we have \(\Psi_{n,k}-\Psi_{n,k-1}=(1-\chi_k)\Psi_{n,k}\), and hence \(\alpha_k\Psi_{n,k}=\beta_k(\Psi_{n,k}-\Psi_{n,k-1})\). Fix \(m\ge {\max\{N_0,1\}}\). Summation by parts gives
\[
\sum_{k=m}^{n}\alpha_k\Psi_{n,k}=\beta_n\Psi_{n,n}-\beta_m\Psi_{n,m-1}+\sum_{k=m}^{n-1}(\beta_k-\beta_{k+1})\Psi_{n,k}.
\]
Since \(\Psi_{n,n}=1\) and \(|\Psi_{n,k}|\le C_\Psi\),
\[
\left|\sum_{k=m}^{n}\alpha_k\Psi_{n,k}\right|\le|\beta_n|+C_\Psi|\beta_m|+C_\Psi\sum_{k=m}^{n-1}|\beta_{k+1}-\beta_k|.
\]
Letting \(n\to\infty\) yields
\[
\limsup_{n\to\infty}\left|\sum_{k=m}^{n}\alpha_k\Psi_{n,k}\right|\le C_\Psi|\beta_m|+C_\Psi\sum_{k=m}^{\infty}|\beta_{k+1}-\beta_k|.
\]
Moreover, for every fixed \(m\), \(\sum_{k=0}^{m-1}\alpha_k\Psi_{n,k}\to0\) because \(\Psi_{n,k}\to0\) for every fixed \(k\). Therefore,
\[
\limsup_{n\to\infty}\left|\sum_{k=0}^{n}\alpha_k\Psi_{n,k}\right|\le C_\Psi|\beta_m|+C_\Psi\sum_{k=m}^{\infty}|\beta_{k+1}-\beta_k|.
\]
Letting \(m\to\infty\) proves the result.
\end{proof}

\section{Proof for the Invertible and General Cases}
\label{app:bilinear-proof}

In this section, we first state several auxiliary results, and then give the proof of Theorem~\ref{thm:invertible-bilinear-last-iterate-clt} and Corollary~\ref{cor:general-bilinear-positive-singular-last-iterate-clt}, followed by the proofs of these auxiliary results.

\subsection{Additional Auxiliary Results}
\label{subsec:bilinear-proof-tools}

To prove Theorem~\ref{thm:invertible-bilinear-last-iterate-clt}, we need the auxiliary results in Appendix~\ref{subsec:scalar-proof-tools}, together with the following two results. Proposition~\ref{prop:general-bilinear-mean-square-rate} and Lemma~\ref{lem:general-bilinear-accumulated-remainder} extend Proposition~\ref{prop:scalar-mean-square-rate} and Lemma~\ref{lem:scalar-accumulated-remainder}, respectively, to the multidimensional setting. They establish the mean-square rate and the negligibility of the accumulated remainder in the martingale-difference approximation.

\begin{prop}[Mean-squared rate for the invertible bilinear case]
\label{prop:general-bilinear-mean-square-rate}
Under the conditions of Theorem~\ref{thm:invertible-bilinear-last-iterate-clt}, we have
\(
\mathbb E\bigl[\|\boldsymbol{x}_n\|^2+\|\boldsymbol{y}_n\|^2\bigr]=O(\kappa_n){\quad(n\to\infty)}.
\)
Equivalently, for \(\boldsymbol{z}_n:=\boldsymbol{P}^{\top}\boldsymbol{x}_n+\mathrm{i}\boldsymbol{Q}^{\top}\boldsymbol{y}_n\), we have \(\mathbb E\|\boldsymbol{z}_n\|^2=O(\kappa_n)\).
\end{prop}

{For $\boldsymbol D_\ell$ and $d_{j,\ell}$ in
\eqref{eq:general-bilinear-complex-recursion}, define, for $n\ge0$,
$-1\le i\le n$, and $1\le j\le d$,
\begin{equation}
\label{eq:bilinear-transition-products}
\Phi_{j,n,i}:=\prod_{\ell=i+1}^{n}d_{j,\ell},\qquad
\boldsymbol\Phi_{n,i}:=\operatorname{diag}(\Phi_{1,n,i},\ldots,\Phi_{d,n,i})
=\prod_{\ell=i+1}^{n}\boldsymbol D_\ell.
\end{equation}
Empty products give $\Phi_{j,n,n}=1$ and
$\boldsymbol\Phi_{n,n}=\boldsymbol I_d$. In particular,
$\Phi_{j,n,-1}=\prod_{\ell=0}^{n}d_{j,\ell}$.}

\begin{lem}[Negligibility of the accumulated remainder]
\label{lem:general-bilinear-accumulated-remainder}
Let
\(
\check{\boldsymbol{z}}_{n+1}=\boldsymbol{D}_n\check{\boldsymbol{z}}_n-\sqrt{a_n}\boldsymbol{\varepsilon}_{n+\frac12}+\boldsymbol{\rho}_{n+1},
\)
where \(\boldsymbol{D}_n:=\operatorname{diag}(d_{1,n},\ldots,d_{d,n})\), \(d_{j,n}:=1-(\sigma_j^2{{}-c_\star})a_n+\mathrm{i}\sigma_j\eta_n\), and
\[
\boldsymbol{\rho}_{n+1}:=\bigl((s_n-1)\boldsymbol{D}_n{{}-s_n c_\star a_n\boldsymbol I_d}\bigr)\check{\boldsymbol{z}}_n-(s_n-1)\sqrt{a_n}\boldsymbol{\varepsilon}_{n+\frac12}-\mathrm{i}s_n\gamma_n\sqrt{a_n}\boldsymbol{\Lambda}\boldsymbol{\varepsilon}_n,\quad s_n:=\sqrt{\frac{\kappa_n}{\kappa_{n+1}}}.
\]
Suppose that {Assumptions~\ref{ass:standing-stepsizes-extended} and \ref{ass:complex-noise} hold, with $\sigma_j^2>c_\star$ for every $j$.} If \(\sup_{n\ge0}\mathbb E\|\check{\boldsymbol{z}}_n\|^2<\infty\), then,
{with $\boldsymbol\Phi_{n,i}$ defined in \eqref{eq:bilinear-transition-products},}
\(
\sum_{i=0}^{n}\boldsymbol{\Phi}_{n,i}\boldsymbol{\rho}_{i+1}\xrightarrow{p}\boldsymbol{0}
{\quad(n\to\infty)}.
\)
\end{lem}
Similar to Lemma~\ref{lem:scalar-accumulated-remainder}, the condition \(\sup_{n\ge0}\mathbb E\|\check{\boldsymbol{z}}_n\|^2<\infty\) is ensured by Proposition~\ref{prop:general-bilinear-mean-square-rate}.

\subsection{Proof of Theorem~\ref{thm:invertible-bilinear-last-iterate-clt}}

\begin{proof}[Proof of Theorem~\ref{thm:invertible-bilinear-last-iterate-clt}]
We first emphasize that by Propositions~\ref{lem:finite-variation} and \ref{prop:noise-condition-equiv}, Assumptions~{\ref{ass:oscillatory-step-regularity}} and \ref{ass:complex-noise} hold. 
Thus, {the auxiliary results in Appendix~\ref{subsec:bilinear-proof-tools} apply; the scalar results in Appendix~\ref{subsec:scalar-proof-tools} will be applied with the componentwise rescaling in \eqref{eq:bilinear-componentwise-rescaling}.}
The whole proof is divided into three steps.

\paragraph{Step~1: Martingale difference approximation.}
Define \(\check{\boldsymbol{z}}_n:=\boldsymbol{z}_n/\sqrt{\kappa_n}\) and \(s_n:=\sqrt{\kappa_n/\kappa_{n+1}}\). Dividing \eqref{eq:general-bilinear-complex-recursion} by \(\sqrt{\kappa_{n+1}}\) gives
\(
\check{\boldsymbol{z}}_{n+1}=s_n(\boldsymbol{D}_n{{}-c_\star a_n\boldsymbol I_d})\check{\boldsymbol{z}}_n-s_n\sqrt{a_n}\boldsymbol{\varepsilon}_{n+\frac12}-\mathrm{i}s_n\gamma_n\sqrt{a_n}\boldsymbol{\Lambda}\boldsymbol{\varepsilon}_n.
\)
Equivalently,
\begin{equation}
\label{eq:general-bilinear-normalized-recursion}
\check{\boldsymbol{z}}_{n+1}=\boldsymbol{D}_n\check{\boldsymbol{z}}_n-\sqrt{a_n}\boldsymbol{\varepsilon}_{n+\frac12}+\boldsymbol{\rho}_{n+1},
\end{equation}
where
\(
\boldsymbol{\rho}_{n+1}:=\bigl((s_n-1)\boldsymbol{D}_n{{}-s_n c_\star a_n\boldsymbol I_d}\bigr)\check{\boldsymbol{z}}_n-(s_n-1)\sqrt{a_n}\boldsymbol{\varepsilon}_{n+\frac12}-\mathrm{i}s_n\gamma_n\sqrt{a_n}\boldsymbol{\Lambda}\boldsymbol{\varepsilon}_n.
\)
{Using the transition matrices in \eqref{eq:bilinear-transition-products},}
iterating \eqref{eq:general-bilinear-normalized-recursion} gives
\begin{equation}
\label{eq:general-bilinear-complex-expansion}
\check{\boldsymbol{z}}_{n+1}=\boldsymbol{\Phi}_{n,-1}\check{\boldsymbol{z}}_0-\sum_{i=0}^{n}\boldsymbol{\Phi}_{n,i}\sqrt{a_i}\boldsymbol{\varepsilon}_{i+\frac12}+\sum_{i=0}^{n}\boldsymbol{\Phi}_{n,i}\boldsymbol{\rho}_{i+1}.
\end{equation}
{Proposition~\ref{prop:general-bilinear-mean-square-rate} gives
$\sup_{n\ge0}\mathbb E\|\check{\boldsymbol z}_n\|^2<\infty$.}
By Lemma~\ref{lem:general-bilinear-accumulated-remainder}, we have
\begin{equation}
\label{eq:general-bilinear-remainder-negligibility}
\sum_{i=0}^{n}\boldsymbol{\Phi}_{n,i}\boldsymbol{\rho}_{i+1}\xrightarrow{p}\boldsymbol{0}.
\end{equation}
Fix \(j\in\{1,\ldots,d\}\), and define
\begin{equation}
\label{eq:bilinear-componentwise-rescaling}
\widetilde a_n^{(j)}:=\sigma_j^2a_n,\  \widetilde\eta_n^{(j)}:=\sigma_j\eta_n,\  \widetilde\gamma_n^{(j)}:=\sigma_j\gamma_n{,\quad \widetilde c_{\star,j}:=c_\star/\sigma_j^2<1}.
\end{equation}
Then \(\widetilde a_n^{(j)}=\widetilde\eta_n^{(j)}\widetilde\gamma_n^{(j)}\), \(\widetilde\eta_n^{(j)}/\widetilde\gamma_n^{(j)}=\kappa_n\), and \(d_{j,n}=1-{(1-\widetilde c_{\star,j})}\widetilde a_n^{(j)}+\mathrm{i}\widetilde\eta_n^{(j)}\). Moreover,
\[
\widetilde\gamma_n^{(j)}\to0,\quad \frac{\widetilde\eta_n^{(j)}}{\widetilde\gamma_n^{(j)}}=\kappa_n\to0,\quad \sum_{n=0}^{\infty}\widetilde a_n^{(j)}=\sigma_j^2\sum_{n=0}^{\infty}a_n=\infty.
\]
The rescaled step sizes also satisfy {Assumption~\ref{ass:standing-stepsizes-extended} with $c_\star$ replaced by $\widetilde c_{\star,j}$, because \eqref{eq:extended-normalization} gives
$s_n=1+\widetilde c_{\star,j}\widetilde a_n^{(j)}+o(\widetilde a_n^{(j)})$
as $n\to\infty$, while Conditions~(i), (ii), and~(iv) are preserved
under the constant rescaling in \eqref{eq:bilinear-componentwise-rescaling}.}
By Proposition~\ref{lem:finite-variation}, they also satisfy Assumption~\ref{ass:stepsize-scalar} {with this same coefficient $\widetilde c_{\star,j}$.}
Hence, Lemma~\ref{lem:scalar-basic-product} gives \(\Phi_{j,n,i}\to0\) for every fixed \(i\). In particular, \(\Phi_{j,n,-1}=d_{j,0}\Phi_{j,n,0}\to0\), and then
\(
\boldsymbol{\Phi}_{n,-1}\check{\boldsymbol{{z}}}_0\longrightarrow\boldsymbol{0}
\). 
Therefore, the asymptotic distribution of \(\check {\boldsymbol{z}}_{n+1}\) is determined by the complex martingale term in \eqref{eq:general-bilinear-complex-expansion}, denoted by
\(
\boldsymbol{M}_n:=-\sum_{i=0}^{n}\boldsymbol{\Phi}_{n,i}\sqrt{a_i}\boldsymbol{\varepsilon}_{i+\frac12}.
\)
For \(0\le i\le n\), define
\[
\boldsymbol{Z}_{n,i}:=-\sqrt{a_i}\boldsymbol{\Phi}_{n,i}\boldsymbol{\varepsilon}_{i+\frac12}\in\mathbb C^d,\quad \boldsymbol{X}_{n,i}:=\begin{pmatrix}\operatorname{Re}\boldsymbol{Z}_{n,i}\\ \operatorname{Im}\boldsymbol{Z}_{n,i}\end{pmatrix}\in\mathbb R^{2d}.
\]
Then \(\mathbb E[\boldsymbol{X}_{n,i}\mid\mathcal F_i]=\boldsymbol{0}\) and
\(
\begin{pmatrix}\operatorname{Re}\boldsymbol{M}_n\\ \operatorname{Im}\boldsymbol{M}_n\end{pmatrix}=\sum_{i=0}^{n}\boldsymbol{X}_{n,i}.
\)
As in the scalar case, it remains to verify the conditional covariance and Lindeberg conditions of Proposition~\ref{prop:multivariate-martingale-clt}.

Moreover, Lemma~\ref{lem:scalar-basic-product} {applied with $(\widetilde a_n^{(j)},\widetilde\eta_n^{(j)},\widetilde c_{\star,j})$
from \eqref{eq:bilinear-componentwise-rescaling}} also yields several upper bounds about \(\Phi_{j,n,i}\), which will be used in subsequent proof.
We present them here.
First, there exists a constant \(C_j<\infty\) such that
\begin{equation}
\label{eq:general-bilinear-transition-bound}
|\Phi_{j,n,i}|^2\le C_j\exp\{-(\sigma_j^2{{}-c_\star})S_{n,i}\},\quad 0\le i\le n.
\end{equation}
Since there are finitely many singular components, we have \(C_\Phi:=\max_{1\le j\le d}C_j<\infty\). 
Meanwhile, for every fixed \(T>0\),
\begin{equation}
\label{eq:general-bilinear-radial-transition-weight-limit}
\sup_{\substack{0\le i\le n\\ S_{n,i}\le T}}\left||\Phi_{j,n,i}|^2e^{2(\sigma_j^2{{}-c_\star})S_{n,i}}-1\right|\longrightarrow0,
\quad \sum_{i=0}^{n}a_i|\Phi_{j,n,i}|^2\longrightarrow\frac{1}{2(\sigma_j^2{{}-c_\star})}.
\end{equation}
The limit \eqref{eq:general-bilinear-radial-transition-weight-limit} implies
\(
B_j:=\sup_{n\ge0}\sum_{i=0}^{n}a_i|\Phi_{j,n,i}|^2<\infty.
\)
Define \(B_\Phi:=\max_{1\le j\le d}B_j<\infty\). For every \(j,k\in\{1,\ldots,d\}\), the Cauchy--Schwarz inequality gives
\begin{equation}
\label{eq:general-bilinear-mix-modulus-bound}
\sum_{i=0}^{n}a_i|\Phi_{j,n,i}\Phi_{k,n,i}|\le\left(\sum_{i=0}^{n}a_i|\Phi_{j,n,i}|^2\right)^{1/2}\left(\sum_{i=0}^{n}a_i|\Phi_{k,n,i}|^2\right)^{1/2}\le B_\Phi.
\end{equation}

\paragraph{Step~2: Limits of conditional covariance and pseudo-covariance sum.}
\leavevmode{For every $i\ge0$ and $1\le j,k\le d$, conditional Jensen's
inequality and Condition~(ii) of Assumption~\ref{ass:complex-noise} give
\[
\max\bigl\{|(\boldsymbol H_i)_{jk}|,|(\boldsymbol J_i)_{jk}|\bigr\}
\le \mathbb E[\|\boldsymbol\varepsilon_{i+\frac12}\|^2\mid\mathcal F_i]
\le \left(\mathbb E[\|\boldsymbol\varepsilon_{i+\frac12}\|^{2+\delta}
\mid\mathcal F_i]\right)^{2/(2+\delta)}
\le C_\varepsilon^{2/(2+\delta)}.
\]
Condition~(iii) of Assumption~\ref{ass:complex-noise} gives
$(\boldsymbol H_i)_{jk}\xrightarrow{p}H_{jk}$ and
$(\boldsymbol J_i)_{jk}\xrightarrow{p}J_{jk}$ as $i\to\infty$.
The deterministic limits satisfy the same bound. Uniform boundedness
and convergence in probability therefore imply
\begin{equation}
\label{eq:bilinear-second-moment-l1}
\mathbb E\bigl|(\boldsymbol H_i)_{jk}-H_{jk}\bigr|
+\mathbb E\bigl|(\boldsymbol J_i)_{jk}-J_{jk}\bigr|
\longrightarrow0,\qquad i\to\infty.
\end{equation}
This verifies the $L^1$ convergence required by
Lemma~\ref{lem:weighted-l1-replacement} for both covariance calculations.}
Define the accumulated conditional covariance and pseudo-covariance matrices by
\begin{align*}
\boldsymbol{\mathcal Q}_n:&=\sum_{i=0}^{n}\mathbb E[\boldsymbol{Z}_{n,i}\boldsymbol{Z}_{n,i}^{\mathsf H}\mid\mathcal F_i]=\sum_{i=0}^{n}a_i\boldsymbol{\Phi}_{n,i}\boldsymbol{H}_i\boldsymbol{\Phi}_{n,i}^{\mathsf H},\\
\boldsymbol{\mathcal P}_n&:=\sum_{i=0}^{n}\mathbb E[\boldsymbol{Z}_{n,i}\boldsymbol{Z}_{n,i}^{\top}\mid\mathcal F_i]=\sum_{i=0}^{n}a_i\boldsymbol{\Phi}_{n,i}\boldsymbol{J}_i\boldsymbol{\Phi}_{n,i}^{\top}.
\end{align*}
For \(j,k\in\{1,\ldots,d\}\), their entries are
\[
(\boldsymbol{\mathcal Q}_n)_{jk}=\sum_{i=0}^{n}a_i\Phi_{j,n,i}\overline{\Phi_{k,n,i}}(\boldsymbol{H}_i)_{jk},\quad (\boldsymbol{\mathcal P}_n)_{jk}=\sum_{i=0}^{n}a_i\Phi_{j,n,i}\Phi_{k,n,i}(\boldsymbol{J}_i)_{jk}.
\]
Thus, the covariance calculation is governed by products \(\Phi_{j,n,i}\overline{\Phi_{k,n,i}}\), whereas the pseudo-covariance calculation is governed by products \(\Phi_{j,n,i}\Phi_{k,n,i}\).

\paragraph{Step~2a:  
Covariance limit.}
Fix \(j,k\in\{1,\ldots,d\}\), and define
\(
q_{jk,n,i}^{-}:=\Phi_{j,n,i}\overline{\Phi_{k,n,i}},\  w_{jk,n,i}^{-}:=a_iq_{jk,n,i}^{-}.
\)
Then
\[
(\boldsymbol{\mathcal Q}_n)_{jk}=(\boldsymbol{H})_{jk}\sum_{i=0}^{n}w_{jk,n,i}^{-}+\sum_{i=0}^{n}w_{jk,n,i}^{-}\bigl((\boldsymbol{H}_i)_{jk}-(\boldsymbol{H})_{jk}\bigr).
\]
The bound in \eqref{eq:general-bilinear-mix-modulus-bound} gives
\(
\sup_{n\ge0}\sum_{i=0}^{n}|w_{jk,n,i}^{-}|=\sup_{n\ge0}\sum_{i=0}^{n}a_i|\Phi_{j,n,i}\Phi_{k,n,i}|<\infty.
\)
Moreover, \(w_{jk,n,i}^{-}\to0\) for every fixed \(i\).
{Together with \eqref{eq:bilinear-second-moment-l1},}
Lemma~\ref{lem:weighted-l1-replacement}, applied with \(\Theta_i=(\boldsymbol{H}_i)_{jk}\), \(\Theta=(\boldsymbol{H})_{jk}\), and \(c_{n,i}=w_{jk,n,i}^{-}\), gives
\begin{equation}
\label{eq:general-bilinear-covariance-replacement}
\sum_{i=0}^{n}w_{jk,n,i}^{-}\bigl((\boldsymbol{H}_i)_{jk}-(\boldsymbol{H})_{jk}\bigr)\longrightarrow0\quad\text{in }L^1.
\end{equation}

It remains to calculate \(W_{jk,n}^{-}:=\sum_{i=0}^{n}w_{jk,n,i}^{-}\). If \(\sigma_j=\sigma_k=\sigma\), then \(d_{j,n}=d_{k,n}\) and \(q_{jk,n,i}^{-}=|\Phi_{j,n,i}|^2\). Therefore, by \eqref{eq:general-bilinear-radial-transition-weight-limit},
\begin{equation}
\label{eq:general-bilinear-equal-frequency-weight-limit}
W_{jk,n}^{-}\longrightarrow\frac{1}{2(\sigma^2{{}-c_\star})}=\frac{1}{\sigma_j^2+\sigma_k^2{{}-2c_\star}}.
\end{equation}

Suppose now that \(\sigma_j\ne\sigma_k\). Since \(q_{jk,n,i-1}^{-}=d_{j,i}\overline{d_{k,i}}q_{jk,n,i}^{-}\), we aim to apply Lemma~\ref{lem:abel-oscillatory-cancellation} with \(\alpha_i=a_i\), \(\chi_i=d_{j,i}\overline{d_{k,i}}\), and \(\Psi_{n,i}=q_{jk,n,i}^{-}\). 
From the definition of \(d_{j,i}\) in \eqref{eq:general-bilinear-complex-recursion} and Assumption~{\ref{ass:standing-stepsizes-extended}}, we have
\(
\sup_{n\ge0}\sup_{0\le i\le n}|q_{jk,n,i}^{-}|<\infty,
\)
and \(q_{jk,n,i}^{-}\to0\) for every fixed \(i\). 
For
\(
b_{jk,i}^{-}:=\frac{a_i}{1-d_{j,i}\overline{d_{k,i}}},
\)
a direct calculation gives
\[
1-d_{j,i}\overline{d_{k,i}}=a_i(\sigma_j^2+\sigma_k^2{{}-2c_\star})-a_i^2(\sigma_j^2{{}-c_\star})(\sigma_k^2{{}-c_\star})-\eta_i^2\sigma_j\sigma_k-\mathrm{i}\eta_i(\sigma_j-\sigma_k)\bigl(1+a_i(\sigma_j\sigma_k{{}+c_\star})\bigr).
\]
Since \(\sigma_j\ne\sigma_k\), there exist \(c_{jk}^{-}>0\) and \(N_{jk}^{-}\) such that
\(
|1-d_{j,i}\overline{d_{k,i}}|\ge c_{jk}^{-}\eta_i,\  i\ge N_{jk}^{-}.
\)
Consequently, \(|b_{jk,i}^{-}|\le\gamma_i/c_{jk}^{-}\to0\). Assumption~\ref{ass:oscillatory-step-regularity} also gives
\(
\sum_{i=N}^{\infty}|b_{jk,i+1}^{-}-b_{jk,i}^{-}|\longrightarrow0 \text{ as }N\to\infty.
\)
Thus, the conditions of Lemma~\ref{lem:abel-oscillatory-cancellation}  are satisfied.
Lemma~\ref{lem:abel-oscillatory-cancellation} therefore yields
\begin{equation}
\label{eq:general-bilinear-distinct-frequency-weight-limit}
W_{jk,n}^{-}=\sum_{i=0}^{n}a_i\Phi_{j,n,i}\overline{\Phi_{k,n,i}}\longrightarrow0.
\end{equation}

Combining \eqref{eq:general-bilinear-covariance-replacement}, \eqref{eq:general-bilinear-equal-frequency-weight-limit}, and \eqref{eq:general-bilinear-distinct-frequency-weight-limit}, we obtain
\begin{equation}
\label{eq:general-bilinear-complex-covariance-limit}
\boldsymbol{\mathcal Q}_n\longrightarrow\mathcal R_{\boldsymbol{\Lambda}{,c_\star}}(\boldsymbol{H})\quad\text{in }L^1.
\end{equation}
In particular, \(\boldsymbol{\mathcal Q}_n\xrightarrow{p}\mathcal R_{\boldsymbol{\Lambda}{,c_\star}}(\boldsymbol{H})\). {Write $\boldsymbol C:=\mathcal R_{\boldsymbol\Lambda,c_\star}(\boldsymbol H)$, so $C_{jk}=\mathbf1_{\{\sigma_j=\sigma_k\}}H_{jk}/(\sigma_j^2+\sigma_k^2-2c_\star)$
by \eqref{eq:extended-covariance-operator}.} For each distinct singular value \(\lambda>0\), define \(\mathcal I_\lambda:=\{j\in\{1,\ldots,d\}:\sigma_j=\lambda\}\). Then \(\mathcal R_{\boldsymbol{\Lambda}{,c_\star}}(\boldsymbol{H})\) is block diagonal with respect to the partition formed by the classes \(\{\mathcal I_\lambda\}\).

\paragraph{Step~2b: Pseudo-covariance limit.}
Fix \(j,k\in\{1,\ldots,d\}\), and define \(q_{jk,n,i}^{+}:=\Phi_{j,n,i}\Phi_{k,n,i}\). Since \(q_{jk,n,i-1}^{+}=d_{j,i}d_{k,i}q_{jk,n,i}^{+}\), we aim to apply Lemma~\ref{lem:abel-oscillatory-cancellation} with \(\alpha_i=a_i\), \(\chi_i=d_{j,i}d_{k,i}\), and \(\Psi_{n,i}=q_{jk,n,i}^{+}\). 
The definition of \(d_{j,i}\) in \eqref{eq:general-bilinear-complex-recursion} and Assumption~{\ref{ass:standing-stepsizes-extended}}
give
\(
\sup_{n\ge0}\sup_{0\le i\le n}|q_{jk,n,i}^{+}|<\infty,
\)
and \(q_{jk,n,i}^{+}\to0\) for every fixed \(i\). Define
\(
b_{jk,i}^{+}:=\frac{a_i}{1-d_{j,i}d_{k,i}}.
\)
A direct calculation gives
\[
1-d_{j,i}d_{k,i}=a_i(\sigma_j^2+\sigma_k^2{{}-2c_\star})-a_i^2(\sigma_j^2{{}-c_\star})(\sigma_k^2{{}-c_\star})+\eta_i^2\sigma_j\sigma_k-\mathrm{i}\eta_i(\sigma_j+\sigma_k)\bigl(1-a_i(\sigma_j\sigma_k{{}-c_\star})\bigr).
\]
Since \(\sigma_j+\sigma_k>0\), there exist \(c_{jk}^{+}>0\) and \(N_{jk}^{+}\) such that
\(
|1-d_{j,i}d_{k,i}|\ge c_{jk}^{+}\eta_i,\  i\ge N_{jk}^{+}.
\)
Consequently, \(|b_{jk,i}^{+}|\le\gamma_i/c_{jk}^{+}\to0\). Together with the corresponding tail-variation condition in Assumption~\ref{ass:oscillatory-step-regularity}, Lemma~\ref{lem:abel-oscillatory-cancellation} yields
\begin{equation}
\label{eq:general-bilinear-sum-frequency-weight-limit}
\sum_{i=0}^{n}a_i\Phi_{j,n,i}\Phi_{k,n,i}\longrightarrow0.
\end{equation}

For the \((j,k)\)-entry of the pseudo-covariance matrix, write
\[
(\boldsymbol{\mathcal P}_n)_{jk}=(\boldsymbol{J})_{jk}\sum_{i=0}^{n}a_iq_{jk,n,i}^{+}+\sum_{i=0}^{n}a_iq_{jk,n,i}^{+}\bigl((\boldsymbol{J}_i)_{jk}-(\boldsymbol{J})_{jk}\bigr).
\]
The first term converges to zero by \eqref{eq:general-bilinear-sum-frequency-weight-limit}. For the second term, set \(c_{n,i}:=a_iq_{jk,n,i}^{+}\). The bound in \eqref{eq:general-bilinear-mix-modulus-bound} gives
\(
\sup_{n\ge0}\sum_{i=0}^{n}|c_{n,i}|=\sup_{n\ge0}\sum_{i=0}^{n}a_i|\Phi_{j,n,i}\Phi_{k,n,i}|<\infty,
\)
and \(c_{n,i}\to0\) for every fixed \(i\).
{Together with \eqref{eq:bilinear-second-moment-l1},}
Lemma~\ref{lem:weighted-l1-replacement}, applied with \(\Theta_i=(\boldsymbol{J}_i)_{jk}\) and \(\Theta=(\boldsymbol{J})_{jk}\), gives
\(
\sum_{i=0}^{n}a_iq_{jk,n,i}^{+}\bigl((\boldsymbol{J}_i)_{jk}-(\boldsymbol{J})_{jk}\bigr)\longrightarrow0\ \text{in }L^1.
\)
Thus \((\boldsymbol{\mathcal P}_n)_{jk}\to0\) in \(L^1\). Since \(d\) is fixed, entrywise \(L^1\) convergence implies
\begin{equation}
\label{eq:general-bilinear-pseudocovariance-limit}
\boldsymbol{\mathcal P}_n\longrightarrow\boldsymbol{0}\quad\text{in }L^1,
\end{equation}
and hence also in probability.

\paragraph{Step~3: Verification of the martingale CLT.}
Combining \eqref{eq:complex-vector-real-covariance}, \eqref{eq:general-bilinear-complex-covariance-limit} and \eqref{eq:general-bilinear-pseudocovariance-limit}, the conditional covariance matrix of the real martingale array satisfies
\begin{equation}
\label{eq:general-bilinear-real-covariance-limit}
\sum_{i=0}^{n}\mathbb E[\boldsymbol{X}_{n,i}\boldsymbol{X}_{n,i}^{\top}\mid\mathcal F_i]\xrightarrow{p}\boldsymbol{\Omega}_{\boldsymbol{C}}:=\frac12\begin{pmatrix}\operatorname{Re}\boldsymbol{C}&-\operatorname{Im}\boldsymbol{C}\\ \operatorname{Im}\boldsymbol{C}&\operatorname{Re}\boldsymbol{C}\end{pmatrix}.
\end{equation}
It remains to verify the conditional Lindeberg condition in Proposition~\ref{prop:multivariate-martingale-clt}. For \(0\le i\le n\), define \(w_{n,i}:=a_i\|\boldsymbol{\Phi}_{n,i}\|_{\mathrm{op}}^2\). Since \(\boldsymbol{\Phi}_{n,i}\) is diagonal,
\(
\|\boldsymbol{\Phi}_{n,i}\|_{\mathrm{op}}=\max_{1\le j\le d}|\Phi_{j,n,i}|,
\)
and therefore
\(
\sum_{i=0}^{n}w_{n,i}\le\sum_{j=1}^{d}\sum_{i=0}^{n}a_i|\Phi_{j,n,i}|^2.
\)
By \eqref{eq:general-bilinear-radial-transition-weight-limit},
\( \sup_{n\ge0}\sum_{i=0}^{n}w_{n,i}<\infty\).
Moreover,
\begin{equation}
\label{eq:general-bilinear-lindeberg-max-weight}
\max_{0\le i\le n}w_{n,i}\longrightarrow0.
\end{equation}
Indeed, for every fixed \(N\), the finitely many terms with \(i<N\) converge to zero because \(\boldsymbol{\Phi}_{n,i}\to\boldsymbol{0}\) for every fixed \(i\). For \(i\ge N\), \eqref{eq:general-bilinear-transition-bound} gives \(w_{n,i}\le C_\Phi a_i\). Hence
\(
\limsup_{n\to\infty}\max_{0\le i\le n}w_{n,i}\le C_\Phi\sup_{i\ge N}a_i,
\)
and letting \(N\to\infty\) proves \eqref{eq:general-bilinear-lindeberg-max-weight}.

Since
\(
\|\boldsymbol{X}_{n,i}\|=\|\boldsymbol{Z}_{n,i}\|\le\sqrt{w_{n,i}}\|\boldsymbol{\varepsilon}_{i+\frac12}\|,
\)
the conditional \((2+\delta)\)-moment bound in
{Condition~(ii) of} Assumption~\ref{ass:complex-noise} yields,
for every \(\epsilon>0\),
\[
\sum_{i=0}^{n}\mathbb E\left[\|\boldsymbol{X}_{n,i}\|^2\mathbf 1_{\{\|\boldsymbol{X}_{n,i}\|>\epsilon\}}\mid\mathcal F_i\right]\le\frac{{C_\varepsilon}}{\epsilon^\delta}\left(\max_{0\le i\le n}w_{n,i}\right)^{\delta/2}\sum_{i=0}^{n}w_{n,i}\longrightarrow0.
\]
Thus, the conditional Lindeberg condition holds.
Together with \eqref{eq:general-bilinear-real-covariance-limit}, this verifies the conditions of Proposition~\ref{prop:multivariate-martingale-clt}. Therefore,
\[
\begin{pmatrix}\operatorname{Re}\boldsymbol{M}_n\\ \operatorname{Im}\boldsymbol{M}_n\end{pmatrix}\Rightarrow\mathcal N(\boldsymbol{0},\boldsymbol{\Omega}_{\boldsymbol{C}}),
\quad
\boldsymbol \Omega_C
:=
\frac12
\begin{pmatrix}
\operatorname{Re} \bigl(\mathcal R_{\boldsymbol{\Lambda}{,c_\star}}(\boldsymbol{H})\bigr) & -\operatorname{Im} \bigl(\mathcal R_{\boldsymbol{\Lambda}{,c_\star}}(\boldsymbol{H})\bigr) \\
\operatorname{Im} \bigl(\mathcal R_{\boldsymbol{\Lambda}{,c_\star}}(\boldsymbol{H})\bigr) & \operatorname{Re} \bigl(\mathcal R_{\boldsymbol{\Lambda}{,c_\star}}(\boldsymbol{H})\bigr)
\end{pmatrix}.
\]
Equivalently, \(\boldsymbol{M}_n\Rightarrow\boldsymbol{U}\), where \(\boldsymbol{U}\in\mathbb C^d\) is a centered proper complex Gaussian vector satisfying
\(
\mathbb E[\boldsymbol{U}\boldsymbol{U}^{\mathsf H}]=\mathcal R_{\boldsymbol{\Lambda}{,c_\star}}(\boldsymbol{H}),\  \mathbb E[\boldsymbol{U}\boldsymbol{U}^{\top}]=\boldsymbol{0},
\)
with  \(\mathcal R_{\boldsymbol{\Lambda}{,c_\star}} \) defined in {\eqref{eq:extended-covariance-operator}} and \(\boldsymbol H\)  defined in \eqref{eq:supp-H-real}. 
The initial term in \eqref{eq:general-bilinear-complex-expansion} converges to zero, and the accumulated remainder converges to zero in probability by \eqref{eq:general-bilinear-remainder-negligibility}. Slutsky's theorem therefore gives
\begin{equation}
\label{eq:general-bilinear-complex-clt}
\frac{\boldsymbol{P}^{\top}\boldsymbol{x}_n+\mathrm{i}\boldsymbol{Q}^{\top}\boldsymbol{y}_n}{\sqrt{\eta_n/\gamma_n}}\Rightarrow\boldsymbol{U}.
\end{equation}
Writing \(\boldsymbol{U}=\boldsymbol{U}^{R}+\mathrm{i}\boldsymbol{U}^{I}\), relation \eqref{eq:general-bilinear-complex-clt} is equivalent to
\[
\frac{1}{\sqrt{\eta_n/\gamma_n}}\begin{pmatrix}\boldsymbol{P}^{\top}\boldsymbol{x}_n\\ \boldsymbol{Q}^{\top}\boldsymbol{y}_n\end{pmatrix}\Rightarrow\begin{pmatrix}\boldsymbol{U}^{R}\\ \boldsymbol{U}^{I}\end{pmatrix}\sim\mathcal N(\boldsymbol{0},\boldsymbol{\Omega}_{\boldsymbol{C}}).
\]
Returning to the original iterate yields
\begin{equation*}
\frac{1}{\sqrt{\eta_n/\gamma_n}}\begin{pmatrix}\boldsymbol{x}_n\\ \boldsymbol{y}_n\end{pmatrix}\Rightarrow\mathcal N(\boldsymbol{0},\boldsymbol{\Sigma}_z),
\quad
\boldsymbol{\Sigma}_z:=\begin{pmatrix}\boldsymbol{P}&\boldsymbol{0}\\ \boldsymbol{0}&\boldsymbol{Q}\end{pmatrix}\boldsymbol{\Omega}_{\boldsymbol{C}}\begin{pmatrix}\boldsymbol{P}^{\top}&\boldsymbol{0}\\ \boldsymbol{0}&\boldsymbol{Q}^{\top}\end{pmatrix}.
\end{equation*}
{Substituting $\boldsymbol H$ from \eqref{eq:supp-H-real} into $\boldsymbol\Omega_{\boldsymbol C}$ in
\eqref{eq:general-bilinear-real-covariance-limit} gives $\boldsymbol\Omega_{\infty,d}^{(c_\star)}$ in \eqref{eq:extended-real-covariance}. Thus the real conclusion also proves Theorem~\ref{thm:invertible-bilinear-last-iterate-clt-extended}; setting $c_\star=0$ recovers Theorem~\ref{thm:invertible-bilinear-last-iterate-clt-main}.}

\end{proof}

\subsection{Proof of Corollary~\ref{cor:general-bilinear-positive-singular-last-iterate-clt}}
\label{subsec:supp-active-corollary}

\begin{proof}[Proof of Corollary~\ref{cor:general-bilinear-positive-singular-last-iterate-clt}]
    For a rectangular or rank-deficient \(\boldsymbol B\) of rank \(r\), apply the
proof of Theorem~\ref{thm:invertible-bilinear-last-iterate-clt} to the recursion in \eqref{eq:general-bilinear-positive-singular-complex-recursion}, 
we obtain
\[
\frac{\boldsymbol z_n^{(r)}}{\sqrt{\kappa_n}}
\Rightarrow
\mathcal{CN}(\boldsymbol 0,\mathcal R_{\boldsymbol \Lambda_r{,c_\star}}(\boldsymbol H^{(r)})).
\]
Taking the real and imaginary parts {using
\eqref{eq:proper-complex-vector-real-covariance}} gives the real version. {In particular, substituting the projected covariance $\boldsymbol H^{(r)}$ from \eqref{eq:supp-projected-HJ} gives the covariance $\boldsymbol\Omega_{\infty,r}^{(c_\star)}$ in \eqref{eq:extended-real-covariance}. Multiplication by $\boldsymbol S_r=\operatorname{diag}(\boldsymbol P_r,\boldsymbol Q_r)$
from \eqref{eq:extended-projected-coordinates} yields the projected limit for the original iterate in Corollary~\ref{cor:general-bilinear-positive-singular-last-iterate-clt-extended}.}
\end{proof}

\subsection{Proof of Proposition~\ref{prop:general-bilinear-mean-square-rate}}

\begin{proof}[Proof of Proposition~\ref{prop:general-bilinear-mean-square-rate}]
Recall the complex recursion
\(
\boldsymbol{z}_{n+1}=(\boldsymbol{D}_n{{}-c_\star a_n\boldsymbol I_d})\boldsymbol{z}_n-\eta_n\boldsymbol{\varepsilon}_{n+\frac12}-\mathrm{i}a_n\boldsymbol{\Lambda}\boldsymbol{\varepsilon}_n,
\)
where \(\boldsymbol{D}_n:=\operatorname{diag}(d_{1,n},\ldots,d_{d,n})\) and \(d_{j,n}:=1-(\sigma_j^2{{}-c_\star})a_n+\mathrm{i}\sigma_j\eta_n\). Define \(\boldsymbol{\zeta}_{n+1}:=\eta_n\boldsymbol{\varepsilon}_{n+\frac12}+\mathrm{i}a_n\boldsymbol{\Lambda}\boldsymbol{\varepsilon}_n\). Then \(\boldsymbol{z}_{n+1}=(\boldsymbol{D}_n{{}-c_\star a_n\boldsymbol I_d})\boldsymbol{z}_n-\boldsymbol{\zeta}_{n+1}\). Because \(\boldsymbol{z}_n\) is \(\mathcal F_n\)-measurable and Assumption~\ref{ass:complex-noise} gives \(\mathbb E[\boldsymbol{\varepsilon}_n\mid\mathcal F_n]=\mathbb E[\boldsymbol{\varepsilon}_{n+\frac12}\mid\mathcal F_n]=\boldsymbol{0}\), we have \(\mathbb E[\boldsymbol{\zeta}_{n+1}\mid\mathcal F_n]=\boldsymbol{0}\).

The conditional \((2+\delta)\)-moment bounds imply uniform conditional second-moment bounds. Therefore, for some deterministic constant \(C<\infty\),
\[
\mathbb E\left[\|\boldsymbol{\zeta}_{n+1}\|^2\mid\mathcal F_n\right]\le2\eta_n^2\mathbb E\left[\|\boldsymbol{\varepsilon}_{n+\frac12}\|^2\mid\mathcal F_n\right]+2a_n^2\|\boldsymbol{\Lambda}\|_{\mathrm{op}}^2\mathbb E\left[\|\boldsymbol{\varepsilon}_n\|^2\mid\mathcal F_n\right]\le C(\eta_n^2+a_n^2)\le C\eta_n^2
\]
for all sufficiently large \(n\), because \(a_n^2=\eta_n^2\gamma_n^2\) and \(\gamma_n\to0\).

Taking conditional expectations and using the conditional centering of \(\boldsymbol{\zeta}_{n+1}\), we obtain
\[
\mathbb E\left[\|\boldsymbol{z}_{n+1}\|^2\mid\mathcal F_n\right]=\|(\boldsymbol{D}_n{{}-c_\star a_n\boldsymbol I_d})\boldsymbol{z}_n\|^2+\mathbb E\left[\|\boldsymbol{\zeta}_{n+1}\|^2\mid\mathcal F_n\right].
\]

Let \(\sigma_{\min}:=\min_{1\le j\le d}\sigma_j>0\) {and $h_{\min}:=\sigma_{\min}^2-c_\star>0$,
where positivity follows from the condition $\min_j\sigma_j^2>c_\star$
in Theorem~\ref{thm:invertible-bilinear-last-iterate-clt}}. For every \(j\),
\[
|d_{j,n}{{}-c_\star a_n}|^2=(1-\sigma_j^2a_n)^2+\sigma_j^2\eta_n^2=1-2\sigma_j^2a_n+\sigma_j^4a_n^2+\sigma_j^2a_n\kappa_n=1-\sigma_j^2a_n(2-\sigma_j^2a_n-\kappa_n),
\]
where we used \(\eta_n^2=a_n\kappa_n\). Because \(a_n\to0\), \(\kappa_n\to0\), and there are finitely many singular values, for all sufficiently large \(n\),
\(
{|d_{j,n}-c_\star a_n|^2\le1-(\sigma_{\min}^2+c_\star)a_n.}
\)
{Indeed, $2\sigma_j^2-(\sigma_{\min}^2+c_\star)\ge h_{\min}>0$, whereas $\sigma_j^4a_n+\sigma_j^2\kappa_n\to0$ as $n\to\infty$
uniformly over the finitely many $j$, by Condition~(i) of
Assumption~\ref{ass:standing-stepsizes-extended} and \eqref{eq:supp-akappa}.} Consequently, \({\|\boldsymbol{D}_n-c_\star a_n\boldsymbol I_d\|_{\mathrm{op}}^2\le1-(\sigma_{\min}^2+c_\star)a_n}\).

Writing \(V_n:=\mathbb E\|\boldsymbol{z}_n\|^2\), we obtain, for all sufficiently large \(n\),
\begin{equation}
\label{eq:general-bilinear-mean-square-recursion}
V_{n+1}\le\bigl(1-(\sigma_{\min}^2{{}+c_\star})a_n\bigr)V_n+C\eta_n^2.
\end{equation}

Define \(W_n:=V_n/\kappa_n\) and \(r_n:=\kappa_n/\kappa_{n+1}\). {Condition~(iii) of Assumption~\ref{ass:standing-stepsizes-extended},
equivalently \eqref{eq:extended-normalization},} gives \(r_n=(\sqrt{\kappa_n/\kappa_{n+1}})^2=1+{2c_\star a_n+}o(a_n)\) {as $n\to\infty$}. Dividing \eqref{eq:general-bilinear-mean-square-recursion} by \(\kappa_{n+1}\) and using \(\eta_n^2=a_n\kappa_n\), we obtain
\(
W_{n+1}\le r_n\bigl(1-(\sigma_{\min}^2{{}+c_\star})a_n\bigr)W_n+Ca_nr_n.
\)
Hence, for all sufficiently large \(n\),
\(
W_{n+1}\le\left(1-\frac{{h_{\min}}}{2}a_n\right)W_n+C_1a_n
\)
for some \(C_1<\infty\).

{The deterministic initialization and Condition~(ii) in
Assumption~\ref{ass:standing-noise}, applied to the recursion
\eqref{eq:general-bilinear-complex-recursion}, imply $W_N<\infty$
for each finite $N$.} Choose \(N\) such that the preceding inequality
{and $0\le1-h_{\min}a_n/2\le1$} hold for every \(n\ge N\),
and set \(M:=\max\{W_N,2C_1/{h_{\min}}\}\). Whenever \(W_n\le M\),
\[
W_{n+1}\le\left(1-\frac{{h_{\min}}}{2}a_n\right)M+C_1a_n\le M.
\]
Induction gives \(\sup_{n\ge N}W_n<\infty\), and therefore \(V_n=O(\kappa_n)\).

Finally, because \(\boldsymbol{P}\) and \(\boldsymbol{Q}\) are orthogonal,
\(
\|\boldsymbol{z}_n\|^2=\|\boldsymbol{P}^{\top}\boldsymbol{x}_n\|^2+\|\boldsymbol{Q}^{\top}\boldsymbol{y}_n\|^2=\|\boldsymbol{x}_n\|^2+\|\boldsymbol{y}_n\|^2.
\)
The claimed mean-square rate follows.
\end{proof}

\subsection{Proof of Lemma~\ref{lem:general-bilinear-accumulated-remainder}}

\begin{proof}[Proof of Lemma~\ref{lem:general-bilinear-accumulated-remainder}]
Fix \(j\in\{1,\ldots,d\}\), and define
\(
\widetilde a_n^{(j)}:=\sigma_j^2a_n,\  \widetilde\eta_n^{(j)}:=\sigma_j\eta_n,\  \widetilde\gamma_n^{(j)}:=\sigma_j\gamma_n{,\quad \widetilde c_{\star,j}:=c_\star/\sigma_j^2<1}.
\)
Then \(\widetilde a_n^{(j)}=\widetilde\eta_n^{(j)}\widetilde\gamma_n^{(j)}\), \(\widetilde\eta_n^{(j)}/\widetilde\gamma_n^{(j)}=\kappa_n\), and \(d_{j,n}=1-{(1-\widetilde c_{\star,j})}\widetilde a_n^{(j)}+\mathrm{i}\widetilde\eta_n^{(j)}\). Also define
\(
\widetilde\varepsilon_{j,n}:=\frac{(\boldsymbol{\varepsilon}_n)_j}{\sigma_j},\  \widetilde\varepsilon_{j,n+\frac12}:=\frac{(\boldsymbol{\varepsilon}_{n+\frac12})_j}{\sigma_j}.
\)
The \(j\)-th component of the normalized recursion can then be written as
\begin{align*}
\check z_{j,n+1}&=d_{j,n}\check z_{j,n}-\sqrt{\widetilde a_n^{(j)}}\,\widetilde\varepsilon_{j,n+\frac12}+\rho_{j,n+1},\\
\text{where}\quad \rho_{j,n+1}&=\bigl((s_n-1)d_{j,n}{{}-s_n\widetilde c_{\star,j}\widetilde a_n^{(j)}}\bigr)\check z_{j,n}-(s_n-1)\sqrt{\widetilde a_n^{(j)}}\,\widetilde\varepsilon_{j,n+\frac12}-\mathrm{i}s_n\widetilde\gamma_n^{(j)}\sqrt{\widetilde a_n^{(j)}}\,\widetilde\varepsilon_{j,n}.
\end{align*}
Thus, each component has the scalar form considered in Lemma~\ref{lem:scalar-accumulated-remainder} {with coefficient $\widetilde c_{\star,j}$ from
\eqref{eq:bilinear-componentwise-rescaling}; indeed
$\widetilde c_{\star,j}\widetilde a_n^{(j)}=c_\star a_n$.}

The rescaled step sizes \( \widetilde\eta_n^{(j)}\) and \( \  \widetilde \gamma_n^{(j)} \)
satisfy Assumption~{\ref{ass:standing-stepsizes-extended} with $c_\star$ replaced by $\widetilde c_{\star,j}$}.
Then by Proposition~\ref{lem:finite-variation}, they also satisfy Assumption~\ref{ass:stepsize-scalar} {with coefficient $\widetilde c_{\star,j}$}.
The rescaled noises \(
\widetilde\varepsilon_{j,n}\) and \(\  \widetilde\varepsilon_{j,n+\frac12}
\)
{satisfy Conditions~(i)--(iii) of Assumption~\ref{ass:complex-noise}: Condition~(i) gives zero
conditional means; Condition~(ii) gives conditional $(2+\delta)$-moment
bounds multiplied by $\sigma_j^{-(2+\delta)}$; and Condition~(iii)
gives conditional covariance and pseudo-covariance limits
$H_{jj}/\sigma_j^2$ and $J_{jj}/\sigma_j^2$, respectively, in probability
as $n\to\infty$. }
{The corrected drift coefficient is negligible at the contraction scale:
\[
(s_n-1)d_{j,n}-s_n c_\star a_n
=(s_n-1-c_\star a_n)d_{j,n}+c_\star a_n(d_{j,n}-s_n)
=o(a_n)\qquad(n\to\infty),
\]
because $s_n-1-c_\star a_n=o(a_n)$ by \eqref{eq:extended-normalization},
and $d_{j,n}-s_n\to0$ by \eqref{eq:general-bilinear-complex-recursion}
and Conditions~(i) and~(iii) of Assumption~\ref{ass:standing-stepsizes-extended},
as $n\to\infty$. No total-variation assumption on this $o(a_n)$ remainder is used in Lemma~\ref{lem:scalar-accumulated-remainder}.}
Moreover,
\(
\sup_{n\ge0}\mathbb E|\check z_{j,n}|^2\le\sup_{n\ge0}\mathbb E\|\check{\boldsymbol{z}}_n\|^2<\infty.
\)
Then we can apply
Lemma~\ref{lem:scalar-accumulated-remainder} to \(\check z_{j,n+1}\) and obtain
\(
\sum_{i=0}^{n}\Phi_{j,n,i}\rho_{j,i+1}\xrightarrow{p}0
\)
for every \(j\). 

Since \(d\) is fixed, componentwise convergence in probability implies
\(
\sum_{i=0}^{n}\boldsymbol{\Phi}_{n,i}\boldsymbol{\rho}_{i+1}\xrightarrow{p}\boldsymbol{0}.
\)
\end{proof}

\section{Additional Numerical Experiments}
\label{app:additional-experiments}

In this section, we provide more numerical experiments to demonstrate
our last-iterate CLTs.
{Numerical values are rounded for presentation. All step-size choices
below correspond to \(c_\star=0\) in
Assumption~\ref{ass:standing-stepsizes-extended}; see
Remark~\ref{rem:polynomial-stepsizes-main}.}
{In Appendices~\ref{subsec:scalar-nongaussian-experiment}
and~\ref{subsec:nongaussian-bilinear-pathwise}, we simulate independent
DSEG trajectories under non-Gaussian noise
(Figures~\ref{fig:supp-scalar-clt}
and~\ref{fig:supp-nongaussian-bilinear-pathwise}, respectively).
For the Gaussian covariance experiments in
Appendices~\ref{subsec:invertible-covariance-experiments}
and~\ref{subsec:general-matrix-experiments}, we recursively compute
the finite-time moments and draw independent terminal samples from the
resulting Gaussian distribution. Figures~\ref{fig:supp-complete-covariance},
\ref{fig:supp-covariance-d8}, and~\ref{fig:supp-general-projected-covariance}
compare the empirical covariances of the normalized last iterates with
their theoretical limits.}
{In Appendix~\ref{subsec:small-singular-value-gaps}, we use the
covariance recursion to examine the effect of small singular value gaps.
Appendix~\ref{subsec:affine-bilinear-confidence-intervals} illustrates how to
construct confidence intervals in an affine bilinear problem with known
\(\boldsymbol B\).}

{Noise samples are independent across iterations and between the
extrapolation and update steps. Empirical covariances and
pseudo-covariances computed across independent terminal samples use
sample centering and divisor \(R-1\), where \(R\) is the sample size.
The within-trajectory noise covariance estimator used for confidence
intervals is defined separately in \eqref{eq:affine-ci-noise-covariance}. In
Appendices~\ref{subsec:scalar-nongaussian-experiment}--\ref{subsec:general-matrix-experiments},
we use \(\eta_t=c_\eta(t+100)^{-1/2}\) and
\(\gamma_t=c_\gamma(t+100)^{-1/4}\).}

\subsection{Scalar Gaussian Limit under Non-Gaussian Noise}
\label{subsec:scalar-nongaussian-experiment}
We first test both Gaussianity and isotropization in the setting of
Theorem~\ref{thm:scalar-last-iterate-clt-main}. We take \(B=1\),
\(x_0=1\), \(y_0=0\), and anisotropic Rademacher oracle noise
\(\boldsymbol{\xi}=(\sqrt{2}R_1,R_2)^\top\), where \(R_1\) and \(R_2\)
are independent Rademacher variables; i.e., each variable takes the values
\(1\) and \(-1\) with probability \(1/2\). Thus the oracle noise is
non-Gaussian and its two coordinates have unequal variances. {We use \((c_\eta,c_\gamma)\approx(0.499,1.17)\) and simulate
\(20{,}000\) independent DSEG trajectories up to \(n=10^5\).}

Here \(\Sigma_{\infty,xx}=2\) and
\(\Sigma_{\infty,yy}=1\). Hence
\eqref{eq:scalar-main-real-clt} predicts the isotropic covariance
\((2+1)\boldsymbol I_2/4=0.75\boldsymbol I_2\), even though the oracle
noise is anisotropic. {The normalized empirical covariance is
\(\begin{pmatrix}0.764&0.0125\\0.0125&0.767\end{pmatrix}\).
Let \((\widehat x_m,\widehat y_m)^\top
:=(x_n^{(m)},y_n^{(m)})^\top/\sqrt{\eta_n/\gamma_n}\) denote the
normalized last iterate from trajectory \(m\). The standardized
projection onto the diagonal direction is
\(T_m:=(\widehat x_m+\widehat y_m)/\sqrt{2(0.75)}\).
With \(\widehat F_R\) denoting the empirical distribution function of
\(\{T_m\}_{m=1}^R\) and \(\Phi\) the standard normal distribution
function, the Kolmogorov--Smirnov (KS) distance is
\(\sup_{t\in\mathbb R}|\widehat F_R(t)-\Phi(t)|=0.0080\).
The scatter and QQ plots in Figure~\ref{fig:supp-scalar-clt}(a)--(b)
support the Gaussian conclusion. The marginal
variances approach \(0.75\), and the small variance difference and
cross-covariance at later iterations in Figure~\ref{fig:supp-scalar-clt}(c)
illustrate the properness conclusion in
Theorem~\ref{thm:scalar-last-iterate-clt}.}

\IfFileExists{Figures/01_scalar_q25.pdf}{
\begin{figure}[!htb]
\centering
\includegraphics[width=0.90\linewidth]{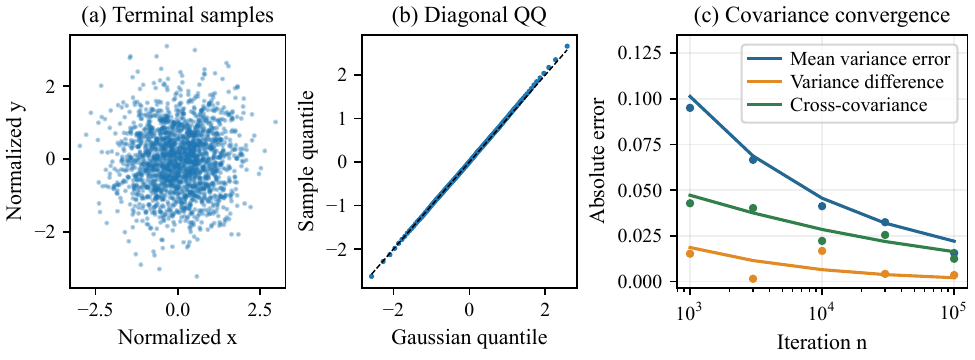}
\caption{{Scalar last-iterate diagnostics under anisotropic
Rademacher noise. (a) Normalized last-iterate samples at \(n=10^5\).
(b) QQ plot of the standardized diagonal projection.
(c) Absolute difference between the mean marginal variance and \(0.75\),
absolute difference of the marginal variances, and absolute
cross-covariance. Lines are exact moments computed from the scalar
case of \eqref{eq:numerical-moment-recursions}, and markers are
estimates from the simulated trajectories.} 
}
\label{fig:supp-scalar-clt}
\end{figure}
}{}
\FloatBarrier

\subsection{Bilinear Gaussian Limit under Correlated Non-Gaussian Noise}
\label{subsec:nongaussian-bilinear-pathwise}

This experiment checks two predictions of
Theorem~\ref{thm:invertible-bilinear-last-iterate-clt-main}: the
normalized last iterate is asymptotically Gaussian, and only the
covariance between components with the same singular value remains in
the limit. We set \(\boldsymbol B=\operatorname{diag}(2,2,4)\), so the
first two components have the repeated singular value \(2\), while the
third component has singular value \(4\).
{We take \(\boldsymbol P=\boldsymbol Q=\boldsymbol I_3\) in
\eqref{eq:general-bilinear-svd}, so the transformed and original iterates
coincide.}

For \(j\in\{1,2,3\}\), we generate the complex oracle noise by
\begin{equation}
\label{eq:nongaussian-bilinear-noise}
\varepsilon_j
=
\frac{1}{\sqrt{2}}
\left[
\sqrt{\rho}\,R_0+\sqrt{1-\rho}\,R_j
+
\mathrm{i}
\left(
\sqrt{\rho}\,S_0+\sqrt{1-\rho}\,S_j
\right)
\right],
\end{equation}
where \(\rho=0.4\), and
\(R_0,R_1,R_2,R_3,S_0,S_1,S_2,S_3\) are independent Rademacher random
variables, taking values \(1\) and \(-1\) with equal probability. The
variables are resampled independently across trajectories, iterations,
and between the extrapolation and update steps. Because of the shared
terms \(R_0\) and \(S_0\), the complex noise covariance is
\((1-\rho)\boldsymbol I_3+\rho\boldsymbol 1\boldsymbol 1^\top\).
{Thus the noise is non-Gaussian, with all three components
correlated at every iteration.}

{We initialize \(x_0=\mathbf 1_3/\sqrt{3}\) and
\(y_0=-\mathbf 1_3/\sqrt{3}\), use
\((c_\eta,c_\gamma)\approx(0.248,0.354)\), and simulate \(8{,}000\)
independent DSEG trajectories up to \(n=3\times10^5\).} To assess the multivariate Gaussian
conclusion beyond covariance matching, for trajectory \(m\) define
\[
\boldsymbol V_m
:=
\frac{1}{\sqrt{\eta_n/\gamma_n}}
\begin{pmatrix}
\boldsymbol x_n^{(m)}\\
\boldsymbol y_n^{(m)}
\end{pmatrix},
\quad
\boldsymbol W_m
:=
\boldsymbol\Omega_\infty^{-1/2}\boldsymbol V_m,
\]
where \(\boldsymbol\Omega_\infty\) is the limiting covariance in
Theorem~\ref{thm:invertible-bilinear-last-iterate-clt-main}, and
\(\boldsymbol\Omega_\infty^{-1/2}\) denotes its symmetric inverse square
root. The theorem predicts \(\boldsymbol W_m\) to be approximately
\(\mathcal N(\boldsymbol0,\boldsymbol I_6)\), and hence
\(\boldsymbol v^\top\boldsymbol W_m\) to be approximately
\(\mathcal N(0,1)\) for every unit vector
\(\boldsymbol v\in\mathbb R^6\).

For a given direction \(\boldsymbol v\), we measure this discrepancy by
\[
D(\boldsymbol v)
:=
\sup_{t\in\mathbb R}
\left|
\frac{1}{N}\sum_{m=1}^{N}
\mathbf 1_{\{\boldsymbol v^\top\boldsymbol W_m\le t\}}
-\Phi(t)
\right|,
\]
where \(N=8{,}000\) and \(\Phi\) is the standard normal distribution
function.

{For the fixed diagonal direction \(\boldsymbol v_0=\boldsymbol1_6/\sqrt6\),
we obtain \(D(\boldsymbol v_0)=0.0113\). Across 32 sampled unit directions,
the mean and maximum distances are \(0.0105\) and \(0.0196\),
respectively. The complex covariance estimates in
Figure~\ref{fig:supp-nongaussian-bilinear-pathwise}(a)--(b) agree with
\eqref{eq:extended-covariance-operator} at \(c_\star=0\).
The magnitude of the empirical complex covariance
between the components sharing the singular value \(2\) is \(0.0498\),
close to its theoretical value \(0.05\). For components with unequal
singular values, the mean empirical magnitude is \(0.00271\), and the
limiting entries are zero.}

\IfFileExists{Figures/02_bilinear_q25.pdf}{
\begin{figure}[!htb]
\centering
\includegraphics[width=0.88\linewidth]
{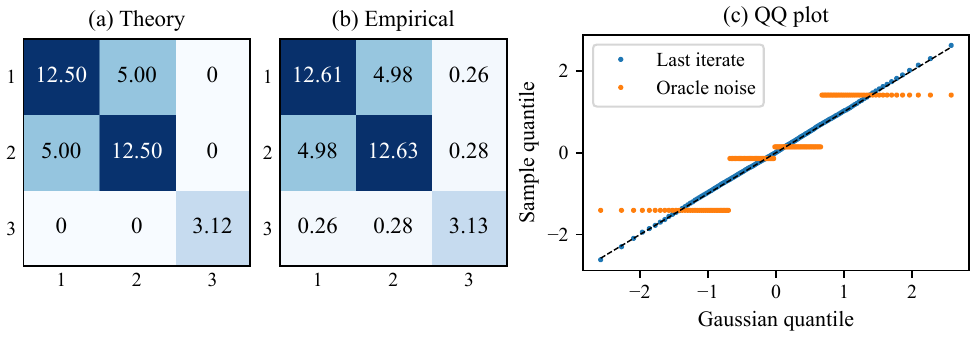}
\caption{{Results from independent DSEG trajectories under the
correlated Rademacher noise in \eqref{eq:nongaussian-bilinear-noise}.
(a)--(b) Magnitudes of the theoretical limiting and empirical complex
covariance entries, scaled by \(100\).
(c) QQ plots of a standardized real oracle noise component and the
standardized last-iterate projection
\(\boldsymbol v_0^\top\boldsymbol W_m\) against
the standard Gaussian distribution.} 
}
\label{fig:supp-nongaussian-bilinear-pathwise}
\end{figure}
}{}
\FloatBarrier

\subsection{Covariance Structure for an Invertible Matrix}
\label{subsec:invertible-covariance-experiments}
We now examine the complete covariance in
\eqref{eq:invertible-bilinear-transformed-covariance}. Let
\[
\boldsymbol B
=
2\boldsymbol R_{-\pi/4}
\oplus
\operatorname{diag}(3,4),
\qquad
\boldsymbol R_\theta
:=
\begin{pmatrix}
\cos\theta&-\sin\theta\\
\sin\theta&\cos\theta
\end{pmatrix},
\]
where \(\oplus\) denotes the block-diagonal direct sum. One SVD is
\(\boldsymbol P=\boldsymbol I_4\),
\(\boldsymbol\Lambda=\operatorname{diag}(2,2,3,4)\), and
\(\boldsymbol Q=\boldsymbol R_{\pi/4}\oplus\boldsymbol I_2\).
The centered Gaussian oracle noise has covariance blocks
\[
\boldsymbol{\Sigma}_{\infty,xx}
=0.75\boldsymbol I_4
+0.25\boldsymbol 1\boldsymbol 1^\top,
\qquad
\boldsymbol{\Sigma}_{\infty,yy}
=\frac12\boldsymbol I_4,
\qquad
\boldsymbol{\Sigma}_{\infty,xy}
=0.1\boldsymbol I_4.
\]
Thus the \(x\)-noise coordinates are mutually correlated before the
singular-vector transformation. Moreover,
\(\widetilde{\boldsymbol{\Sigma}}_{\infty,xy}
=0.1\boldsymbol Q\) has a nonzero antisymmetric part in the block
associated with the repeated singular value \(2\).

{In the singular-vector basis, we initialize
\(\boldsymbol P^\top\boldsymbol x_0=\boldsymbol1_4/2\) and
\(\boldsymbol Q^\top\boldsymbol y_0=-\boldsymbol1_4/2\),
and use \((c_\eta,c_\gamma)\approx(0.244,0.320)\).}

{Let \(z_n\) be the complex transformed iterate in
\eqref{eq:transform-complex}, and set \(\mu_n=\mathbb E z_n\),
\(V_n=\mathbb E[(z_n-\mu_n)(z_n-\mu_n)^H]\), and
\(U_n=\mathbb E[(z_n-\mu_n)(z_n-\mu_n)^\top]\).
The complex noises in the two steps have covariance \(H\) and
pseudo-covariance \(J\), given by \eqref{eq:supp-H-real} and
\eqref{eq:supp-J-real}, respectively. With \(a_n=\eta_n\gamma_n\)
from \eqref{eq:supp-akappa} and \(D_n\) from
\eqref{eq:general-bilinear-complex-recursion} at \(c_\star=0\), the
finite-time moments satisfy
\begin{equation}
\label{eq:numerical-moment-recursions}
\begin{aligned}
\mu_{n+1}&=D_n\mu_n,\\
V_{n+1}&=D_nV_nD_n^H+\eta_n^2H+a_n^2\Lambda H\Lambda,\\
U_{n+1}&=D_nU_nD_n^\top+\eta_n^2J-a_n^2\Lambda J\Lambda,
\end{aligned}
\end{equation}
with \(\mu_0=z_0\) and \(V_0=U_0=0\) for the deterministic initial
condition. These recursions follow from
\eqref{eq:general-bilinear-complex-recursion} and also apply to the
non-Gaussian experiments, since the noises are centered, independent
across iterations and steps, and have finite second moments.}

{With \(\kappa_n=\eta_n/\gamma_n\) as in \eqref{eq:supp-akappa}, set
\(m_n=\mu_n/\sqrt{\kappa_n}\),
\(C_n=V_n/\kappa_n\), and \(P_n=U_n/\kappa_n\).
Under the Gaussian noise used here, the normalized transformed last
iterate has a Gaussian distribution with mean
\(((\operatorname{Re}m_n)^\top,(\operatorname{Im}m_n)^\top)^\top\)
and, by \eqref{eq:complex-vector-real-covariance}, real covariance
\begin{equation}
\label{eq:numerical-real-covariance}
\Omega_n=\frac12\begin{pmatrix}
\operatorname{Re}(C_n+P_n)&\operatorname{Im}(P_n-C_n)\\
\operatorname{Im}(P_n+C_n)&\operatorname{Re}(C_n-P_n)
\end{pmatrix}.
\end{equation}
At each of \(n=10^6\) and \(n=10^8\), we draw \(R=200{,}000\)
independent terminal samples from this distribution.}

{The results in Figure~\ref{fig:supp-complete-covariance} agree with
\eqref{eq:invertible-bilinear-transformed-covariance}.
Figure~\ref{fig:supp-complete-covariance}(b)--(c) shows the empirical
covariances at \(n=10^6\) and \(n=10^8\), respectively. The empirical
marginal covariance blocks of the transformed \(x\)- and \(y\)-iterates
are nearly identical and closely match the theoretical covariance.
Covariances across distinct singular values vanish theoretically and
are negligible empirically. Within the block associated with the
repeated singular value \(2\), the empirical covariances reproduce both
the nonzero off-diagonal marginal entries and the
\(x\)--\(y\) cross-covariances.}

{The log-log plot in Figure~\ref{fig:supp-complete-covariance}(d)
shows the relative Frobenius error
\(\|\Omega_n-\Omega_\infty\|_F/\|\Omega_\infty\|_F\) from \(10^3\) to
\(10^8\) iterations. Here \(\Omega_n\) is the finite-time covariance
computed from \eqref{eq:numerical-moment-recursions} and
\eqref{eq:numerical-real-covariance}, and \(\Omega_\infty\) is given by
\eqref{eq:invertible-bilinear-transformed-covariance}.
The error shows an approximately polynomial decay as the iteration
count increases, decreasing from \(3.56\%\) at \(n=10^6\) to
\(1.11\%\) at \(n=10^8\).}

\IfFileExists{Figures/main_single_column_2x2.pdf}{
\begin{figure}[!htb]
\centering
\includegraphics[width=0.70\linewidth]{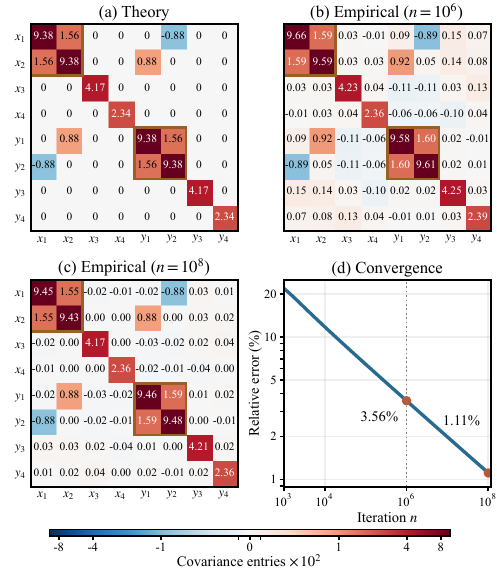}
\caption{{Covariance of the normalized transformed last iterate.
(a) Theoretical limiting covariance. (b) and (c) Empirical covariances
at \(n=10^6\) and \(n=10^8\), respectively. Covariance entries
in (a)--(c) are scaled by \(100\).
(d) Relative Frobenius error of the covariance computed by recursion
with respect to the theoretical limiting covariance.}}
\label{fig:supp-complete-covariance}
\end{figure}
}{}
\FloatBarrier

{\paragraph{Higher dimension.}
The repeated setting uses singular values \((1,1,2,2,3,3,4,4)\),
while the distinct setting uses \((1,2,3,4,5,6,7,8)\).
We take \(B\) diagonal in each setting and initialize
\(x_0=\mathbf 1_8/\sqrt8\) and \(y_0=-\mathbf 1_8/\sqrt8\).
Both settings use proper equicorrelated Gaussian noise with
\(H=(1-\rho)I_8+\rho\mathbf 1_8\mathbf 1_8^\top\), \(\rho=0.6\), and
\(J=0\), as in Definition~\ref{def:proper}.
We use \((c_\eta,c_\gamma)\approx(0.491,0.377)\) in the repeated
setting and \((c_\eta,c_\gamma)\approx(0.489,0.351)\) in the distinct
setting, and draw \(100{,}000\)
independent terminal samples per setting at \(n=6\times10^6\), using
\eqref{eq:numerical-moment-recursions} and
\eqref{eq:numerical-real-covariance} to determine their Gaussian laws.
The relative Frobenius errors of the empirical real covariances with
respect to \(\Omega_\infty\) in
\eqref{eq:invertible-bilinear-transformed-covariance} are
\(4.35\%\) and \(4.84\%\), respectively. In the marginal blocks shown
in Figure~\ref{fig:supp-covariance-d8}, entries with zero limiting value
have mean absolute values
\(2.10\times10^{-4}\) and \(2.07\times10^{-4}\), respectively.}

\IfFileExists{Figures/04_dimension_eight_q25.pdf}{
\begin{figure}[!htb]
\centering
\includegraphics[width=0.74\linewidth]
{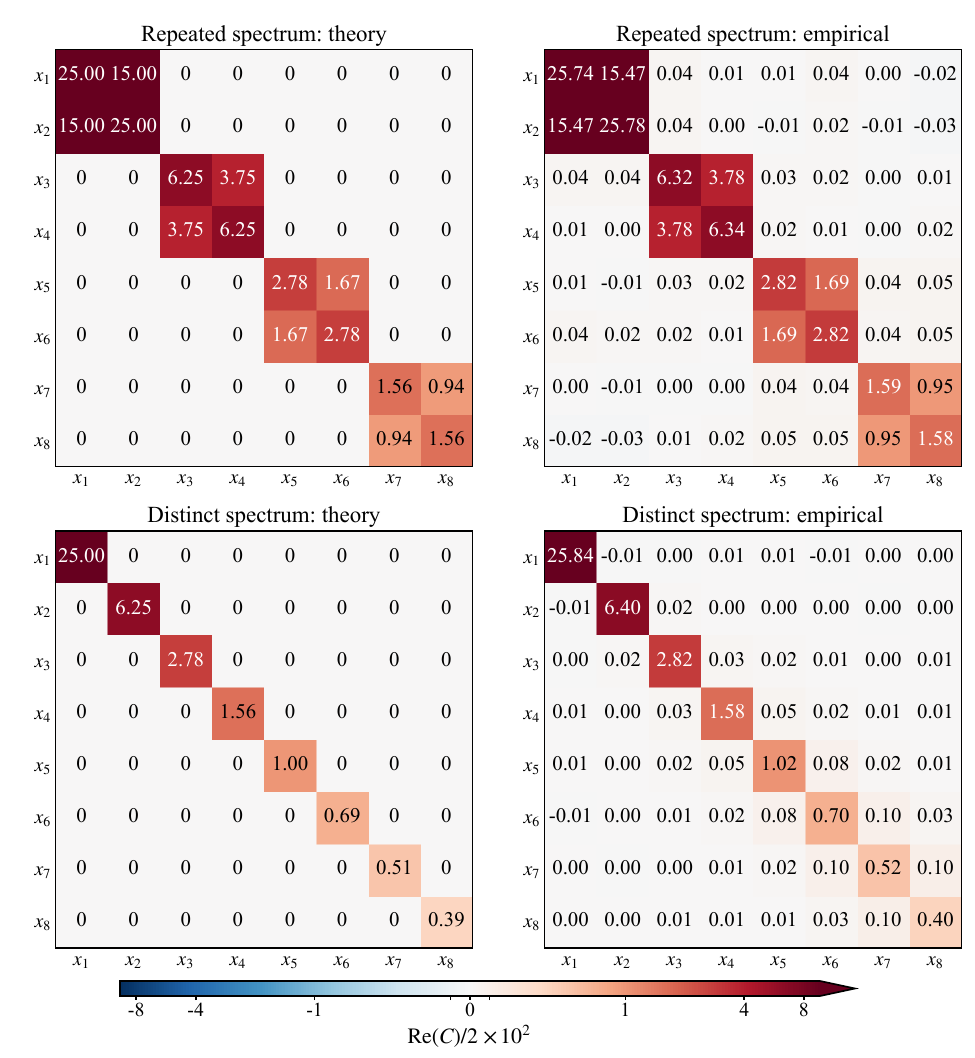}
\caption{{Theoretical limiting and empirical marginal covariances
in dimension eight. The upper and lower rows show the repeated and
distinct settings, respectively. The blocks associated
with equal singular values persist in the repeated setting.}
}
\label{fig:supp-covariance-d8}
\end{figure}
}{}

\subsection{Rank-Deficient and Rectangular Matrices}
\label{subsec:general-matrix-experiments}

We {next} examine the projected Gaussian limit in
Corollary~\ref{cor:general-bilinear-positive-singular-last-iterate-clt-main}
for a rank-deficient square matrix and a rectangular matrix. For each
geometry, we compare the empirical covariance of the normalized projected
iterate \(\widetilde{\boldsymbol u}_n^{(r)}/\sqrt{\eta_n/\gamma_n}\)
with the limiting covariance \(\boldsymbol\Omega_{\infty,r}\) in
{Corollary~\ref{cor:general-bilinear-positive-singular-last-iterate-clt-main}}.
{The projected iterate \(\widetilde{\boldsymbol u}_n^{(r)}\) is
defined in \eqref{eq:extended-projected-coordinates}.}

\paragraph{Matrix geometries and common setup.}
For the rank-deficient square setting, let
\[
\boldsymbol B_{\mathrm{sq}}
=
\boldsymbol P_{\mathrm{sq}}
\boldsymbol\Lambda_{\mathrm{sq}}
\boldsymbol Q_{\mathrm{sq}}^\top,
\quad
\boldsymbol\Lambda_{\mathrm{sq}}
=
\operatorname{diag}(2,2,3,0),
\]
where \({D_x}={D_y}=4\) and \(r_{\mathrm{sq}}=3\). Its positive
singular-value block is
\(\boldsymbol\Lambda_{\mathrm{sq},r}
:=\operatorname{diag}(2,2,3)\). For the rectangular setting, let
\[
\boldsymbol B_{\mathrm{rect}}
=
\boldsymbol P_{\mathrm{rect}}
\boldsymbol\Lambda_{\mathrm{rect}}
\boldsymbol Q_{\mathrm{rect}}^\top,
\quad
\boldsymbol\Lambda_{\mathrm{rect}}
=
\begin{pmatrix}
\operatorname{diag}(2,2.5,3,3.5)&\boldsymbol0
\end{pmatrix}
\in\mathbb R^{4\times5},
\]
where \({D_x}=4\), \({D_y}=5\), and \(r_{\mathrm{rect}}=4\). Thus
\(\boldsymbol\Lambda_{\mathrm{rect},r}
:=\operatorname{diag}(2,2.5,3,3.5)\). These are the case-specific
versions of the SVD notation in \eqref{eq:general-bilinear-svd}.
{The orthogonal matrices are fixed, and all reported covariances
are computed in the corresponding singular-vector bases.}

For each geometry, with \(r\), \(\boldsymbol P_r\), and
\(\boldsymbol Q_r\) defined as in
Corollary~\ref{cor:general-bilinear-positive-singular-last-iterate-clt-main},
we initialize \(\boldsymbol x_0=\boldsymbol P_r\boldsymbol1_r/\sqrt r\)
and \(\boldsymbol y_0=-\boldsymbol Q_r\boldsymbol1_r/\sqrt r\).
{The initial values in the null spaces are zero.
We use \((c_\eta,c_\gamma)\approx(0.248,0.462)\) for the
rank-deficient square setting and
\((c_\eta,c_\gamma)\approx(0.231,0.282)\) for the rectangular setting.}
For \(g\in\{\mathrm{sq},\mathrm{rect}\}\), the projected noises
\(\boldsymbol\varepsilon_{g,n}^{(r)}\) and
\(\boldsymbol\varepsilon_{g,n+\frac12}^{(r)}\), appearing in the
projected recursion
\eqref{eq:general-bilinear-positive-singular-complex-recursion}, are
centered proper complex Gaussian vectors. They are independent of each
other and independent across iterations.

\paragraph{Noise covariance.}
In the square setting, we choose the projected complex noise covariance
\[
\boldsymbol H_{\mathrm{sq}}^{(r)}
=
\begin{pmatrix}
2.40&0.96+0.64\mathrm{i}&0.25-0.10\mathrm{i}\\
0.96-0.64\mathrm{i}&1.60&0.20+0.12\mathrm{i}\\
0.25+0.10\mathrm{i}&0.20-0.12\mathrm{i}&1.44
\end{pmatrix}.
\]
This matrix is dense and positive definite. {Using
\(\mathcal R_{\boldsymbol\Lambda_r,0}\) from
\eqref{eq:extended-covariance-operator},
Corollary~\ref{cor:general-bilinear-positive-singular-last-iterate-clt}
at \(c_\star=0\) gives the limiting complex covariance}
\[
{\mathcal R_{\boldsymbol\Lambda_{\mathrm{sq},r},0}}
\bigl(\boldsymbol H_{\mathrm{sq}}^{(r)}\bigr)
=
\begin{pmatrix}
0.30&0.12+0.08\mathrm{i}&0\\
0.12-0.08\mathrm{i}&0.20&0\\
0&0&0.08
\end{pmatrix}.
\]
Thus the block associated with the repeated singular value \(2\) retains
{both real and imaginary parts of the off-diagonal covariance,
whereas the covariances between components with singular values \(2\)
and \(3\) vanish in the limit.}

In the rectangular setting, all positive singular values are distinct.
Let \(\boldsymbol c_{\mathrm{rect}}:=(0.24,0.16,0.10,0.06)^\top\),
define \(h_j:=2\sigma_j^2c_{\mathrm{rect},j}\), and set
\(\boldsymbol G_{\mathrm{rect}}
:=\operatorname{diag}(\sqrt{h_1},\ldots,\sqrt{h_4})\). We choose
\[
\boldsymbol H_{\mathrm{rect}}^{(r)}
=
\boldsymbol G_{\mathrm{rect}}
\left[
(1-\rho_{\mathrm{rect}})\boldsymbol I_4
+\rho_{\mathrm{rect}}
\boldsymbol\phi_{\mathrm{rect}}
\boldsymbol\phi_{\mathrm{rect}}^{\mathsf H}
\right]
\boldsymbol G_{\mathrm{rect}},
\]
where \(\rho_{\mathrm{rect}}=0.1\) and
\(\boldsymbol\phi_{\mathrm{rect}}
:=(1,\exp(0.55\mathrm{i}),\exp(-0.65\mathrm{i}),
\exp(1.10\mathrm{i}))^\top\). This covariance is dense and positive
definite, while
\[
{\mathcal R_{\boldsymbol\Lambda_{\mathrm{rect},r},0}}
\bigl(\boldsymbol H_{\mathrm{rect}}^{(r)}\bigr)
=
\operatorname{diag}(0.24,0.16,0.10,0.06).
\]
Hence the diagonal limiting covariance follows from the distinct positive
singular values, rather than from independent noise coordinates.

\IfFileExists{Figures/05_projected_q25.pdf}{
\begin{figure}[!htb]
\centering
\includegraphics[width=0.72\linewidth]
{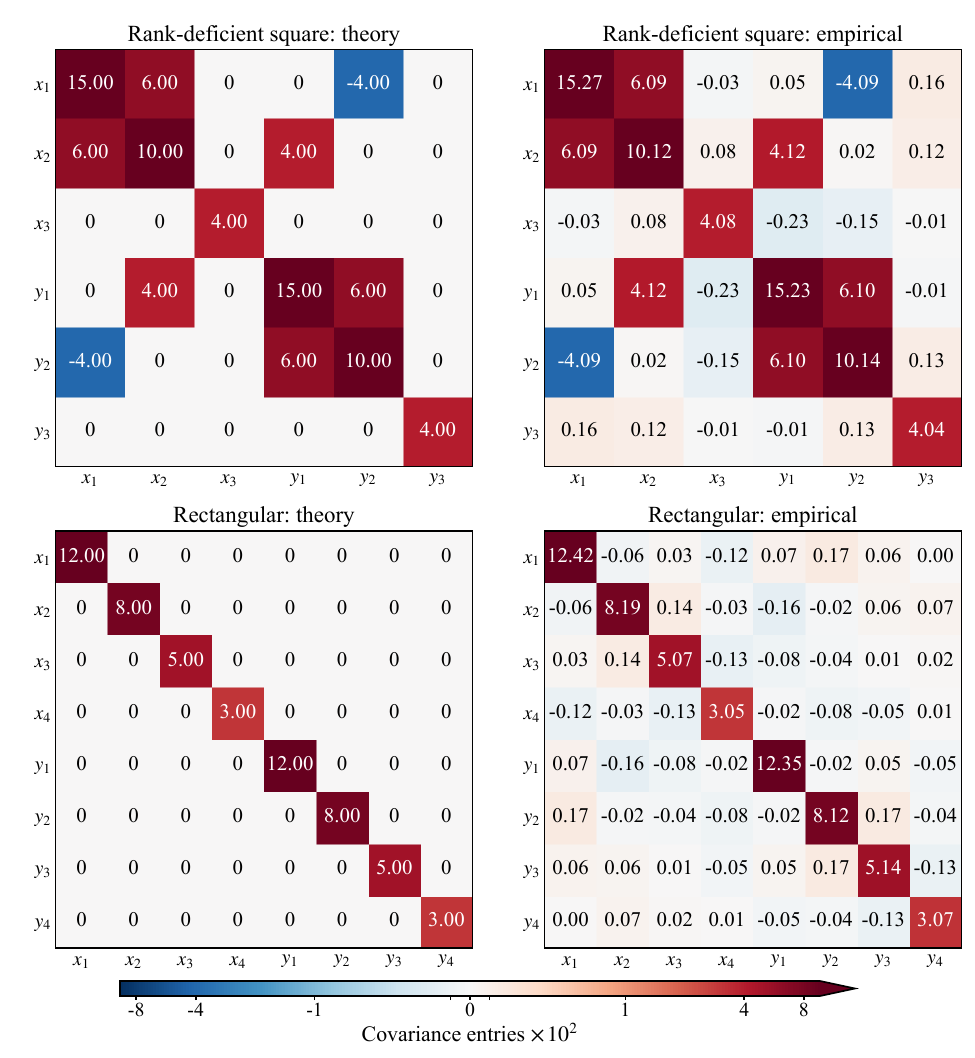}
\caption{
{Theoretical limiting and empirical covariances of the
normalized projected last iterate at \(n=10^6\).
The upper and lower rows show the rank-deficient square and rectangular
settings, respectively. Real covariance entries are scaled by \(100\).}
}
\label{fig:supp-general-projected-covariance}
\end{figure}
}{}

\paragraph{Projected covariance structure.} 
{We apply \eqref{eq:numerical-moment-recursions} to the projected
recursion \eqref{eq:general-bilinear-positive-singular-complex-recursion},
using \(\Lambda=\boldsymbol\Lambda_{g,r}\),
\(H=\boldsymbol H_g^{(r)}\), and \(J=0\) for each setting
\(g\in\{\mathrm{sq},\mathrm{rect}\}\).
Equation~\eqref{eq:numerical-real-covariance} then gives the real
covariance of the normalized projected last iterate. At \(n=10^6\), we draw
\(50{,}000\) independent terminal samples for the square setting and
\(100{,}000\) for the rectangular setting. The real covariance
estimates in Figure~\ref{fig:supp-general-projected-covariance} have
relative Frobenius errors of \(2.44\%\) and \(4.00\%\), respectively,
with respect to their theoretical limits.}

{In the square setting, the magnitude of the empirical complex
covariance between the two components sharing the singular value \(2\)
is \(0.147\), close to its limiting value \(0.144\).
For components with different positive singular values, the mean
absolute empirical complex covariance is \(3.65\times10^{-3}\) in the
square setting and \(2.38\times10^{-3}\) in the rectangular setting.
The estimated covariance structure agrees with
Corollary~\ref{cor:general-bilinear-positive-singular-last-iterate-clt}.}

\subsection[Effect of Small Singular Value Gaps]{{Effect of Small Singular Value Gaps}}
\label{subsec:small-singular-value-gaps}

{We examine how the gap between two singular values affects the
covariance of the normalized last iterate. As in
Appendix~\ref{subsec:nongaussian-bilinear-pathwise}, we consider a
three-dimensional bilinear problem. We set
\(\boldsymbol B_\delta=\operatorname{diag}(2,2+\delta,4)\) and vary
\(\delta\in\{0,0.001,0.01,0.05,0.2\}\). For all five settings, we initialize
\(\boldsymbol x_0=\boldsymbol 1_3/\sqrt{3}\) and
\(\boldsymbol y_0=-\boldsymbol 1_3/\sqrt{3}\), and use the correlated
Rademacher noise in \eqref{eq:nongaussian-bilinear-noise} with
\(\rho=0.4\). In particular, the noise cross-covariance between the
first two components is \(H_{12}=0.4\) for every \(\delta\). We use
\(\eta_n=0.20(n+100)^{-1/2}\) and
\(\gamma_n=0.13(n+100)^{-0.40}\).}

{Let \(V_n(1,2;\delta)\) be the complex cross-covariance between the
first two components of the transformed iterate \(\boldsymbol z_n\).
The corresponding entry of the normalized complex covariance is}
\begin{equation}
\label{eq:small-gap-normalized-covariance}
{C_n(1,2;\delta)=\frac{V_n(1,2;\delta)}{\kappa_n},
\qquad \kappa_n=\eta_n/\gamma_n.}
\end{equation}
{Theorem~\ref{thm:invertible-bilinear-last-iterate-clt-main} gives the
limiting value}
\begin{equation}
\label{eq:small-gap-limiting-covariance}
{C_\infty(1,2;\delta)=
\begin{cases}
H_{12}/(2^2+2^2)=0.05, & \delta=0,\\
0, & \delta>0.
\end{cases}}
\end{equation}

{Using the covariance recursion in
\eqref{eq:numerical-moment-recursions} with
\(\Lambda=\boldsymbol B_\delta\), we compute \(V_n(1,2;\delta)\) from \(V_0(1,2;\delta)=0\)
up to \(n=2\times10^9\).}

\begin{figure}[!htb]
\centering
\includegraphics[width=0.94\linewidth]{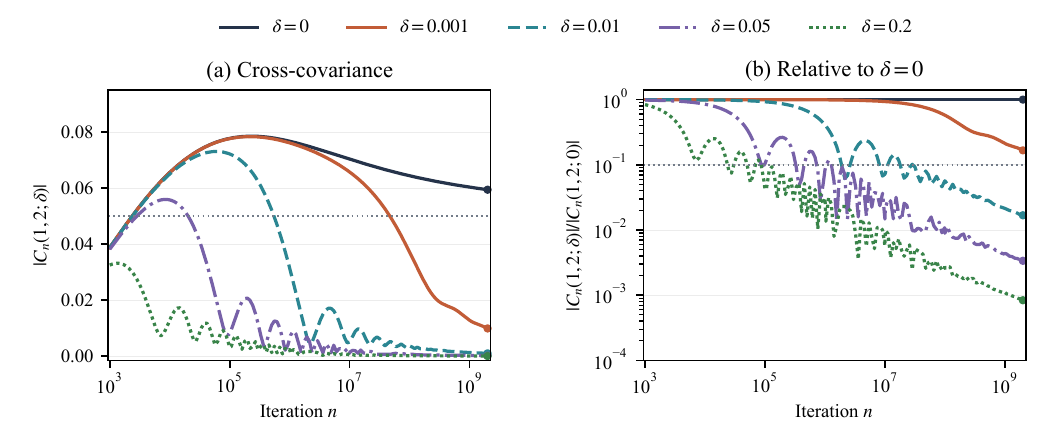}
\caption{{Cross-covariance for different singular value gaps.
(a) Magnitude \(\lvert C_n(1,2;\delta)\rvert\), with the dotted line
showing the limiting value for \(\delta=0\).
(b) Magnitude relative to \(\lvert C_n(1,2;0)\rvert\) at the same iteration,
with the dotted line marking \(10\%\).}}
\label{fig:supp-small-singular-value-gaps}
\end{figure}

{In Figure~\ref{fig:supp-small-singular-value-gaps}(a), the
cross-covariance at \(n=2\times10^9\) has magnitude \(0.0594\) for
\(\delta=0\), with a theoretical limit of \(0.05\). For the four
positive gaps, the magnitudes are \(0.00990\) for \(\delta=0.001\)
and below \(10^{-3}\) for the three larger gaps, consistent with the
zero limit for every fixed positive gap in
\eqref{eq:small-gap-limiting-covariance}. At \(n=10^8\), the magnitude
relative to the \(\delta=0\) case is \(57.7\%\) for \(\delta=0.001\)
and below \(6\%\) for the three larger gaps, as shown in
Figure~\ref{fig:supp-small-singular-value-gaps}(b). Thus a small gap can
delay convergence to zero.}

\pagebreak
\subsection[Confidence Intervals for an Affine Bilinear Problem]{{Confidence Intervals for an Affine Bilinear Problem}}
\label{subsec:affine-bilinear-confidence-intervals}

{We illustrate how the last-iterate CLT can be used to construct
confidence intervals for an unknown saddle point. We consider the affine
bilinear objective \(\boldsymbol x^\top\boldsymbol B\boldsymbol y
+\boldsymbol a^\top\boldsymbol x-\boldsymbol b^\top\boldsymbol y\) with
known \(\boldsymbol B=\operatorname{diag}(2,2,4)\). We set
\(\boldsymbol x^\star=(1,-0.5,0.25)^\top\) and
\(\boldsymbol y^\star=(-0.5,1,-0.25)^\top\), and choose
\(\boldsymbol a=-\boldsymbol B\boldsymbol y^\star\) and
\(\boldsymbol b=\boldsymbol B^\top\boldsymbol x^\star\).
We run \(5{,}000\) independent DSEG trajectories from
\(\boldsymbol x_0=\boldsymbol y_0=\boldsymbol 0\), using the correlated
Rademacher noise in \eqref{eq:nongaussian-bilinear-noise} with \(\rho=0.4\),
\(\eta_n=0.25(n+100)^{-1/2}\), and \(\gamma_n=0.35(n+100)^{-1/4}\).}

{For each trajectory, let \(\widehat{\boldsymbol F}_{k+\frac12}\) be
the observed update-step oracle value at \(\boldsymbol u_{k+\frac12}\) and let
\(\boldsymbol A=\left(\begin{smallmatrix}0&\boldsymbol B\\
-\boldsymbol B^\top&0\end{smallmatrix}\right)\).
We estimate the update-step noise covariance by}
\begin{equation}
\label{eq:affine-ci-noise-covariance}
{\widehat{\boldsymbol\Sigma}_n=\frac1n\sum_{k=0}^{n-1}
(\boldsymbol r_k-\bar{\boldsymbol r}_n)(\boldsymbol r_k-\bar{\boldsymbol r}_n)^\top,
\qquad
\boldsymbol r_k=\widehat{\boldsymbol F}_{k+\frac12}
-\boldsymbol A\boldsymbol u_{k+\frac12},}
\end{equation}
{where
\(\bar{\boldsymbol r}_n=n^{-1}\sum_{k=0}^{n-1}\boldsymbol r_k\).
Each residual equals \((\boldsymbol a^\top,\boldsymbol b^\top)^\top\)
plus the update noise, so centering removes the unknown affine terms.
Since \(\boldsymbol B\) is positive diagonal, we take
\(\boldsymbol P=\boldsymbol Q=\boldsymbol I_3\) in
\eqref{eq:general-bilinear-svd}; the transformed and original iterates
then coincide. Let \(\widehat{\boldsymbol\Omega}_n\) be the estimate of
the limiting covariance obtained from
\eqref{eq:invertible-bilinear-transformed-covariance} by substituting
\(\widehat{\boldsymbol\Sigma}_n\) for the noise covariance.
For \(\boldsymbol\ell=(1,1,0,0,0,0)^\top/\sqrt{2}\), the interval for
\(\boldsymbol\ell^\top\boldsymbol u^\star=(x_1^\star+x_2^\star)/\sqrt{2}\) is}
\begin{equation}
\label{eq:affine-ci-interval}
{\boldsymbol\ell^\top\boldsymbol u_n
\ \pm\ \Phi^{-1}(0.975)\sqrt{
\frac{\eta_n}{\gamma_n}\,
\boldsymbol\ell^\top\widehat{\boldsymbol\Omega}_n\boldsymbol\ell},}
\end{equation}
{where \(\Phi\) is the standard normal distribution function.
For the i.i.d. noise used here, \eqref{eq:affine-ci-noise-covariance}
is consistent by the law of large numbers, since the centered residuals
equal the centered update noise. Centering the iterates at the saddle point
reduces the affine problem to the pure bilinear problem. Theorem~\ref{thm:invertible-bilinear-last-iterate-clt-main}
and Slutsky's theorem then give asymptotic \(95\%\) coverage.}

\begin{table}[!htb]
\centering
\caption{{Empirical coverage of nominal \(95\%\) intervals for
\((x_1^\star+x_2^\star)/\sqrt{2}\) over the same \(5{,}000\)
trajectories.}}
\label{tab:supp-affine-ci-coverage}
\begin{tabular}{@{}rcc@{}}
\hline
{Iteration \(n\)} & {Plug-in} & {True limiting covariance} \\
\hline
{\(10^3\)} & {\(93.4\%\)} & {\(93.4\%\)} \\
{\(10^4\)} & {\(94.2\%\)} & {\(94.1\%\)} \\
{\(10^5\)} & {\(94.8\%\)} & {\(94.8\%\)} \\
\hline
\end{tabular}
\end{table}

{We use intervals based on the true limiting covariance as a
benchmark for the plug-in intervals in \eqref{eq:affine-ci-interval}.
In Table~\ref{tab:supp-affine-ci-coverage}, both empirical coverages
increase from \(93.4\%\) at \(n=10^3\) toward the nominal \(95\%\).
Using the unrounded estimates, the difference between the two empirical
coverages is at most
\(0.06\) percentage points across the three checkpoints.}

\end{document}